\documentclass[11pt,a4paper]{article}
\usepackage[T1]{fontenc}
\usepackage{lmodern,microtype,mathtools,amssymb,amsthm}
\usepackage{xcolor}
\usepackage{tikz}
\usepackage[margin=26mm]{geometry}
\usepackage[font=small,labelfont=bf,labelsep=period]{caption}
\usepackage{placeins,needspace}
\usetikzlibrary{calc,arrows.meta,positioning,patterns.meta}
\usepackage[hidelinks]{hyperref}
\newcommand{\SPC}{\operatorname{SPC}}
\newcommand{\one}{\mathbf1}
\newtheorem{theorem}{Theorem}[section]
\newtheorem*{gridtheorem}{Theorem [4CT restated]}
\newtheorem*{kempeA}{Theorem A}
\newtheorem*{terminalB}{Theorem B}
\newtheorem*{extensionC}{Theorem C}
\newtheorem{lemma}[theorem]{Lemma}
\newtheorem{corollary}[theorem]{Corollary}
\newtheorem{proposition}[theorem]{Proposition}
\newtheorem{conjecture}[theorem]{Conjecture}
\allowdisplaybreaks
\hypersetup{pdftitle={Two extensions of the Four-Color Theorem},pdfauthor={Reza Naserasr}}
\newcommand{\PC}{\operatorname{PC}}
\newcommand{\supp}{\operatorname{supp}}
\newcommand{\theoremA}{\hyperlink{kempeA}{Theorem~A}}
\newcommand{\dd}{\oplus}
\newcommand{\bin}[1]{\mathtt{#1}}
\newcommand{\wordset}[1]{\{0,1\}^{#1}}
\definecolor{ink}{HTML}{20354B}
\definecolor{sea}{HTML}{007770}
\definecolor{rust}{HTML}{AD422B}
\definecolor{gold}{HTML}{A76603}
\definecolor{iris}{HTML}{594395}
\tikzset{
 graph/.style={line width=.8pt,line cap=round,line join=round,draw=ink,
               every node/.style={font=\small,text=black},>=Latex},
 dot/.style={circle,inner sep=0pt,minimum size=4pt,fill=ink,draw=ink},
 hole/.style={circle,inner sep=0pt,minimum size=5.1pt,fill=white,draw=ink,line width=.9pt},
 plus/.style={draw=sea,line width=1.15pt},
 minus/.style={draw=rust,line width=1.2pt,dash pattern=on 4pt off 2pt},
 tag/.style={fill=white,inner sep=1.3pt,font=\small},
 old/.style={draw=rust,line width=1.15pt},
 added/.style={draw=sea,line width=1.2pt},
 panel/.style={font=\small\itshape,align=center},
 move/.style={-{Latex[length=2.1mm]},draw=ink!75,line width=.75pt}}
\definecolor{spRed}{HTML}{DB242D}
\definecolor{spOrange}{HTML}{E27607}
\definecolor{spBlue}{HTML}{008FCB}
\definecolor{spRose}{HTML}{B72577}
\definecolor{spGreen}{HTML}{149555}
\tikzset{
 spPair/.style={draw=spRed,line width=1.6pt},
 spZero/.style={circle,draw=black,line width=.7pt,minimum size=5.8pt,
                inner sep=0pt,outer sep=0pt,fill=white},
 spOne/.style={spZero,fill=black!48},
 spLabel/.style={font=\footnotesize,inner sep=2.1pt},
 spArrow/.style={-{Latex[length=2.2mm]},draw=ink!75,line width=.75pt}}
\newcommand{\spcstrip}[4]{%
  \path[pattern={Lines[angle=#2,distance=1.6pt,line width=.3pt]},
        pattern color=#1!42] #3 -- #4 -- cycle;
  \draw[draw=#1,line width=.78pt] #3 #4;}
\begin{document}
\begin{center}
{\LARGE\bfseries Two extensions of the Four-Color Theorem\par}
\vspace{8pt}
{\large Reza Naserasr\par}
\vspace{1pt}
{\small CNRS, Universit\'e Paris Cit\'e\par}
{\small\href{mailto:reza@irif.fr}{\texttt{reza@irif.fr}}\par}
\end{center}

\begin{abstract}
We use the Four-Color Theorem to prove the following two extensions.
\begin{enumerate}
\setlength{\itemsep}{.35em}
\setlength{\parskip}{0pt}
\item \emph{Homomorphisms.} For every integer $k\geq2$, a signed
planar graph maps to the signed projective cube $\SPC(k)$ if and
only if each of its cycles does.
\item \emph{Edge-colorings.} For every positive integer $q$, a
loopless $q$-regular planar multigraph admits a proper
$q$-edge-coloring if at least $q$ edges leave every set of
vertices of odd cardinality.
\end{enumerate}
For $q=k+1$ the two statements are known to be equivalent.
We give separate inductive proofs. The Four-Color Theorem
gives the case $k=2$ and, in Tait's formulation, the case $q=3$.
The key to both proofs is the following theorem on Kempe
interchanges.

\begin{kempeA}
Let $q\geq3$ be an integer and let $X$ be a connected graph with
a proper $q$-coloring $f$. Let $A$ be a nonempty subset of $V(X)$
and let $t$ be a vertex of $X$ outside $A$. For each $a\in A$,
let $h(a)$ be a color in the palette other than $f(a)$.

There is a sequence of Kempe interchanges leaving the color of
every vertex of $A$ unchanged throughout, after which some
$a\in A$ is joined to $t$ by a path whose colors belong to
$\{f(a),h(a),c\}$ for some color $c$.
\end{kempeA}

From the edge-coloring result we deduce that the homogeneous cut
semigroup of a finite simple graph is normal if and only if
the graph has no $K_5$ minor. We then extend the homomorphism
result to signed graphs whose underlying graph has no $K_5$ minor.
\end{abstract}

\section{Introduction}

The Four-Color Theorem states that the vertices of every loopless
planar graph can be colored with four colors so that adjacent vertices
receive distinct colors. The first proof was given by Appel and Haken,
with the collaboration of Koch in the proof of reducibility
\cite{AH,AHK}. Another proof was given by Robertson, Sanders, Seymour
and Thomas \cite{RSST}.

There are two ways of looking at the four colors that are of particular
interest here. In one, we name the four colors by the four vertices
of a complete graph. In the other, we name them by the four
$0,1$-vectors of length $2$ and associate with each pair of distinct
colors their sum in $\mathbb F_2^2$.
The first point of view leads to a question about homomorphisms.
The second leads to a question about edge-colorings.

\subsection{From Tait's reformulation to the conjecture of Seymour}
\label{sec:seymour-intro}

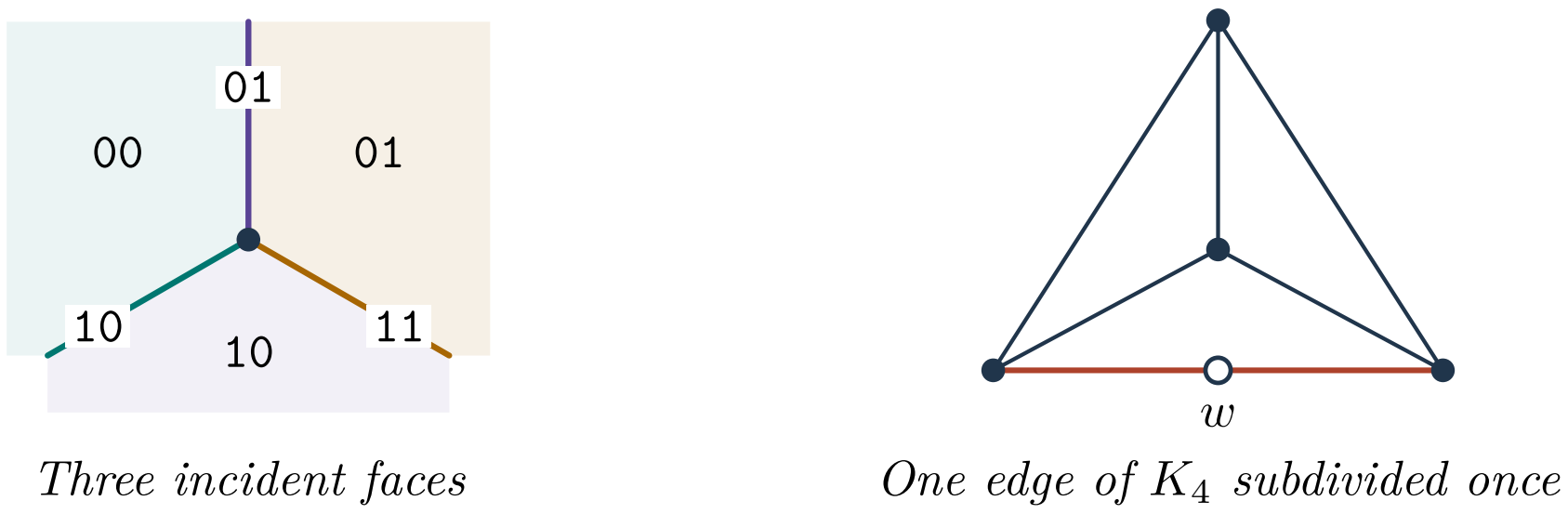
\begin{figure}[htbp]
\centering
\begin{tikzpicture}[graph]
\begin{scope}[xshift=-3.45cm]
\coordinate (o) at (0,0);
\coordinate (a) at (90:1.55);
\coordinate (b) at (210:1.65);
\coordinate (c) at (330:1.65);
\fill[sea!8] (o)--(a)--(-1.72,1.55)--(-1.72,-.825)--(b)--cycle;
\fill[gold!10] (o)--(a)--(1.72,1.55)--(1.72,-.825)--(c)--cycle;
\fill[iris!8] (o)--(b)--(-1.43,-1.23)--(1.43,-1.23)--(c)--cycle;
\draw[iris,very thick] (o)--(a) node[pos=.70,tag] {$\bin{01}$};
\draw[sea,very thick] (o)--(b) node[pos=.75,tag] {$\bin{10}$};
\draw[gold,very thick] (o)--(c) node[pos=.75,tag] {$\bin{11}$};
\node[dot] at (o) {};
\node at (-.93,.62) {$\bin{00}$};
\node at (.93,.62) {$\bin{01}$};
\node at (0,-.8) {$\bin{10}$};
\node[panel] at (0,-1.73) {Three incident faces};
\end{scope}
\begin{scope}[xshift=3.45cm]
\coordinate (l) at (-1.6,-.93);
\coordinate (r) at (1.6,-.93);
\coordinate (t) at (0,1.56);
\coordinate (m) at (0,-.07);
\coordinate (w) at (0,-.93);
\draw (l)--(t)--(r)--(m)--(l) (m)--(t);
\draw[old] (l)--(w)--(r);
\foreach \p in {l,r,m,t} \node[dot] at (\p) {};
\node[hole,label=below:$w$] at (w) {};
\node[panel] at (0,-1.73) {One edge of $K_4$ subdivided once};
\end{scope}
\end{tikzpicture}
\caption{Tait's correspondence and a subcubic obstruction.}
\label{fig:tait}
\end{figure}

In 1880, Tait \cite{Tait,Tait2} showed that the Four-Color Theorem is
equivalent to the assertion that every bridgeless cubic planar graph
has a proper $3$-edge-coloring. Indeed, if the faces of a
bridgeless cubic plane graph are properly colored with the four
$0,1$-vectors of length $2$, each edge may be colored with the sum
of the colors of its incident faces. At a vertex incident with
faces of colors $a,b,c$, the three sums $a+b,b+c,c+a$ are the
three nonzero vectors, as in Figure~\ref{fig:tait}.
We recall the converse in Section~\ref{sec:tait}.

A conjecture attributed to Gr\"otzsch by Seymour \cite{Sey81}
concerns the extension of this result to subcubic planar graphs.
The graph on the right of Figure~\ref{fig:tait} illustrates the
obstruction. More generally, a graph of order $n$ with one vertex
of degree $2$ and all other vertices of degree $3$ has
$(3n-1)/2$ edges, one more than can be covered by three matchings.
Gr\"otzsch conjectured that every two-connected subcubic planar
graph has a proper $3$-edge-coloring unless it has exactly one
vertex of degree $2$.

Throughout the discussion of edge-colorings we allow parallel
edges and exclude loops. For a graph $G$, let $\chi'(G)$ and $\chi'_f(G)$ denote
the chromatic index and the fractional chromatic index of $G$,
respectively. Seymour \cite{Sey75,Sey79} proposed the following
generalization.

\begin{conjecture}\label{fractional}
For every loopless planar multigraph $G$,
\[
                 \chi'(G)=\left\lceil\chi'_f(G)\right\rceil .
\]
\end{conjecture}

For a vertex set $X$, let $E_G(X)$ be the set of edges with both
ends in $X$, and let $\delta_G(X)$ be the set of edges with exactly
one end in $X$. By Edmonds' matching polytope theorem \cite{Ed},
for each positive integer $q$ we have $\chi'_f(G)\leq q$ if and
only if
\begin{equation}\label{oddsets}
 d_G(v)\leq q\quad(v\in V(G)), \qquad
 2|E_G(X)|\leq q(|X|-1)\quad(|X|\text{ odd}).
\end{equation}
For $\Delta(G)\leq3$, an odd set $X$ violates \eqref{oddsets}
at $q=3$ precisely when $\sum_{v\in X}(3-d_{G[X]}(v))=1$.
In this case one vertex of $G[X]$ has degree $2$ and all the
others have degree $3$. At most one edge leaves $X$, so in
a two-connected graph $X=V(G)$. Thus, for two-connected graphs
of maximum degree $3$, the condition in Gr\"otzsch's conjecture
is precisely $\chi'_f(G)=3$. We may combine $3$-edge-colorings
of the blocks by permuting colors at cut vertices.

In separate work \cite{Nfold} we show that to prove
Conjecture~\ref{fractional} it suffices to find a proper
$3$-edge-coloring of every loopless planar multigraph $G$ with
$\Delta(G)=\chi'_f(G)=3$. Thus Gr\"otzsch's conjecture would
imply Conjecture~\ref{fractional} in full.

For a $q$-regular multigraph the second inequality in
\eqref{oddsets} reduces to $|\delta_G(X)|\geq q$ for every
odd set $X$. A loopless $q$-regular multigraph satisfying this
condition is called a \emph{$q$-graph}. In particular, each
component of a $q$-graph has even order.

For a nonempty $q$-graph $G$, we have $\chi'_f(G)=q$ by
\eqref{oddsets}. The following theorem settles Seymour's
regular conjecture \cite[p.~34]{Sey75}, the restriction of
Conjecture~\ref{fractional} to planar $q$-graphs.

\begin{theorem}\label{regular}
Let $q$ be a positive integer and let $G$ be a loopless $q$-regular
planar multigraph. If at least $q$ edges leave each set of vertices
of odd order, then $G$ has a proper $q$-edge-coloring.
\end{theorem}

Equivalently, the edges of every planar $q$-graph can be
partitioned into $q$ perfect matchings. For $q=3$ this is Tait's
reformulation, since the $3$-graphs are precisely the bridgeless
cubic graphs.

Guenin's proof for $q=4,5$ appears in an unpublished manuscript
\cite[Corollary~1.4]{Guenin}. Dvo\v r\'ak, Kawarabayashi and
Kr\'al' \cite{DKK} proved the case $q=6$. For $q=7$, the first
proof, by Edwards and Kawarabayashi, appears in the thesis of
Edwards \cite{Edwards}. A second proof was given by Chudnovsky,
Edwards, Kawarabayashi and Seymour \cite{CEKS}.
Chudnovsky, Edwards and Seymour \cite{CES} proved the case $q=8$.
For $q=4,5$, Kidner, Steffen and Yu \cite{KSY} have extended the
result to $q$-graphs embeddable in the projective plane and
having no Petersen minor.

\subsection{From four colors to projective cubes}\label{sec:cubes}

A graph admits a proper four-coloring if and only if it maps
to $K_4$.

We may also view the four colors as the four classes of points
of the integer grid according to the parities of their coordinates.
If two points differ by $(a,b)$, then $a^2+b^2$, taken modulo $4$,
is the number of coordinates in which the parities differ.

\Needspace{6\baselineskip}
Thus the Four-Color Theorem has the following formulation.

\begin{gridtheorem}
The vertices of every loopless planar graph can be
represented by distinct points of the integer grid so that, for
each edge, the square of the distance between its ends is congruent
to $1$ or $2$ modulo $4$.
\end{gridtheorem}

\begin{figure}[htbp]
\centering
\begin{tikzpicture}[graph,x=1.28cm,y=1.28cm,
  length label/.style={midway,tag,sloped,allow upside down,rotate=90}]
\foreach \i in {0,...,3}{
  \draw[ink!21,thin] (\i,0)--(\i,3) (0,\i)--(3,\i);
  \foreach \j in {0,...,3}
    \fill[ink!42] (\i,\j) circle[radius=.85pt];}
\coordinate (a) at (0,0);
\coordinate (b) at (3,0);
\coordinate (c) at (0,3);
\coordinate (d) at (1,1);
\draw[sea,very thick] (c)--node[length label] {$9$} (a)
      --node[length label] {$9$} (b);
\draw[iris,very thick] (c)--node[length label] {$18$} (b);
\draw[sea,very thick] (c)--node[length label] {$5$} (d)
      --node[length label] {$5$} (b);
\draw[iris,very thick] (d)--node[length label] {$2$} (a);
\foreach \v in {a,b,c,d} \node[dot] at (\v) {};
\node[below left=1pt] at (a) {$(0,0)$};
\node[below right=1pt] at (b) {$(3,0)$};
\node[above=1pt] at (c) {$(0,3)$};
\end{tikzpicture}
\caption{$K_4$ on the integer grid.}
\label{fig:grid}
\end{figure}
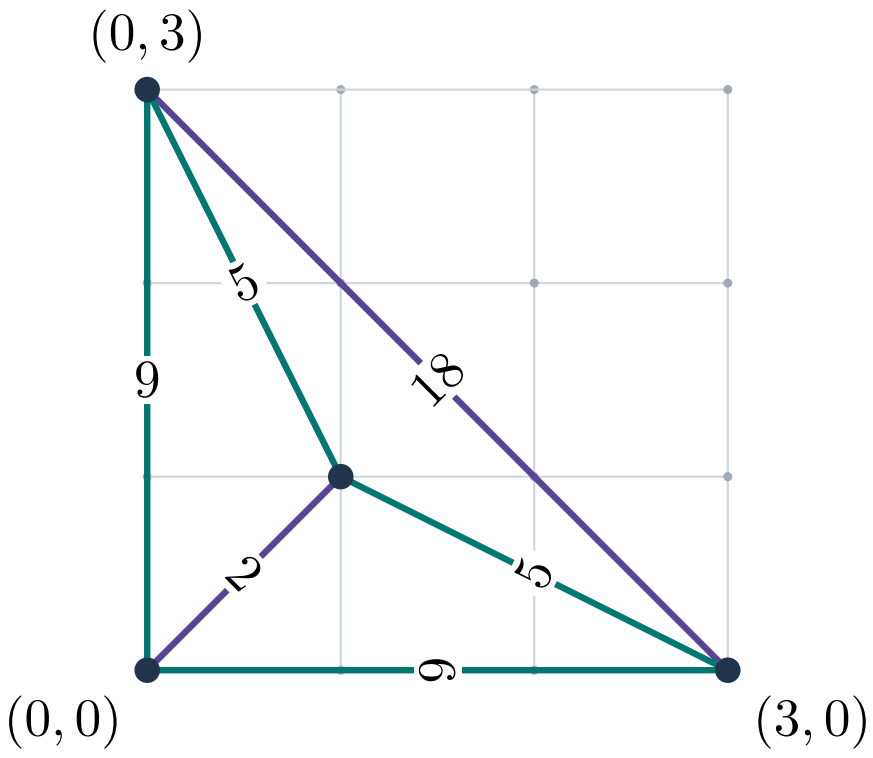

In Figure~\ref{fig:grid} the interior vertex of $K_4$ is at
$(1,1)$. The label of each edge is the square of its length.
The green and purple edges give residues $1$ and $2$ modulo $4$,
respectively.

The residues $1$ and $2$ modulo $4$ suggest the two types
of edges in a projective cube. For an integer $k\geq2$, the
\emph{projective cube} $\PC(k)$ has as vertices the $0,1$-vectors
of length $k$. Two vectors are adjacent if they differ in
exactly one coordinate or in every coordinate. Thus $\PC(2)$
is $K_4$ and $\PC(4)$ is the Clebsch graph. The edges of the cycle
\[
 \bin{0000},\quad\bin{1000},\quad\bin{1100},\quad
 \bin{1110},\quad\bin{1111},\quad\bin{0000}
\]
illustrate the two kinds of adjacency. The first four edges change
one coordinate each, and the last edge changes all four coordinates.

For every integer $t\geq1$, the odd girth of $\PC(2t)$ is $2t+1$,
as we shall see in Section~\ref{sec:words}. The author conjectured in \cite{N07} that
every planar graph of odd girth at least $2t+1$ maps to $\PC(2t)$.
The case $t=1$ is the Four-Color Theorem. The next case asserts that
every loopless triangle-free planar graph maps to the Clebsch graph.

In extending this conjecture, Guenin \cite{GueCover} introduced
homomorphisms of signed graphs. We use the terminology of
\cite{NRS,NRS15}. For signatures and their packings
we follow the notation of Naserasr and Yu \cite{NY3,NY4}.
A signed graph $(G,\sigma)$ consists of a graph $G$ and a
\emph{signature} $\sigma:E(G)\to\{+,-\}$. Let $E^+_\sigma$ and
$E^-_\sigma$ be the sets of positive and negative edges, respectively.
The sign of a walk is the product of the signs of its edges,
counted with repetitions.
Switching at a vertex reverses the signs of its incident nonloop
edges. Two signatures are \emph{switching equivalent} if one
is obtained from the other by a sequence of switchings.
A signed graph maps to another if, after
switching at some vertices of the first graph, there is a vertex map
under which the ends of each edge are joined by an edge of the same
sign in the second graph.

Among the equivalent definitions of signed projective cubes given
by Chen, Naserasr and Sarti \cite{CNS}, we use the following one.
For $k\geq2$, the \emph{signed projective cube} $\SPC(k)$ is
obtained from $\PC(k)$ by assigning a positive sign to the edges
whose ends differ in one coordinate and a negative sign to those
whose ends differ in every coordinate. In dimension $1$ the two
rules give two edges with the same ends. Thus $\SPC(1)$ consists
of a positive and a negative edge joining $\bin0$ to $\bin1$.

For each integer $t\geq1$, the following theorem
gives the author's conjecture \cite{N07} for $k=2t$ and
Guenin's extension to signed bipartite planar graphs
\cite{GueCover} for $k=2t+1$. We use the formulation
of \cite{NRS,CNS}.

\begin{theorem}\label{main}
For every integer $k\geq2$, a signed planar graph maps to $\SPC(k)$
if and only if each of its cycles, with the signs inherited from the
graph, maps to $\SPC(k)$.
\end{theorem}

\begin{figure}[htbp]
\centering
\begin{tikzpicture}[graph]
\begin{scope}[scale=.43]
  \coordinate (a) at (0,4); \coordinate (b) at (0,-4);
  \draw[spPair] (a) .. controls (-1.25,2) and (-1.25,-2) .. (b);
  \draw[spBlue] (a) .. controls (1.25,2) and (1.25,-2) .. (b);
  \node[spZero] at (a) {}; \node[spOne] at (b) {};
  \node[spLabel,above=3.5pt] at (a) {$\bin0$};
  \node[spLabel,below=3.5pt] at (b) {$\bin1$};
\end{scope}
\draw[spArrow] (.91,0)--(2.42,0) node[midway,above] {$\operatorname{EDC}$};
\begin{scope}[shift={(4.23,0)},scale=.43,shift={(-1,-1)}]
  \coordinate (O9) at (0,5);
  \coordinate (O10) at (2,5);
  \coordinate (O11) at (0,-3);
  \coordinate (O12) at (2,-3);
  \spcstrip{spOrange}{19}
    {(O9) .. controls (-2.5,2) and (-2.5,-1) .. (O12)}
    {(O11) .. controls (-2.5,-1) and (-2.5,2) .. (O10)}
  \spcstrip{spBlue}{19}
    {(O10) .. controls (4,2) and (4,-1) .. (O12)}
    {(O11) .. controls (3.5,-1) and (3.5,2) .. (O9)}
  \foreach \a/\b in {O9/O10,O11/O12}
    \draw[spPair] (\a)--(\b);
  \foreach \v in {O9,O11} \node[spZero] at (\v) {};
  \foreach \v in {O10,O12} \node[spOne] at (\v) {};
  \foreach \v/\word/\side in {
    O9/00/above,O10/11/above,O11/10/below,O12/01/below}
    \node[spLabel,\side=3.5pt] at (\v) {$\bin{\word}$};
\end{scope}
\draw[spArrow] (5.9,0)--(7.41,0) node[midway,above] {$\operatorname{EDC}$};
\begin{scope}[shift={(10.64,0)},scale=.33]
  \coordinate (O9) at (5,6);
  \coordinate (O10) at (6,5);
  \coordinate (O11) at (-5,6);
  \coordinate (O12) at (-6,5);
  \coordinate (O13) at (-5,-6);
  \coordinate (O14) at (-6,-5);
  \coordinate (O15) at (5,-6);
  \coordinate (O16) at (6,-5);
  \spcstrip{spRose}{69}
    {(O10) .. controls (1.8,6.7) and (-1.8,6.7) .. (O11)}
    {(O12) .. controls (-2.0,6.7) and (2.0,6.7) .. (O9)}
  \spcstrip{spBlue}{-19}
    {(O14) .. controls (-6.7,-1.8) and (-6.7,1.8) .. (O11)}
    {(O12) .. controls (-6.7,2.0) and (-6.7,-2.0) .. (O13)}
  \spcstrip{spRose}{69}
    {(O14) .. controls (-1.8,-6.7) and (1.8,-6.7) .. (O15)}
    {(O16) .. controls (2.0,-6.7) and (-2.0,-6.7) .. (O13)}
  \spcstrip{spBlue}{19}
    {(O16) .. controls (6.7,-1.8) and (6.7,1.8) .. (O9)}
    {(O10) .. controls (6.7,2.0) and (6.7,-2.0) .. (O15)}
  \spcstrip{spOrange}{19}
    {(O16) -- (O11)}
    {(O12) -- (O15)}
  \spcstrip{spOrange}{-19}
    {(O14) -- (O9)}
    {(O10) -- (O13)}
  \foreach \a/\b in {O9/O10,O12/O11,O13/O14,O16/O15}
    \draw[spPair] (\a)--(\b);
  \foreach \v in {O9,O12,O13,O16} \node[spZero] at (\v) {};
  \foreach \v in {O10,O11,O14,O15} \node[spOne] at (\v) {};
  \foreach \v/\word/\side in {
    O9/000/above,O10/111/right,O11/011/above,O12/100/left,O13/110/below,O14/001/left,O15/101/below,O16/010/right}
    \node[spLabel,\side=3.5pt] at (\v) {$\bin{\word}$};
\end{scope}
\foreach \p/\k in {0/1,4.23/2,10.64/3}
  \node at (\p,-2.87) {$\SPC(\k)$};
\end{tikzpicture}
\caption{The first three signed projective cubes.}
\label{fig:spc}
\end{figure}
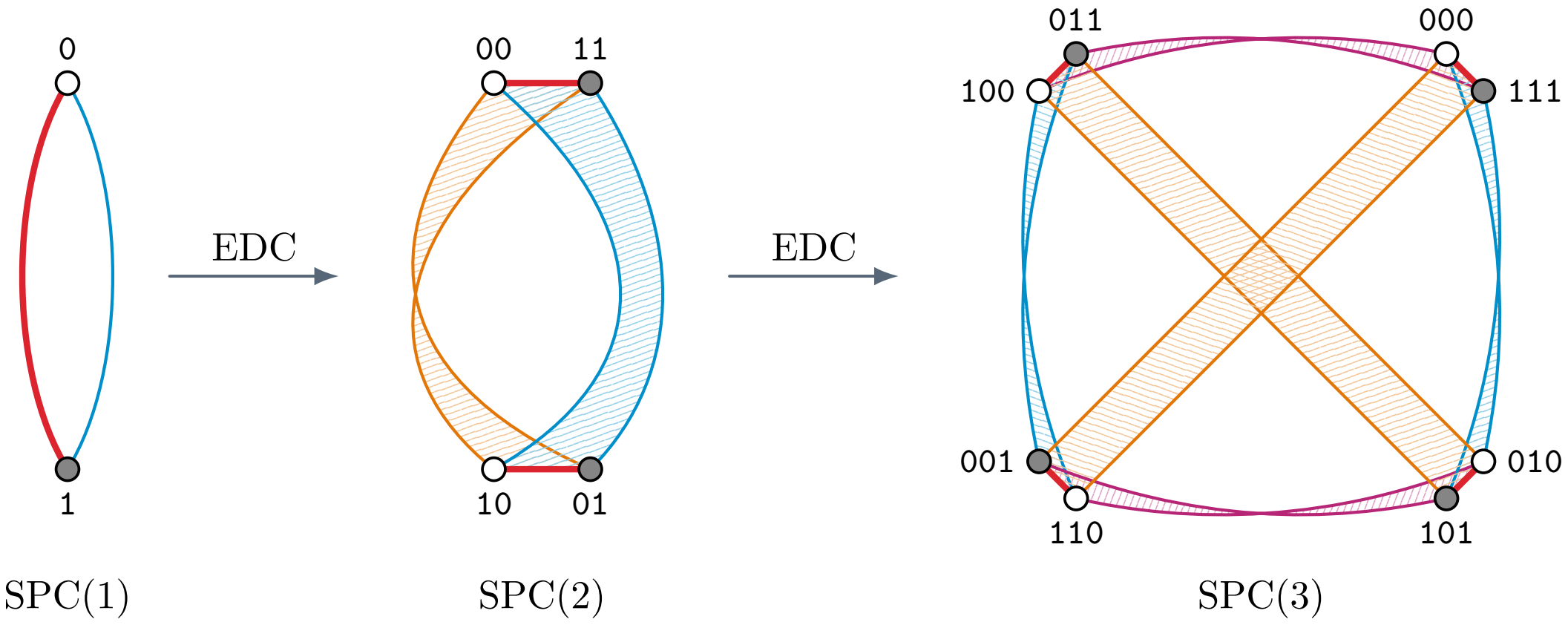

\begin{figure}[htbp]
\centering
\begin{tikzpicture}[graph]
\begin{scope}[shift={(0,1.19)},scale=.405,line width=.95pt]
  \coordinate (I1) at (2,2);
  \coordinate (I3) at (-2,2);
  \coordinate (I5) at (-2,-2);
  \coordinate (I7) at (2,-2);
  \coordinate (O9) at (4.85,4.85);
  \coordinate (O11) at (-4.85,4.85);
  \coordinate (O13) at (-4.85,-4.85);
  \coordinate (O15) at (4.85,-4.85);
  \draw[spOrange] (O9) .. controls (1.9,7) and (-1.9,7) .. (O11);
  \draw[spBlue] (O11) .. controls (-7,1.9) and (-7,-1.9) .. (O13);
  \draw[spRose] (O13) .. controls (-1.9,-7) and (1.9,-7) .. (O15);
  \draw[spPair] (O15) .. controls (6.5,-3.2) and (7.5,3.2) .. (O9);
  \draw[spRose] (I1) .. controls (0.75,2.9) and (-0.75,2.9) .. (I3);
  \draw[spPair] (I3) .. controls (-3,1.6) and (-3,-1.6) .. (I5);
  \draw[spOrange] (I5) .. controls (-0.75,-2.9) and (0.75,-2.9) .. (I7);
  \draw[spBlue] (I7) .. controls (2.9,-0.75) and (2.9,0.75) .. (I1);
  \draw[spPair] (O11) .. controls (-2.2,4.6) and (0.8,3.4) .. (I1);
  \draw[spRose] (O11) .. controls (-5,2.45) and (-4,-1.05) .. (I5);
  \draw[spBlue] (O15) .. controls (2.45,-5) and (-1.05,-4) .. (I5);
  \draw[spOrange] (O15) .. controls (5,-2.45) and (4,1.05) .. (I1);
  \draw[spBlue] (O9) .. controls (2.45,5) and (-1.05,4) .. (I3);
  \draw[spOrange] (O13) .. controls (-5,-2.45) and (-3.95,1.05) .. (I3);
  \draw[spPair] (O13) .. controls (-2.2,-4.6) and (0.8,-3.4) .. (I7);
  \draw[spRose] (O9) .. controls (5,2.45) and (4,-1.05) .. (I7);
  \foreach \v in {I1,I3,I5,I7,O9,O11,O13,O15} \node[spZero] at (\v) {};
  \node[spLabel,below left=2pt] at (I1) {$\bin{011}$};
  \node[spLabel,below right=2pt] at (I3) {$\bin{010}$};
  \node[spLabel,above right=2pt] at (I5) {$\bin{101}$};
  \node[spLabel,above left=2pt] at (I7) {$\bin{001}$};
  \node[spLabel,above right=2.4pt] at (O9) {$\bin{000}$};
  \node[spLabel,above left=2.4pt] at (O11) {$\bin{100}$};
  \node[spLabel,below left=2.4pt] at (O13) {$\bin{110}$};
  \node[spLabel,below right=2.4pt] at (O15) {$\bin{111}$};
\end{scope}
\node at (0,-1.92) {$\SPC(3)$};
\draw[spArrow] (2.97,1.19)--(4.27,1.19)
     node[midway,above] {$\operatorname{EDC}$};
\begin{scope}[shift={(8.6,.07)},scale=.563]
  \coordinate (I1) at (2.3,2.3);
  \coordinate (I2) at (1.7,1.7);
  \coordinate (I3) at (-2.3,2.3);
  \coordinate (I4) at (-1.7,1.7);
  \coordinate (I5) at (-2.3,-2.3);
  \coordinate (I6) at (-1.7,-1.7);
  \coordinate (I7) at (2.3,-2.3);
  \coordinate (I8) at (1.7,-1.7);
  \coordinate (O9) at (5.3,5.3);
  \coordinate (O10) at (4.4,4.4);
  \coordinate (O11) at (-5.3,5.3);
  \coordinate (O12) at (-4.4,4.4);
  \coordinate (O13) at (-5.3,-5.3);
  \coordinate (O14) at (-4.4,-4.4);
  \coordinate (O15) at (5.3,-5.3);
  \coordinate (O16) at (4.4,-4.4);
  \spcstrip{spOrange}{69}
    {(O10) .. controls (1.8,6.5) and (-1.8,6.5) .. (O12)}
    {(O11) .. controls (-2.0,7.5) and (2.0,7.5) .. (O9)}
  \spcstrip{spBlue}{19}
    {(O12) .. controls (-6.5,1.8) and (-6.5,-1.8) .. (O14)}
    {(O13) .. controls (-7.5,-2) and (-7.5,2.0) .. (O11)}
  \spcstrip{spRose}{69}
    {(O14) .. controls (-1.8,-6.5) and (1.8,-6.5) .. (O16)}
    {(O15) .. controls (2.0,-7.5) and (-2.0,-7.5) .. (O13)}
  \spcstrip{spGreen}{-19}
    {(O16) .. controls (6.5,-3.2) and (7.5,3.2) .. (O9)}
    {(O10) .. controls (7.5,3.2) and (6.5,-3.2) .. (O15)}
  \spcstrip{spRose}{69}
    {(I2) .. controls (0.7,2.5) and (-0.7,2.5) .. (I4)}
    {(I3) .. controls (-0.8,3.3) and (0.8,3.3) .. (I1)}
  \spcstrip{spGreen}{-19}
    {(I4) .. controls (-3.0,1.6) and (-3.0,-1.6) .. (I5)}
    {(I6) .. controls (-3.0,-1.6) and (-3.0,1.6) .. (I3)}
  \spcstrip{spOrange}{69}
    {(I6) .. controls (-0.7,-2.5) and (0.7,-2.5) .. (I8)}
    {(I7) .. controls (0.8,-3.3) and (-0.8,-3.3) .. (I5)}
  \spcstrip{spBlue}{19}
    {(I8) .. controls (2.5,-0.7) and (2.5,0.7) .. (I2)}
    {(I1) .. controls (3.3,0.8) and (3.3,-0.8) .. (I7)}
  \spcstrip{spGreen}{69}
    {(O12) .. controls (-2.2,4.6) and (0.8,3.4) .. (I1)}
    {(I2) .. controls (0.8,3.4) and (-2.2,4.6) .. (O11)}
  \spcstrip{spRose}{19}
    {(O12) .. controls (-4.5,2.2) and (-3.5,-0.8) .. (I6)}
    {(I5) .. controls (-4.5,-1.3) and (-5.5,2.7) .. (O11)}
  \spcstrip{spBlue}{69}
    {(O16) .. controls (2.2,-4.5) and (-0.8,-3.5) .. (I6)}
    {(I5) .. controls (-1.3,-4.5) and (2.7,-5.5) .. (O15)}
  \spcstrip{spOrange}{19}
    {(O16) .. controls (4.5,-2.2) and (3.5,0.8) .. (I2)}
    {(I1) .. controls (4.5,1.3) and (5.5,-2.7) .. (O15)}
  \spcstrip{spBlue}{111}
    {(O10) .. controls (2.2,4.5) and (-0.8,3.5) .. (I4)}
    {(I3) .. controls (-1.3,4.5) and (2.7,5.5) .. (O9)}
  \spcstrip{spOrange}{-19}
    {(O14) .. controls (-4.5,-2.2) and (-3.4,0.8) .. (I4)}
    {(I3) .. controls (-4.5,1.3) and (-5.5,-2.7) .. (O13)}
  \spcstrip{spGreen}{111}
    {(O14) .. controls (-2.2,-4.6) and (0.8,-3.4) .. (I7)}
    {(I8) .. controls (0.8,-3.4) and (-2.2,-4.6) .. (O13)}
  \spcstrip{spRose}{-19}
    {(O10) .. controls (4.5,2.2) and (3.5,-0.8) .. (I8)}
    {(I7) .. controls (4.5,-1.3) and (5.5,2.7) .. (O9)}
  \foreach \a/\b in {O9/O10,O11/O12,O13/O14,O15/O16,I1/I2,I3/I4,I5/I6,I7/I8}
    \draw[spPair] (\a)--(\b);
  \foreach \v in {O9,O11,O13,O15,I1,I3,I5,I7} \node[spZero] at (\v) {};
  \foreach \v in {O10,O12,O14,O16,I2,I4,I6,I8} \node[spOne] at (\v) {};
\end{scope}
\node at (8.6,-4.42) {$\SPC(4)$};
\begin{scope}[shift={(-1.65,-3.35)}]
  \spcstrip{spBlue}{68}{(-.85,.38)--(.85,.38)}{(.85,-.38)--(-.85,-.38)}
  \node[panel] at (0,-1.07) {A straight strip};
\end{scope}
\begin{scope}[shift={(1.65,-3.35)}]
  \spcstrip{spGreen}{68}{(-.85,.38)--(.85,-.38)}{(.85,.38)--(-.85,-.38)}
  \node[panel] at (0,-1.07) {A twisted strip};
\end{scope}
\foreach \d in {-1.65,1.65}{
  \begin{scope}[shift={(\d,-3.35)}]
  \foreach \p/\a/\side in {-.85/x/left,.85/y/right}{
    \draw[spPair] (\p,.38)--(\p,-.38);
    \node[spZero] at (\p,.38) {}; \node[spOne] at (\p,-.38) {};
    \node[spLabel,\side=3.5pt] at (\p,.38) {$\a_0$};
    \node[spLabel,\side=3.5pt] at (\p,-.38) {$\a_1$};}
  \end{scope}}
\pgfresetboundingbox
\path[use as bounding box] (-3.05,-4.73) rectangle (12.68,4.2);
\end{tikzpicture}
\caption{The Clebsch graph as an extended double cover.}
\label{fig:clebsch}
\end{figure}
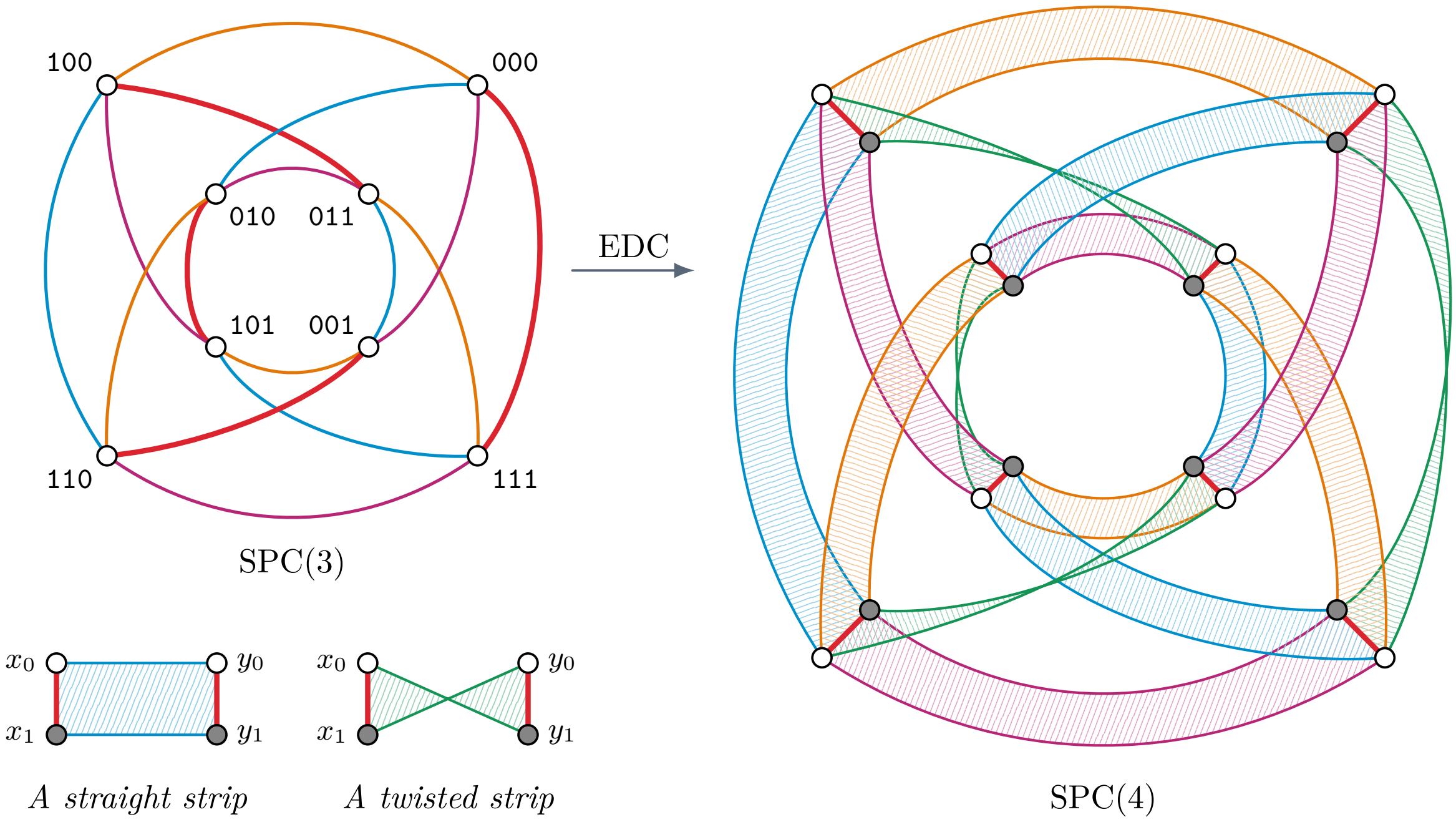

Figures~\ref{fig:spc} and~\ref{fig:clebsch} follow the drawings
of Chen, Naserasr and Sarti \cite{CNS} for the inductive definition.
In the \emph{extended double cover} of a signed graph, denoted by
$\operatorname{EDC}$, each vertex $x$ gives two vertices $x_0,x_1$
joined by a negative edge. We draw negative edges in red.
A positive edge $xy$ gives a straight strip with sides $x_0y_0$
and $x_1y_1$. A negative edge $xy$ gives a twisted strip with
sides $x_0y_1$ and $x_1y_0$. In both cases the sides are positive.
We draw $x_0$ in white and $x_1$ in gray. A straight strip joins
vertices of the same shade on each side, and a twisted strip
joins vertices of different shades. In Figure~\ref{fig:spc} the
positive edge of $\SPC(1)$ gives the blue strip of $\SPC(2)$
and the negative edge gives the orange one.

To see why this construction takes $\SPC(k)$ to $\SPC(k+1)$,
let $\bar x$ denote the complement of the vector $x$. We label
$x_0$ by $(x,0)$ and $x_1$ by $(\bar x,1)$. These labels are
complementary. A side of a straight strip changes one of the
first $k$ coordinates. On a twisted strip we have $y=\bar x$,
so each side changes just the last coordinate. At each vertex
this accounts for all $k+1$ positive edges and the negative edge
of $\SPC(k+1)$.

In Figure~\ref{fig:clebsch} each vertex of $\SPC(3)$ on the left
gives the pair joined by a red edge in the same position on the
right. The four negative edges of $\SPC(3)$ give the four green
twisted strips of $\SPC(4)$. Starting at the outer white vertex
at the upper right, we can follow the pentagon given earlier
along the orange, blue, magenta, green and red edges, in this order.

Switching preserves the sign of every cycle.
For even $k$, switching at the vectors of odd weight makes
every edge of $\SPC(k)$ negative. For $k=2$ these are $\bin{01}$
and $\bin{10}$ in Figure~\ref{fig:spc}. Since a switching in the
target can be made at the inverse image in the source, a graph
maps to $\PC(k)$ if and only if its all-negative signing maps to
$\SPC(k)$. By Lemma~\ref{cycles}, in this case the
cycle condition of Theorem~\ref{main} says that the negative
cycles are precisely the odd cycles and that each has length at
least $k+1$. The first condition means that we may switch to
the all-negative signature, and the second is the condition on
odd girth in \cite{N07}.

For odd $k$, the two ends of every edge of $\SPC(k)$ have weights
of different parities. In particular, in $\SPC(3)$ the four
vectors of even weight and the four of odd weight form the two
parts of $K_{4,4}$. Every signed graph that maps to $\SPC(k)$
for odd $k$ is therefore bipartite. The signs distinguish cycles
of the same length. For example,
a positive quadrilateral can be mapped to a single edge traversed
four times. A negative quadrilateral cannot be mapped in this manner.
It maps to $\SPC(3)$ by using, in order, the vectors
$\bin{000},\bin{100},\bin{110},\bin{111}$, after switching so that
only the closing edge is negative.

Using the Four-Color Theorem, the author and Yu gave direct proofs
for $\SPC(3)$ \cite{NY3} and $\SPC(4)$ \cite{NY4} by packing
signatures. Their proof for $\SPC(3)$ applies to every signing
of a simple bipartite graph with no $K_5$ minor.
In particular, the two cases $k=2$ and $k=3$ of
Theorem~\ref{main} are equivalent to the Four-Color Theorem.
In Section~\ref{sec:two-three} we give a short proof of this
equivalence using edge lengths.

For partial $3$-trees, Chen and the author proved the conjecture
in every dimension, without assuming planarity. The result for $\PC(2t)$,
$t\geq1$, is given in \cite{CN20} and the result for $\SPC(2t-1)$,
$t\geq2$, in \cite{CN25}. The two are stated together in
\cite[Theorem~20]{CN25}. The bound on treewidth is best possible
for a statement valid in every dimension. Indeed, $K_5$ is a
$4$-tree. With all edges negative, each of its cycles maps to
$\SPC(2)$. A map of the graph itself would give a four-coloring
of $K_5$.

\subsection{A question within each Kempe equivalence class}

Both proofs use the following property of proper vertex-colorings
of arbitrary connected graphs.

For a proper coloring of a graph $X$ and two distinct colors, a
\emph{Kempe interchange} exchanges these colors on one connected
component of the subgraph induced by the vertices of the two colors
\cite{Kempe}. Two proper colorings from the same palette are
\emph{Kempe equivalent} if one can be obtained from the other
by a sequence of such interchanges.

A question much studied in the literature is when all proper
colorings from a given palette are Kempe equivalent. For background
on vertex-colorings we refer to Mohar \cite{Mohar}. For the related
question on edge-colorings we refer to the survey of Mynhardt and
Nasserasr \cite[Section~10.3.3]{MN}. Our question concerns
colorings \emph{within each equivalence class}. Given two vertices,
we ask how few colors we need on a path joining them if we may
choose the coloring in the given class.

For a single vertex $s$ we can specify in advance a second color,
different from that of $s$, and allow only one further color on
the path. More generally, we may start with any nonempty set of
vertices whose colors are to remain unchanged.

\Needspace{10\baselineskip}
\par\hypertarget{kempeA}{}\nobreak
\begin{kempeA}
Let $q\geq3$ be an integer and let $X$ be a connected graph with
a proper $q$-coloring $f$. Let $A$ be a nonempty subset of $V(X)$
and let $t$ be a vertex of $X$ outside $A$. For each $a\in A$,
let $h(a)$ be a color in the palette other than $f(a)$.

There is a sequence of Kempe interchanges leaving the color of
every vertex of $A$ unchanged throughout, after which some
$a\in A$ is joined to $t$ by a path whose colors belong to
$\{f(a),h(a),c\}$ for some color $c$.
\end{kempeA}

There is no restriction on the set $A$. The end of
the path in $A$, however, is part of the conclusion. For
$A=\{s\}$ we obtain an $st$-path using at most three colors.
In Section~\ref{sec:classes} we give graphs with arbitrarily many
Kempe equivalence classes. In each class there is a coloring
in which every $st$-path uses four colors.

\subsection{The two proofs}

For $q=k+1$, the equivalence of Theorems~\ref{regular} and~\ref{main} was proved
for odd $q$ in \cite{N07} and for even $q$ in \cite{NRS}. We give
a proof of each in its own language. Both proofs use Guenin's
method \cite{Guenin}, in particular the switch described in
\cite{CES,DKK}. Both also use the following consequence of
\theoremA{}. Let $f$ be a proper four-coloring
of a connected graph. Let $A$ be a nonempty set of vertices
using at most two colors, and let $t$ be a vertex outside $A$.
For all $a\in A$ we may use the same pair of colors for
$\{f(a),h(a)\}$. Thus, after Kempe interchanges fixing the
colors on $A$, we can delete one color class so that all of $A$
remains and $t$ is joined to some vertex of $A$.

In Part I we use the notion of a \emph{super-negative
cycle} of Naserasr and Yu \cite{NY4}. Let $k\geq3$ and $q=k+1$. A negative
cycle is super-negative if it has fewer than $q-1$ positive edges.
We find a signature switching equivalent to the given one for which
there is no super-negative cycle. After a further switching we
contract the edges which were negative in the chosen signature.
The resulting signed graph satisfies the cycle conditions for
$\SPC(k-1)$. At the end of Part I,
\hyperlink{extensionC}{Theorem C} gives a condition for extending
an assignment of words on a set of vertices of one facial cycle.
In Part II we find a perfect matching whose deletion leaves a
$(q-1)$-graph. In each proof the choice depends on a single
edge. In Part I every super-negative cycle would have to contain
this edge. In Part II every odd cut of size less than $q-1$
after deletion of the matching would have to contain it.

Section~\ref{sec:notation} contains the proof of \theoremA{}.
In \hyperlink{terminalB}{Theorem B} we deduce that
after Kempe interchanges any $k$ specified vertices belong to a
connected subgraph using at most $k+1$ colors.
In the same section we use Euler's formula to find the four
faces needed in Part I and the four vertices needed in Part II.
Section~\ref{sec:duality} explains the correspondence between the
two statements and illustrates how the same Kempe interchange
appears in the two proofs.
In Section~\ref{sec:cuts} we use a theorem of Lee
\cite{Lee} to deduce from Theorem~\ref{regular} the conjecture of
Sturmfels and Sullivant \cite{SS} on normality of the cut semigroup.
We then show that in Theorem~\ref{main} the assumption of planarity
can be replaced by the exclusion of $K_5$ as a minor of the
underlying graph.

\FloatBarrier
\section{Notation and terminology}\label{sec:notation}

\subsection{Graphs, walks and cuts}

All graphs are finite. We count loops and digons as cycles
of lengths $1$ and $2$, respectively. Parallel edges are
distinguished throughout. An \emph{odd cut} is a cut both of
whose shores have odd order. We use $\dd$ for symmetric
difference, so $\delta_G(X)\dd\delta_G(Y)=\delta_G(X\dd Y)$.

We work on the sphere. In counting edges on a face we count occurrences
on all its boundary walks. In a loopless two-connected plane graph the
facial boundaries are cycles and the faces incident with any
vertex are distinct.

\subsection{Sums on walks}

We add $0,1$-vectors coordinatewise modulo $2$. For such a vector
$b$, let $\supp(b)$ denote its support and $|b|$ its weight.

\begin{lemma}\label{parity}
Let $G$ be a graph and let each edge $e$ have a label $\ell(e)$
in $\wordset{m}$, where $m$ is a positive integer. The sum of the
labels on each cycle is $0$ if and only if there are vectors
$p(v)\in\wordset{m}$ at the vertices such that
$\ell(uv)=p(u)+p(v)$ for each edge $uv$.
For a plane graph, it suffices to check that the sum of the labels
on the boundary of every face is $0$, counting occurrences.
\end{lemma}

\begin{proof}
Necessity follows by summing around a cycle. Conversely, all
closed walks have sum $0$, by decomposition into cycles and
returns along single edges. Thus in each component the sum along
a path from a fixed vertex to $v$ defines $p(v)$ independently
of the path, and $\ell(uv)=p(u)+p(v)$. For a plane graph the
last assertion follows by summing the facial boundaries on one
side of a cycle.
\end{proof}

In particular, an edge set is a cut if and only if it meets
each cycle evenly.

For a signed graph $(G,\sigma)$, let $\epsilon$ be the indicator
of $E^-_\sigma$. For a walk $L$, let $\epsilon(L)$ be
the sum of these indicators modulo $2$, counting repetitions.
Thus the sign of $L$ is $(-1)^{\epsilon(L)}$.

If $\sigma'$ is obtained from $\sigma$ by switching
at all vertices of $Z$, then
\[
                 E^-_{\sigma'}=E^-_\sigma\dd\delta_G(Z).
\]
Thus, by Lemma~\ref{parity}, two signatures are switching equivalent
if and only if they give the same sign to each cycle. This is
Zaslavsky's characterization of switching equivalence \cite{Zas}.
For a plane graph it suffices to compare the signs on the facial
boundaries, counting all edge occurrences.

When working with edge sets we identify a signature with its set of
negative edges. In particular, a signature of $(G,\sigma)$ will mean
a set $S=E^-_{\sigma'}$ with $\sigma'$ switching equivalent to
$\sigma$. Equivalently, $S$ meets every positive cycle evenly and
every negative cycle oddly. Following \cite{NY3,NY4}, a packing
of $l$ signatures consists of $l$ signatures switching equivalent
to $\sigma$ whose sets of negative edges are pairwise disjoint.
The largest such $l$ is the \emph{packing number} $\rho(G,\sigma)$,
with value infinity if all cycles are positive.

\subsection{The four colors and the three nonzero vectors}\label{sec:tait}

For the converse of Tait's reformulation we may assume that
$G$ is a connected loopless plane graph with at least one edge.
Adding a vertex in each face and joining it to every vertex
occurrence on the boundary gives a plane triangulation $L$,
possibly with parallel edges. Its dual is cubic and bridgeless.
A proper $3$-edge-coloring of the dual with the three nonzero
vectors of $\wordset{2}$ labels the edges of $L$ so that the
sum on each face is $0$. By Lemma~\ref{parity} these labels are
the sums of the colors at the ends of the edges for some coloring
of $V(L)$ by $\wordset{2}$. As all labels are nonzero, this gives
a proper four-coloring of $L$ and hence of $G$.

\subsection{A path using at most three colors within a Kempe class}\label{sec:chain}

The role of the color $h(a)$ can be seen by reading a walk from
$t$ to $a$ and adding $h(a)$ at the end of its list of colors.
We wish to have at most three colors on this extended list.

\begin{figure}[htbp]
\centering
\begin{tikzpicture}[graph,x=1.03cm]
\foreach \y in {0,-1.05}{
 \draw (-.8,\y)--(7.5,\y);
 \foreach \x/\col/\name in {1/sea/\beta,2/gold/\gamma,3/sea/\beta,4/gold/\gamma,5/iris/\delta,6/sea/\beta}{
  \node[circle,fill=\col!10,draw=\col,minimum size=6.2mm,inner sep=0pt] at (\x,\y) {$\name$};}
 \node[tag] at (-.8,\y) {$\cdots$}; \node[tag] at (7.5,\y) {$\cdots$};}
\node[circle,draw=rust,fill=rust!10,minimum size=6.2mm,inner sep=0pt] at (0,0) {$\alpha$};
\node[circle,draw=iris,fill=iris!10,minimum size=6.2mm,inner sep=0pt] at (0,-1.05) {$\delta$};
\foreach \x/\name in {0/i-1,1/i,4/j,5/j+1} \node at (\x,.63) {$\name$};
\draw[iris,line width=1pt] (1,.39)--(6.6,.39);
\draw[iris,line width=1pt] (0,-1.46)--(6.6,-1.46);
\node[anchor=east] at (-1.1,0) {Before};
\node[anchor=east] at (-1.1,-1.05) {After};
\end{tikzpicture}
\caption{Extending the part of the list using three colors.}
\label{fig:turns}
\end{figure}
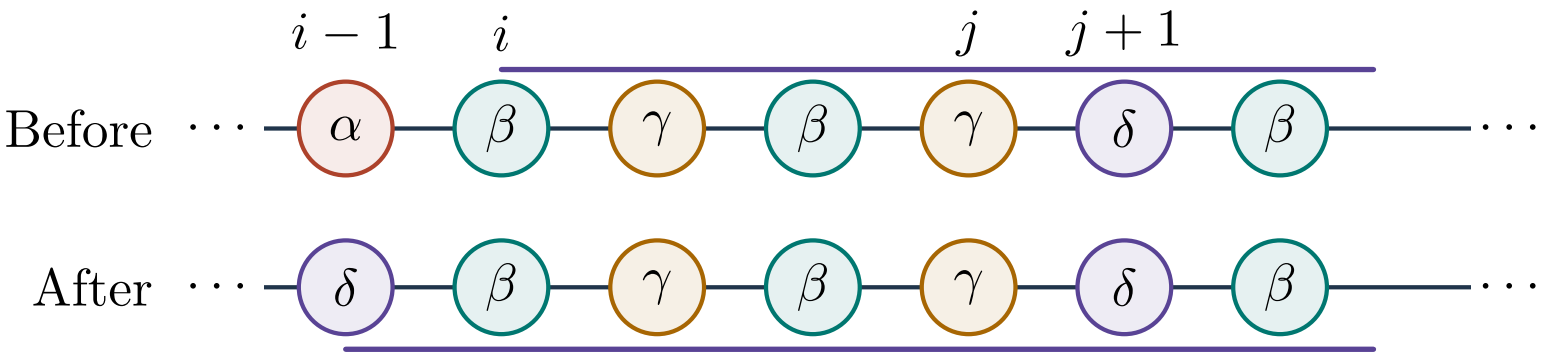

\begin{proof}[Proof of \theoremA]
We allow Kempe interchanges only on components disjoint from $A$.
For each coloring so obtained we consider walks $v_1,\ldots,v_m$
from $v_1=t$ to a vertex $v_m=a$ of $A$, with no earlier vertex
in $A$. Let $c_j$ be the color of $v_j$ for $1\leq j\leq m$,
and let $c_{m+1}=h(a)$. An index $j$, $1<j\leq m$, is a
\emph{turn} if $c_{j-1},c_j,c_{j+1}$ are pairwise distinct.
In particular, there may be a turn at $a$.

Among all such colorings and walks we minimize the number of
turns and then, in lexicographic order, the list of their positions
starting at $t$. Let $i$ be the first index for which the list
$c_i,\ldots,c_{m+1}$ uses at most three colors. Subject to the
first two choices we minimize $i$.

Suppose that $i>1$. Then all three colors occur in this final
part of the list, and $\alpha=c_{i-1}$ is a fourth color.
Let $\beta=c_i$, $\gamma=c_{i+1}$, and let $j+1$ be the first
position after $i$ at which the third color $\delta$ occurs.
The colors from $i$ to $j$ alternate between $\beta$ and $\gamma$.
Thus $i$ and $j$ are consecutive turns. We may have $j=m$.

We claim that a component of colors $\alpha,\delta$ meeting
$v_1,\ldots,v_{i-1}$ meets neither $A$ nor the rest of the walk.
Suppose otherwise, and let $v_p$, $p<i$, be in this component.
If the component meets $A$, we follow the walk up to $v_p$
and then a path in the component to its first vertex $b$ in $A$,
appending $h(b)$ to the list of colors. Otherwise the component
meets the walk again at some $v_\ell$ with $\ell>j$, since only
$\beta,\gamma$ occur from $i$ to $j$. We replace the portion
from $v_p$ to $v_\ell$ by a path in the component.

In either case the portion replaced contains the two turns
$i,j$, and only the ends of the new portion can be turns.
Equality in the number of turns therefore requires a turn at
each end and no old turn other than $i,j$ in the replaced
portion. The first change in the list of positions then replaces
$i$ by $p<i$, a contradiction.

We interchange $\alpha,\delta$ on all components of these
colors meeting $v_1,\ldots,v_{i-1}$. By the claim, $A$ and
the rest of the walk are unchanged. On the prefix we have
simply permuted two colors. Since this permutation fixes
$\beta,\gamma$, all turns stay in their positions. But now
$v_{i-1}$ has color $\delta$, so the list starting at $i-1$
uses only $\beta,\gamma,\delta$, contrary to the choice of
$i$ (Figure~\ref{fig:turns}).

Thus $i=1$. The extended list uses at most three colors,
including $f(a)$ and $h(a)$, and the walk contains an $at$-path.
\end{proof}

\Needspace{8\baselineskip}
For two distinct vertices $s,t$ we can find an $st$-path using
at most three colors while keeping the colors of a given clique
$W$ fixed. In the sequence given by \theoremA{} for $A=\{s\}$,
whenever an interchange meets $W$, we interchange the same two
colors on all the other components of these colors. None meets
$W$, since $W$ is a clique. This amounts to a permutation of
the colors, which we follow in the subsequent interchanges.

\hypertarget{terminalB}{}
\begin{terminalB}
Let $q\geq3$ and $k\geq1$ be integers. Let $X$ be a connected
graph with a proper $q$-coloring and let $k$ vertices of $X$ be
specified. After a sequence of Kempe interchanges there is a
connected subgraph containing these vertices and using at most
$k+1$ colors.
\end{terminalB}

\begin{proof}
We start with one specified vertex and a set $S$ of two colors
including its color. Let $A$ be the vertex set of the connected
subgraph so far obtained, with all its colors in $S$. For each
$a\in A$ we let $h(a)$ be a color in $S$ different from the
color of $a$. By \theoremA{} we can join a specified vertex
outside $A$ to this subgraph while keeping all colors on $A$
fixed. Each step adds at most one color to $S$, so at the end
$|S|\leq 2+(k-1)=k+1$.
\end{proof}

\subsection{An example with many equivalence classes}\label{sec:classes}

As observed by van den Heuvel (see \cite{FJP}), the proper
three-colorings of the triangular prism form two Kempe equivalence
classes. Feghali, Johnson and Paulusma \cite{FJP} proved that
the triangular prism is the only connected three-colorable cubic
graph with more than one such class. We use this example to
construct, for each positive integer $n$, a connected graph
with exactly $2^n$ Kempe equivalence classes
of proper four-colorings.

In a triangular prism, let $a_1,a_2,a_3$ be the vertices of one
triangle, and $b_1,b_2,b_3$ those of the other, indexed so that
$a_i b_i$ is an edge for $i=1,2,3$. We add a vertex $w$ adjacent
to all six vertices. After naming the colors so that $w$ has
color $4$ and $a_i$ has color $i$, the possible lists of colors
on $(b_1,b_2,b_3)$ are
\[
                            (2,3,1)\quad\text{and}\quad(3,1,2).
\]
In either case each pair of colors induces a connected subgraph.
Thus a Kempe interchange only permutes the names of the colors
and cannot change the normalized list.

We now use $n$ disjoint copies of this graph, with added vertices
$w_1,\ldots,w_n$, and join $w_i$ to $w_{i+1}$ for $1\leq i<n$.
In each copy the two-color subgraph is still connected within
that copy, so any Kempe interchange on the whole graph either
acts throughout this two-color subgraph or misses it. The normalized
list in each copy is therefore unchanged. Any choice of the $n$
lists is realized by permuting the palettes separately so that the
ends of each added edge have different colors.

Conversely, let two colorings have the same normalized lists.
We can make them agree on the copies in order. When we reach
the $i$th copy, we first make the colors of $w_i$ agree. If a
change is needed, we interchange its current and desired colors
on the component containing $w_i$. For $i>1$ neither color is
the color already fixed at $w_{i-1}$, so no earlier copy changes.
A transposition of two of the other three colors within this copy
is now a single interchange, since their subgraph is connected
and cannot leave through $w_i$. We can therefore make the colors
on the first triangle agree. The normalized list then gives
agreement on the other triangle as well. This proves that each
choice of lists determines exactly one class.

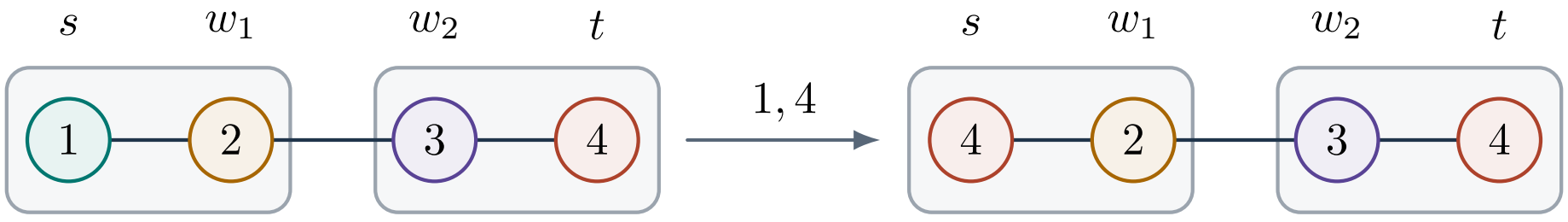
\begin{figure}[htbp]
\centering
\begin{tikzpicture}[graph]
\foreach \s/\mode in {0/0,7/1}{
\begin{scope}[xshift=\s cm]
\foreach \x/\z in {-1/1,1/2}{
 \filldraw[draw=ink!45,fill=ink!4,rounded corners=5pt]
 ({1.43*\x-1.10},-.56) rectangle ({1.43*\x+1.10},.56);}
\draw (-2.05,0)--(2.05,0);
\foreach \x/\u/\z/\col in {2.05/t/4/rust,-.79/{w_1}/2/gold,.79/{w_2}/3/iris}{
\node[circle,minimum size=6.4mm,inner sep=0pt,draw=\col,fill=\col!9] at (\x,0) {$\z$};
\node at (\x,.89) {$\u$};}
\node at (-2.05,.89) {$s$};
\ifnum\mode=0
\node[circle,minimum size=6.4mm,inner sep=0pt,draw=sea,fill=sea!9] at (-2.05,0) {$1$};
\else
\node[circle,minimum size=6.4mm,inner sep=0pt,draw=rust,fill=rust!9] at (-2.05,0) {$4$};
\fi
\end{scope}}
\draw[move] (2.75,0)--node[above] {$1,4$}(4.25,0);
\end{tikzpicture}
\caption{A Kempe interchange on one side of a bridge.}
\label{fig:classes}
\end{figure}

For $n\geq2$, the edge $w_1w_2$ is a bridge. Let $s$ and $t$ be
vertices of the prisms in the first and second copies, respectively.
Figure~\ref{fig:classes} shows the case $n=2$. Each shaded rectangle
represents one copy, of which only the two vertices on the path
$s,w_1,w_2,t$ are shown. For either choice of the list in each
copy, we may rename the colors in the two copies so that
$s,w_1,w_2,t$ have colors $1,2,3,4$, respectively. The colors on
the remaining copies can then be named in order along the path
of the vertices $w_i$. Every $st$-path contains both
ends of the bridge, so initially every such path uses all four
colors. The component of colors $1$ and $4$ containing $s$ stays
in the first copy because the bridge has colors $2$ and $3$
at its ends. Interchanging $1$ and $4$ on that component gives
the path $s,w_1,w_2,t$ the colors $4,2,3,4$, leaving $t$ fixed.

\Needspace{11\baselineskip}
\subsection{The edge-coloring consequence}

We apply \theoremA{} to the line graph of a multigraph.

\begin{corollary}\label{line}
Let $q\geq3$ and let $D$ be a connected loopless multigraph with
a proper $q$-edge-coloring. Let $E_0$ be a nonempty set of edges
whose colors belong to a pair of colors $b,c$, and let $f$ be an
edge of $D$. After Kempe interchanges leaving the colors on $E_0$
unchanged throughout, there is a connected subgraph containing
$f$ and some edge of $E_0$ and using at most one color besides
$b,c$.
\end{corollary}

\begin{proof}
If $f\notin E_0$, we apply \theoremA{} in the line graph with
$A=E_0$ and $t=f$. For each edge in $E_0$ the second color is
the other one of $b,c$. If $f\in E_0$, the edge $f$ suffices.
\end{proof}

For two edges $e,f$, the choice $E_0=\{e\}$ gives a connection
using at most three colors. As in the clique version of
\theoremA{}, we may instead keep all colors at a given vertex of
$D$ fixed, since the incident edges form a clique in the line graph.

We shall need two edges to remain connected after the deletion
of a perfect matching. We may also need a connection along
a given walk. Parallel edges always leave at least one edge.
By fixing the color of a second edge in Corollary~\ref{line}
we can allow one exception.

\begin{corollary}\label{marked}
Let $D$ be a connected loopless $4$-regular multigraph with a
proper $4$-edge-coloring. Let $e,f$ be two edges, possibly equal,
and let $Q$ be a walk starting at an end of $e$, possibly of
length $0$. We assume that at most one edge of $Q$ has no
parallel edge in $D$.

After Kempe interchanges there is a color class $N$ such that
$e,f$ and all vertices of $Q$ belong to the same component of
$D-N$. Moreover, $N$ is a perfect matching and each edge of
$D-N$ lies on a cycle.
\end{corollary}

\begin{proof}
Let $E_0$ consist of $e$ and the edge of $Q$ without a parallel
edge, if there is one. Let $b,c$ be two colors such that
each edge of $E_0$ has color $b$ or $c$. By Corollary~\ref{line}
we can join $f$ to some edge of $E_0$ using at most one color
besides $b,c$, without changing any color on $E_0$. For $N$ we
use the class of a color different from $b,c$ and missing from
this connection. Thus $N$ misses every edge of $E_0$. Since $N$
is a perfect matching, each edge of $Q$ in $N$ can be replaced by
a parallel edge outside $N$. Hence all edges of $E_0$ are in
the component of $e$ in $D-N$, and so is $f$. Finally, any
two remaining colors form a union of cycles.
\end{proof}

\FloatBarrier
\subsection{A consequence of Euler's formula}\label{sec:corners}

In Part~I the edge weights sum to $q$ on each face, and in
Part~II they sum to $q$ at each vertex. When all weights are
$1$ or $2$, we shall use the following count.

Let $F(L)$ be the set of faces of a plane graph $L$.
A \emph{corner} is a sector between consecutive edges at a vertex.
It belongs to the vertex and to the face in that sector.
For five edges $e_1,\ldots,e_5$ in cyclic order at a vertex or
around a face, the corner \emph{opposite} $e_1$ is the one
bounded by $e_3,e_4$.

\begin{lemma}\label{corners}
Let $q\geq5$ be an integer. Let $L$ be a connected loopless plane
multigraph of minimum degree at least $3$, with every face
bounded by a cycle of length at least $3$. Each edge has weight
$1$ or $2$. Let $\mathcal A,\mathcal B$ be the sets $V(L),F(L)$
in either order. The size of a vertex is its degree and the size
of a face is the length of its boundary. We assume that the sum of
the weights of the edges incident with each member of $\mathcal B$
is $q$. Then at least one of the following holds.
\begin{enumerate}
\setlength{\itemsep}{1pt}\setlength{\parsep}{0pt}
\item An edge of weight $2$ is incident with a member of
$\mathcal A$ of size $3$ or $4$.
\item An edge is incident with two members of $\mathcal A$ of
size $3$.
\item A member of $\mathcal A$ of size $5$ has an incident edge
of weight $2$ for which the two edges bounding the opposite
corner have total weight at least $q-2$.
\end{enumerate}
\end{lemma}

\begin{proof}
Suppose none of the three configurations occurs. We give each
vertex and each face of size $d$ a charge of $3(d-4)$. By Euler's
formula the total charge is $-24$.

At each corner we transfer one unit from $\mathcal B$ to
$\mathcal A$ if the member of $\mathcal A$ has size $3$, and
one unit from $\mathcal A$ to $\mathcal B$ if the two edges
bounding the corner have total weight at least $q-2$. These two
cases are disjoint. Indeed, in the first case both weights are
$1$, whereas $q-2\geq3$.

In $\mathcal A$ a member of size $3$ receives three units and
one of size $4$ sends none. A member of size $5$ sends at most
three units. Indeed, if at most one edge has weight $2$, only
the two corners at such an edge can send a unit. Otherwise,
the corners opposite two edges of weight $2$ send nothing, by
the absence of the third configuration. Figure~\ref{fig:corners}
illustrates the latter case for $q=5$. The numbers on the outside
are the edge weights and the circled numbers give the charge sent
at each corner. For $d\geq6$ the initial charge is at least $d$.

\begin{figure}[htbp]
\centering
\begin{tikzpicture}[graph]
\begin{scope}[xshift=-3.3cm]
\foreach \i/\a/\b/\n/\value/\col in
 {1/90/54/2/1/rust,2/18/-18/2/1/rust,3/-54/-90/1/0/ink,
  4/-126/-162/1/0/ink,5/-198/-234/1/1/ink}{
 \draw[\col,line width={.65pt+.5pt*(\n-1)}] (0,0)--(\a:1.75);
 \node[dot] at (\a:1.75) {};
 \node at (\a:2.08) {$\n$};
 \node[circle,fill=sea!9,draw=sea,inner sep=2pt] at (\b:1.01) {$\value$};}
\node[dot] at (0,0) {};
\node[panel] at (0,-2.36) {A vertex of degree $5$};
\end{scope}
\begin{scope}[xshift=3.3cm]
\foreach \a/\b/\n/\value/\col in
 {126/90/2/1/rust,54/18/2/1/rust,-18/-54/1/0/ink,
  -90/-126/1/0/ink,-162/-198/1/1/ink}{
 \draw[\col,line width={.65pt+.5pt*(\n-1)}] (\a:1.82)--({\a-72}:1.82);
 \node at (\b:1.83) {$\n$};
 \node[circle,fill=sea!9,draw=sea,inner sep=2pt] at ({\a-72}:1.04) {$\value$};}
\foreach \a in {126,54,-18,-90,-162}\node[dot] at (\a:1.82) {};
\node[panel] at (0,-2.36) {A face of length $5$};
\end{scope}
\end{tikzpicture}
\caption{The charge at the five corners.}
\label{fig:corners}
\end{figure}
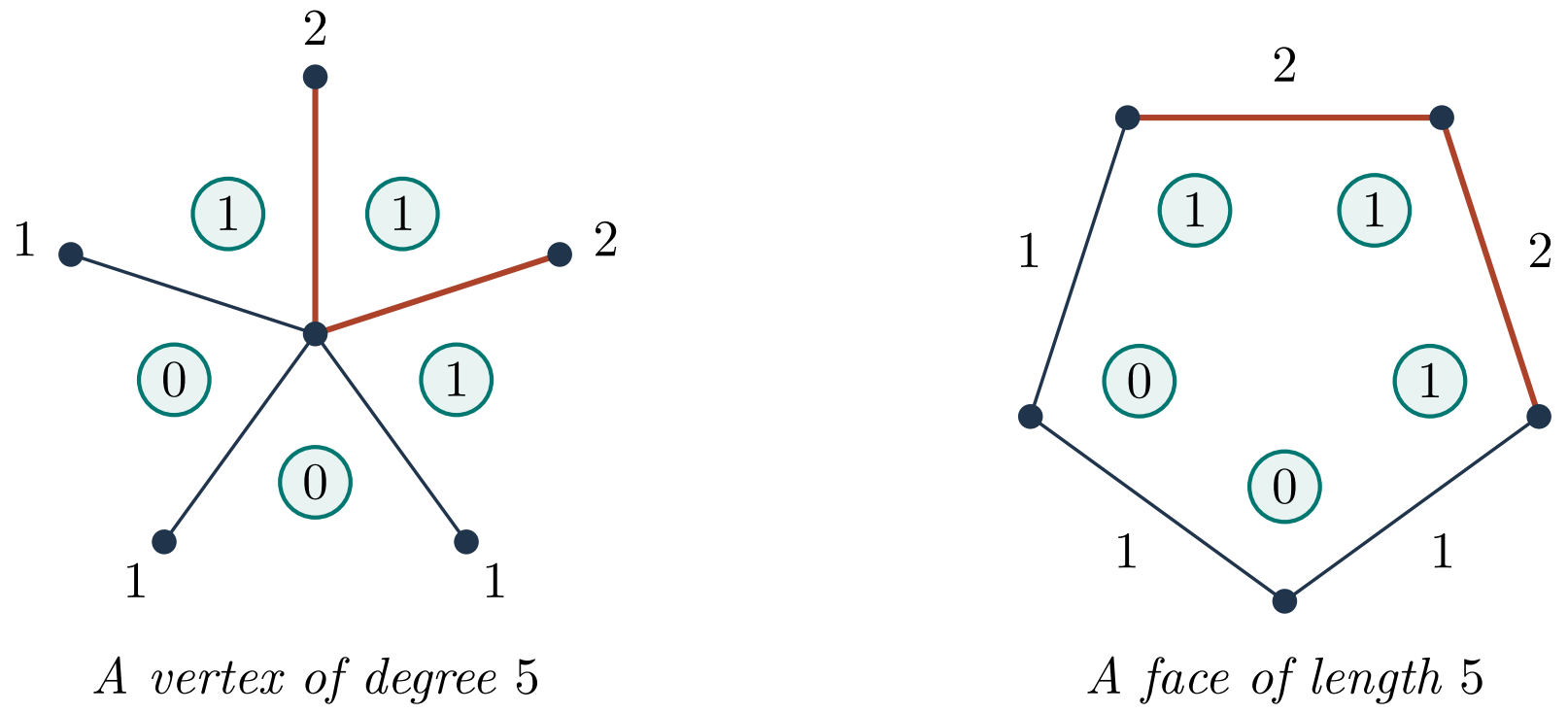

In $\mathcal B$ a member of size $3$ receives three units, since
any two weights sum to at least $q-2$. A member of size $4$
sending a unit at a corner has both weights there equal to $1$,
so it receives a unit at the opposite corner. For $d\geq5$ the
second configuration is excluded, so no two consecutive corners
send a unit. Thus at most $\lfloor d/2\rfloor\leq3(d-4)$ units
are sent. All final charges are nonnegative, a contradiction.
\end{proof}

\subsection{The choice of four faces or four vertices}\label{sec:four}

In Part~I an edge weight will be the length of a path whose
internal vertices have degree $2$. In Part~II it will be the
number of parallel edges replaced by a single edge.

\begin{lemma}\label{four}
Let $q\geq4$ be an integer. Let $L$ be a connected loopless plane
multigraph of minimum degree at least $3$, with every face
bounded by a cycle of length at least $3$. Let $\mathcal A$
and $\mathcal B$ be $V(L)$ and $F(L)$ in either order. The edges
have positive integral weights, with sum $q$ at each member of
$\mathcal B$. We assume that any two distinct members $U,V$ of
$\mathcal B$ are incident with at most one common edge. Let
$m(U,V)$ be its weight if it exists, and $0$ otherwise.

There are distinct $X,U,V,Y\in\mathcal B$ such that $X,Y$ are
incident with a common $A\in\mathcal A$,
\begin{equation}\label{fourweights}
 1\leq m(X,U)\leq m(U,V),\qquad 1\leq m(V,Y)\leq m(U,V),
 \qquad m(U,V)+m(U,Y)\geq2,
\end{equation}
and at least one of the following holds.
\begin{enumerate}
\setlength{\itemsep}{1pt}\setlength{\parsep}{0pt}
\item $q=4$.
\item $m(U,V)+m(U,Y)+m(X,Y)\geq3$.
\item There is a fifth member $W$ of $\mathcal B$ such that
$m(X,W)$ and $m(W,Y)$ are positive and their sum is at least
$q-2$.
\end{enumerate}
\end{lemma}

\begin{proof}
For two members $U,V$ of $\mathcal B$ with a common edge, we
denote that edge by $UV$. At a member of either family the
members of the other family occur without repetition in the
cyclic order.

We first explain how to complete any edge $UV$ to three edges
$XU,UV,VY$ with $X,Y$ incident with a common member of $\mathcal A$.
Let $A$ be a member of $\mathcal A$ incident with $UV$. If $A$
has size at least $4$, the four consecutive members $X,U,V,Y$
at $A$ have the desired property. If $A$ has size $3$, let
$Y$ be its third incident member. Let $A'$ be the other member
of $\mathcal A$ incident with $UY$. At $A'$ the neighbor of $U$
other than $Y$ in the cyclic order is denoted by $X$. If $X=V$,
the same two edges $UV,UY$ would bound corners at $U$ on both
sides, contrary to $U$ having size at least $3$. Thus the four
members are distinct, and $X,Y$ are incident with $A'$. If $A'$
also has size $3$, then $XY$ is an edge.

Let $UV$ have maximum weight. In either construction the weights
of $XU$ and $VY$ are at most that of $UV$. If this weight
is at least $3$, the last inequality and the second conclusion
follow at once. For $q=4$ a maximum weight of $2$ gives
\eqref{fourweights} and the first conclusion.
If $q=4$ and all weights are $1$, each member of $\mathcal B$
has size $4$. Some member of $\mathcal A$ has size $3$, since
otherwise each family has at most $|E(L)|/2$ members, contrary
to Euler's formula. The construction at a member of size $3$
gives both $UV$ and $UY$, as required.

We may now assume that $q\geq5$ and that all weights are $1$ or
$2$. We apply Lemma~\ref{corners}. If an edge $UV$ of weight $2$
is incident with a member of $\mathcal A$ of size $3$ or $4$,
the construction there gives $UY$ or $XY$, respectively.
Thus \eqref{fourweights} and the second conclusion hold.

We may therefore assume that every edge incident with a member
of $\mathcal A$ of size $3$ or $4$ has weight $1$. If two
members of size $3$ share an edge $UY$, let $V$ and $X$ be
their respective third members of $\mathcal B$. As above $V$
and $X$ are distinct. All five edges $XU,UV,VY,UY,XY$ have
weight $1$, giving \eqref{fourweights} and the second conclusion.

In the last case of Lemma~\ref{corners}, let $X,U,V,Y,W$ occur
in this cyclic order at the member of size $5$, where $UV$ has
weight $2$. The two edges bounding the opposite corner are $XW$
and $WY$. Since $UV$ has maximum weight, \eqref{fourweights}
holds, and Lemma~\ref{corners} gives $m(X,W)+m(W,Y)\geq q-2$.
\end{proof}

\FloatBarrier
\part*{I.\quad The homomorphism proof}
\section{The coordinates of a homomorphism}\label{sec:words}

\subsection{One more coordinate}

The two adjacency rules for $\SPC(k)$ can be expressed by a
single condition if we allow one more coordinate. This also
works for the two edges of $\SPC(1)$. For an integer $k\geq1$,
let $q=k+1$. We call a $0,1$-vector a \emph{word}.

Let $\one$ denote the vector of length $q$ whose entries are all $1$.
For an assignment $f$ of vectors in $\wordset{q}$ to the vertices
of a signed graph, the vector on an edge $e=uv$ is
\begin{equation}\label{be}
                   b(e)=f(u)+f(v)+\epsilon(e)\one.
\end{equation}
The last coordinate will record whether we switch at a vertex.
In the resulting description all $q$ coordinates play the same role.

The equivalence of the first and third assertions of the next
lemma is the characterization by signatures. For its origin
we refer to Guenin \cite[Proposition~3.1]{GueCover}. For a map
to $\SPC(q-1)$, the formulation in terms of $q-1$ edge-disjoint
signatures is given in \cite[Theorem~2.4]{NRS} for signed
bipartite graphs when $q$ is even and for signed graphs switching
equivalent to an all-negative graph when $q$ is odd. The
partition formulation is given in \cite{CNS}.

\Needspace{10\baselineskip}
\begin{lemma}\label{unit}
Let $q\geq2$ be an integer and let $(G,\sigma)$ be a signed graph.
The following three assertions are equivalent.
\begin{enumerate}
\item The signed graph maps to $\SPC(q-1)$.
\item There is an assignment $f$ of words of length $q$ to the vertices
such that \eqref{be} is a unit vector on every edge.
\item The edges of $G$ can be partitioned into $q$ signatures of
$(G,\sigma)$, allowing empty sets.
\end{enumerate}
\end{lemma}

\begin{proof}
We use the labeling of the pairs in Figures~\ref{fig:spc}
and~\ref{fig:clebsch}. Each word $f(v)$ has a unique expression
\[
                     f(v)=(p(v),0)+z(v)\one,
\]
where $z(v)$ is its last entry and $p(v)$ has length $q-1$.

We switch at the vertices with $z(v)=1$. For an edge $e=uv$,
let $\epsilon'(e)=\epsilon(e)+z(u)+z(v)$ be its new sign indicator.
Then
\[
           b(e)=(p(u)+p(v),0)+\epsilon'(e)\one .
\]
Thus $b(e)$ is a unit vector precisely when $p(u)$ and $p(v)$
differ in one coordinate if $\epsilon'(e)=0$, and in all
coordinates if $\epsilon'(e)=1$. This proves the equivalence of
the first two assertions, including the case of the signed digon.

For coordinate $i$ let $Z_i$ consist of the vertices with $f(v)_i=1$.
The set of edges with $b(e)_i=1$ is $E^-_\sigma\dd\delta_G(Z_i)$.
Unit vectors therefore give a partition into signatures. Conversely,
if the parts are $E^-_\sigma\dd\delta_G(Z_i)$, assigning to each vertex
the indicators of membership in the $Z_i$ gives the required words.
\end{proof}

There is also a formulation on the integer grid in
every dimension. For an integer $k\geq2$ and two points of
$\mathbb Z^k$ with difference $(a_1,\ldots,a_k)$, the residue of
\[
                      \sum_{i=1}^k a_i^{\,2^{k-1}}\pmod {2^k}
\]
is the number of coordinates in which the two points have different
parities. Indeed, modulo $2^k$ each even integer contributes $0$
and each odd integer contributes $1$ by Euler's theorem. Since
$k<2^k$, a signed graph maps to
$\SPC(k)$ if and only if, after switching, its vertices can be
represented by distinct points of $\mathbb Z^k$ so that this
residue is $1$ on positive edges and $k$ on negative edges.
For $k=2$ we recover the squared distances of Figure~\ref{fig:grid}
when we forget the signs of the target.

\subsection{Cycles mapping to a signed projective cube}

\begin{lemma}\label{cycles}
Let $k\geq1$ be an integer. A positive cycle maps to $\SPC(k)$
if and only if its length is even. A negative cycle maps to
$\SPC(k)$ if and only if its length is at least $k+1$ and has
the parity of $k+1$.
\end{lemma}

\begin{proof}
On a cycle a signature is an edge set of even size if the cycle
is positive and of odd size if it is negative. By Lemma~\ref{unit}
we need a partition into $k+1$ such sets. In the positive case this
is possible precisely for even length, when one part may contain
all the edges. In the negative case we need
at least $k+1$ edges and, when the parity is correct, we may
use $k$ singletons and the set of remaining edges.
\end{proof}

In the language of \cite{NY3,NY4}, under the cycle
conditions of Lemma~\ref{cycles}, a signed graph $(G,\sigma)$
maps to $\SPC(k)$ if and only if $\rho(G,\sigma)\geq k$.
Indeed, given $k$ disjoint signatures, the remaining edges meet
each positive cycle evenly and each negative cycle oddly, so
they form the last signature. The converse follows from
Lemma~\ref{unit}.

For $k=1$ both the cycle condition and the existence of a map
to the signed digon are equivalent to bipartiteness.

For $t\geq1$ the lemma gives the odd girth of $\PC(2t)$. Indeed, after
switching $\SPC(2t)$ to the all-negative signing, any odd cycle
of $\PC(2t)$ is negative and hence has length at least $2t+1$.
Changing the $2t$ coordinates one at a time, starting with the
zero vector, and returning along the edge between complementary
vectors gives a cycle of length $2t+1$.

\subsection{Lengths on the edges}

In the induction we shall have used one coordinate on some edges.
Those edges will have length $0$ for the remaining coordinates.
It is convenient to allow every nonnegative integral length.
For an edge $e$ let $h(e)$ be its length, also called its weight.
For a walk $L$, let $h(L)$ be the sum of the lengths of its edges,
counted with repetitions. Unless otherwise stated, each edge has
length $1$.

\Needspace{13\baselineskip}
\begin{theorem}\label{words}
Let $q\geq3$ be an integer. Let $(G,\sigma)$ be a signed planar
multigraph with a nonnegative integer $h(e)$ assigned to each edge
$e$. If each positive closed walk has even weight
and each negative closed walk has weight at least $q$ and congruent
to $q$ modulo $2$, then there exist words $f(v)\in\wordset{q}$ such that,
for every edge $e=uv$,
\begin{equation}\label{weights}
  b(e)=f(u)+f(v)+\epsilon(e)\one,\qquad
  |b(e)|\leq h(e),\qquad |b(e)|\equiv h(e)\pmod 2 .
\end{equation}
If words have already been assigned to the vertices
of one negative cycle of weight $q$ and satisfy \eqref{weights}
on the edges of that cycle, they can be extended to all vertices
of $G$.
\end{theorem}

We call an assignment of words satisfying \eqref{weights} on all
edges a \emph{solution}.

It suffices to check the hypotheses on cycles, by decomposition
of closed walks. In particular, a negative closed walk contains
a negative cycle of no greater weight.

The necessity of the conditions can also be read from
\eqref{weights}. The sum of the vectors $b(e)$ along a closed
walk $L$ is $\epsilon(L)\one$. If $L$ is negative, each coordinate
occurs an odd number of times in this sum, so $h(L)\geq q$.
The parity of the sum of the weights $|b(e)|$ is the parity of
the weight of their vector sum, which gives the two parity conditions.

We call a negative cycle of weight $q$ \emph{tight}. On a tight
cycle $C$ each coordinate occurs at least once, while
\[
                 q\leq \sum_{e\in E(C)}|b(e)|
                     \leq\sum_{e\in E(C)}h(e)=q.
\]
Thus every coordinate occurs once and $|b(e)|=h(e)$ on every
edge of $C$.

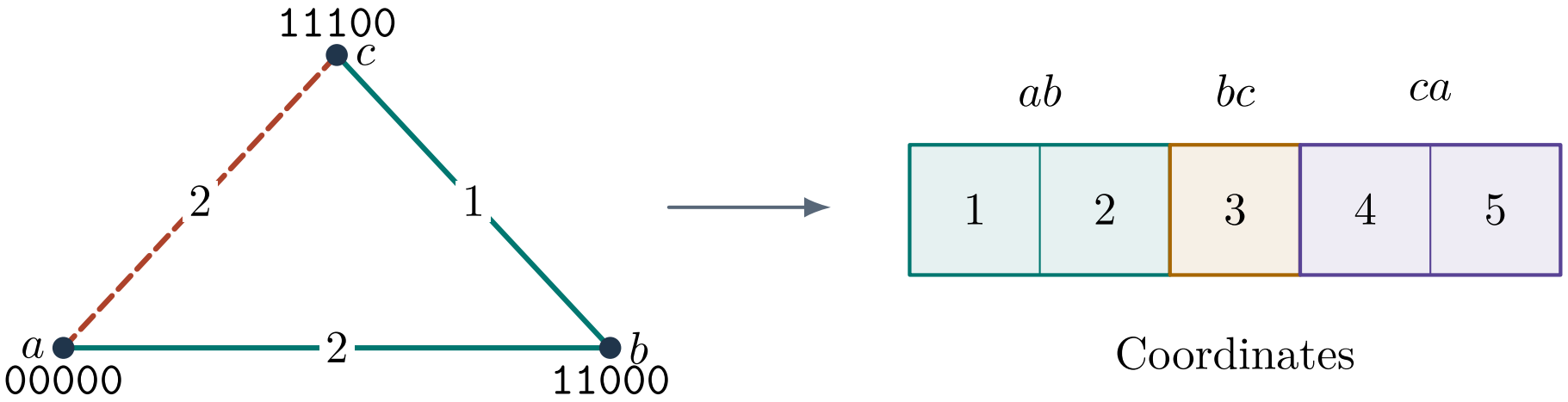
\begin{figure}[htbp]
\centering
\begin{tikzpicture}[graph]
\coordinate (a) at (0,0); \coordinate (b) at (4.2,0);
\coordinate (c) at (2.1,2.25);
\draw[plus] (a)--node[tag] {$2$} (b)--node[tag] {$1$}(c);
\draw[minus] (c)--node[tag] {$2$}(a);
\foreach \p/\u/\where in {a/00000/below,b/11000/below,c/11100/above}{
 \node[dot] at (\p) {}; \node[\where] at (\p) {$\bin{\u}$};}
\draw[move] (4.65,1.08)--(5.9,1.08);
\begin{scope}[xshift=6.5cm,yshift=.01cm]
\foreach \n/\col/\name/\start/\end in {1/sea/{ab}/0/2,2/gold/{bc}/2/3,3/iris/{ca}/3/5}{
 \filldraw[fill=\col!10,draw=\col] (\start,.55) rectangle (\end,1.55);
 \node at ({(\start+\end)/2},1.97) {$\name$};}
\foreach \i in {1,...,5}\node at (\i-.5,1.05) {$\i$};
\draw[thin,sea] (1,.55)--(1,1.55);
\draw[thin,iris] (4,.55)--(4,1.55);
\node at (2.5,-.05) {Coordinates};
\end{scope}
\node[left] at (a) {$a$}; \node[right] at (b) {$b$}; \node[right] at (c) {$c$};
\end{tikzpicture}
\caption{A tight negative triangle of weight $5$.}
\label{fig:tight}
\end{figure}

In the triangle of Figure~\ref{fig:tight} the edges $ab,bc,ca$
have lengths $2$, $1$ and $2$, respectively. The only negative
edge is $ca$. Its vector is
$\bin{11100}+\bin{00000}+\bin{11111}=\bin{00011}$.
Thus $ab$ accounts for the first two coordinates, $bc$ for
the third and $ca$ for the last two.

For two solutions on $C$, the supports of the vectors
on corresponding edges have the same size and each family partitions
the coordinates. Bijections between corresponding supports together
give a permutation of all coordinates. After this permutation the
two solutions have equal edge vectors. A translation, that is, the
addition of a fixed word to every vertex word, makes the solutions
agree at one vertex. Equation~\eqref{be} then makes them agree at
each successive vertex. Both operations preserve \eqref{weights}
throughout the graph. This proves the extension assertion as soon
as existence has been proved.

\FloatBarrier
\begin{lemma}\label{subdivide}
Let $q\geq3$ be an integer. Suppose every signed planar graph
whose cycles map to $\SPC(q-1)$ maps to $\SPC(q-1)$. Then every
signed planar graph with nonnegative integral edge lengths
satisfying the closed walk conditions of Theorem~\ref{words}
has an assignment of words satisfying \eqref{weights}.
\end{lemma}

\begin{proof}
In the subgraph of edges of length $0$ every closed walk is
positive. By Lemma~\ref{parity} the negative edges of this subgraph
form a cut in it. Switching at one shore in the whole graph makes
all edges of length $0$ positive. We contract each component of
these edges to a vertex, deleting its edges of length $0$. Other edges are
kept, even if they become loops. Every closed walk of the resulting
graph lifts to a closed walk of the same weight and sign, since
we can join the endpoints of successive edges within each contracted
component by a positive path of weight $0$.

We replace each remaining edge of weight $h$ by a path of length
$h$ with the same sign product, identifying the ends in the case
of a loop. Each cycle projects to a closed walk of the same
weight and sign in the contracted graph. By Lemma~\ref{cycles}
and the hypothesis the resulting signed graph maps to $\SPC(q-1)$.

In the solution given by Lemma~\ref{unit}, the sum of the $h$
unit vectors along a replacement path is the vector in
\eqref{weights} for the original edge. Its weight is at most $h$
and has the parity of $h$. All vertices of a contracted component
receive the same word. Finally, adding $\one$ to the word at
each vertex switched at the start restores the original signs
without changing the edge vectors.
\end{proof}

\subsection{The equivalence of the first two cases}\label{sec:two-three}

To deduce the assertion for $\SPC(2)$ from the one for $\SPC(3)$
we use the construction of \cite{NRS15}. For the converse we
find one coordinate of a solution and use the Four-Color Theorem
for the remaining three.

\begin{proposition}\label{two-three}
For $k\in\{2,3\}$, let $P_k$ be the assertion that every signed
planar graph maps to $\SPC(k)$ whenever each of its cycles maps
to $\SPC(k)$. Then $P_2$ and $P_3$ are equivalent.
\end{proposition}

\begin{proof}
As we saw in Section~\ref{sec:cubes}, $P_2$ is equivalent to the
Four-Color Theorem. By Lemmas~\ref{unit}, \ref{cycles}
and~\ref{subdivide}, $P_k$ is equivalent to the existence of
a solution in Theorem~\ref{words} for $q=k+1$.

Suppose $P_3$ holds. In a loopless planar graph $G$ we replace
each edge $uv$ by two parallel edges of weight $2$, one positive
and one negative. Subdividing each of them once gives the two
paths on the left of Figure~\ref{fig:firstcases}. Every cycle
of the weighted graph has even weight at least $4$. Let $f$ be
a solution in four coordinates. The positive edge gives
$|f(u)+f(v)|\leq2$ and the negative edge gives
$|f(u)+f(v)|\geq2$. Thus adjacent vertices of $G$ receive words
at distance $2$. In each component all words have weights of
the same parity. The eight words of either parity form four
complementary pairs, which we may use as the four colors.

\begin{figure}[htbp]
\centering
\begin{tikzpicture}[graph]
 \coordinate (u) at (0,0); \coordinate (v) at (3.5,0);
 \coordinate (a) at (1.75,1); \coordinate (b) at (1.75,-1);
 \draw[plus] (u)--(a)--(v)--(b);
 \draw[minus] (b)--(u);
 \foreach \p in {u,v,a,b} \node[dot] at (\p) {};
 \node[left=2pt] at (u) {$u$}; \node[right=2pt] at (v) {$v$};
 \node[panel] at (1.75,-1.55) {The two paths replacing $uv$};
 \begin{scope}[xshift=7.25cm]
  \foreach \i/\shift in {0/0,1/4.4}{
   \begin{scope}[xshift=\shift cm]
    \coordinate (a) at (0,1); \coordinate (b) at (-1.16,-.78);
    \coordinate (c) at (1.16,-.78); \coordinate (w) at (0,-.12);
    \ifnum\i=0
     \foreach \p in {a,b,c} \draw[plus] (w)--node[midway,tag] {$1$} (\p);
     \node[dot] at (w) {}; \node[right=2pt] at (w) {$v$};
    \else
     \draw[plus] (a)--node[tag] {$2$} (b)--node[tag] {$2$} (c)--node[tag] {$2$} (a);
    \fi
    \foreach \p/\pos in {a/above,b/left,c/right}{
     \node[dot] at (\p) {}; \node[\pos=1pt] at (\p) {$\p$};}
   \end{scope}}
  \draw[move] (1.5,0)--(2.9,0);
  \node[panel] at (2.2,-1.55) {The three paths through $v$};
 \end{scope}
\end{tikzpicture}
\caption{The two reductions for $\SPC(2)$ and $\SPC(3)$.}
\label{fig:firstcases}
\end{figure}
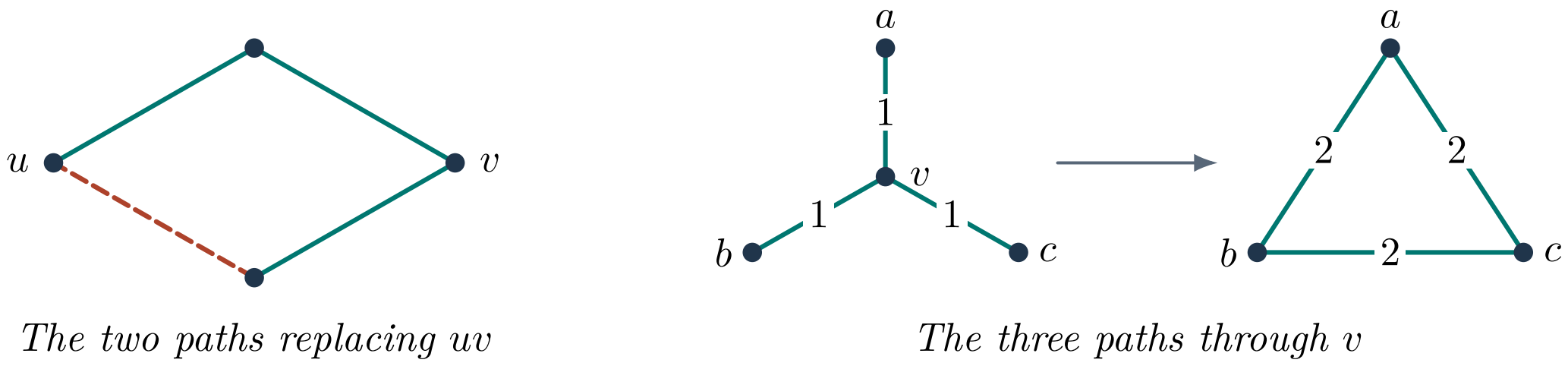

Conversely, suppose $P_2$ holds. We prove the weighted assertion
for $q=4$ by induction on the number of vertices. As in
Lemma~\ref{subdivide}, we may contract the edges of weight $0$
after switching them positive. Loops satisfy \eqref{weights}
regardless of the word at their vertex and may be deleted.
This also settles the case of at most one vertex.

Only the neighbors joined to a vertex by edges of weight $1$
will matter in choosing the first coordinate. The simple
spanning graph formed by these pairs is bipartite, since every
cycle has even weight. By Euler's formula it has a vertex $v$
of degree at most $3$. Parallel edges of weight $1$ have the
same sign, since otherwise they form a negative digon of
weight $2$. We may therefore switch so that every edge of
weight $1$ at $v$ is positive. Let $\sigma$ be this signature.

Let $U$ be the set of neighbors of $v$ on these edges. We delete
$v$ and join each pair of vertices in $U$ by a new positive edge
of weight $2$. Since $|U|\leq3$, these edges can be drawn along
the deleted edges and in a small disk about $v$, as on the right
of Figure~\ref{fig:firstcases}. A closed walk using a new edge
lifts to one of the same weight and sign by using the corresponding
path through $v$. By induction the resulting graph has a solution
in four coordinates.

The words on $U$ agree in some coordinate. Indeed, for $|U|\geq2$
we list the words in any cyclic order. The sum of the distances
between consecutive words is at most $2|U|\leq6$, and each
nonconstant coordinate contributes at least $2$ to this sum.

Let $x$ be a coordinate constant on $U$. We extend it to $v$
by the same value, or either value if $U$ is empty. On an edge
$e=uw$ this coordinate contributes $x(u)+x(w)+\epsilon(e)$
in $\mathbb F_2$. This is $1$ precisely on the edges of the
signature $S=E^-_\sigma\dd\delta_G(\{u:x(u)=1\})$.
For the other three coordinates we keep $\sigma$ and decrease
the weight of each edge in $S$ by $1$.

On $G-v$ the other three coordinates give a solution for the
new weights. Since $S$ is a signature, the positive cycles still
have even weight and the negative cycles now have odd weight.
No edge of weight $1$ at $v$ was shortened, so a negative cycle
through $v$ has weight at least $2$, hence at least $3$.
By $P_2$ in its weighted form we now have a solution on the
whole graph in three coordinates. Appending $x$ gives the
required solution in four coordinates.
\end{proof}

\subsection{The choice of the first coordinate}\label{sec:choice}

We prove Theorem~\ref{words} by induction on $q$. By
Lemma~\ref{subdivide} it suffices at each step to treat unit
lengths. For $q=3$ the assertion follows from the Four-Color
Theorem as in Section~\ref{sec:cubes}. Proposition~\ref{two-three}
also gives the case $q=4$, but the following argument applies
to every $q\geq4$.

In the proof of the result on extended double covers in
\cite{CNS}, Chen, Naserasr and Sarti start with a partition
into signatures and contract the edges of one part. Here we
have to find the first part before we know that a partition
exists.

Let $q\geq4$ and assume that Theorem~\ref{words}
holds at $q-1$ for all lengths. Let $(G,\sigma)$ be a signed
planar graph with unit lengths satisfying the hypotheses of
Theorem~\ref{words} at $q$. Let $\sigma'$ be a signature
switching equivalent to $\sigma$. Following Naserasr and Yu
\cite{NY4}, we call a negative cycle $C$ of $(G,\sigma')$
\emph{super-negative} if it has fewer than $q-1$ positive edges.
Since $C$ has the parity of $q$ and has an odd number of
negative edges, it then has at most $q-3$ positive edges.

Let $S=E^-_{\sigma'}$. We claim that $S$ belongs to a partition
of $E(G)$ into $q$ signatures if and only if $(G,\sigma')$ has
no super-negative cycle, that is, if and only if
\begin{equation}\label{safe}
      |E(C)\cap E^+_{\sigma'}|=|E(C)\setminus S|\geq q-1
      \qquad\text{for every negative cycle }C .
\end{equation}
Indeed, each of the other $q-1$ signatures must meet $C$.
Conversely, as in the proof of Proposition~\ref{two-three},
we decrease the length of each edge in $S$ by $1$. The weight
of a positive cycle decreases by an even number and that of
a negative cycle by an odd number. Thus \eqref{safe} gives
exactly the required lower bound at $q-1$.

This amounts to contracting $S$. In $(G,\sigma')$ every edge
of $S$ is negative, and by \eqref{safe} no negative cycle lies
in $S$. The subgraph on these edges is therefore bipartite.
Switching at one part makes its edges positive, and we may
contract them as in Lemma~\ref{subdivide}.

By induction the new lengths admit a solution in $q-1$
coordinates for the original signature $\sigma$. Its edge
vectors are $0$ on $S$ and unit vectors elsewhere. For
$S=E^-_\sigma\dd\delta_G(Z)$, appending the indicator of $Z$
gives the desired last coordinate.

For example, when $q=5$, a negative pentagon with three negative
edges is super-negative. On every negative cycle of length $q$
we must have exactly one negative edge. On a negative cycle of
length $q+2$ we may have one or three. We need one signature
for which these conditions and \eqref{safe} on the longer cycles
hold simultaneously.

\FloatBarrier
\Needspace{20\baselineskip}
\section{The faces of a smallest counterexample}\label{sec:plane}

The next observation concerns a single value of $q$. It does
not require the induction hypothesis. We include the case $q=3$
because we shall use the same observation in the correspondence
between the two statements in Section~\ref{sec:duality}.

\subsection{Tight cycles and the folding of a face}

\begin{lemma}\label{tightfaces}
Let $q\geq3$. Among signed planar multigraphs in which every cycle
maps to $\SPC(q-1)$ but the whole signed graph does not, let
$(G,\sigma)$ minimize $|V(G)|+|E(G)|$. In any plane drawing of
$G$ the following hold.
\begin{enumerate}
\item The graph $G$ is simple and two-connected.
\item Every negative cycle $C$ of length $q$ is induced and bounds
a face. The graph $G-V(C)$ is connected and nonempty.
\item Every face is bounded by a negative cycle of length $q$.
\end{enumerate}
\end{lemma}

\begin{proof}
By Lemma~\ref{cycles}, the positive cycles have even length and
the negative cycles have length at least $q$ and the parity of $q$.
Every edge has length $1$. The cycle conditions exclude loops
and negative digons. A redundant parallel edge could be deleted.
By minimality $G$ is therefore simple and connected. At a cut
vertex the solutions on the pieces could be made to agree by
translation. Since a single edge and a cycle both admit a map
under our hypotheses, $G$ is two-connected and is not a cycle.

If a tight cycle $C$ had a chord, the chord and the two arcs of
$C$ would give two cycles of length less than $q$. Their signs
multiply to the negative sign of $C$, since the chord occurs twice.
This is impossible. In particular $C$ is induced and $G-V(C)$
is nonempty. If $G-V(C)$ had two or more components, each subgraph
induced by $V(C)$ and the vertices of just one component would
have fewer vertices than $G$. On each such subgraph we have a
solution by minimality. The permutation and translation described
after Theorem~\ref{words} make these solutions agree on $C$,
giving a solution on $G$. Thus $G-V(C)$ is connected and lies
on one side of $C$. The other side has neither a vertex nor a
chord, so it is a face.

We now use the idea of folding a face. It originates in the work
of Klostermeyer and Zhang \cite{KZ} on odd girth. Its application
to projective cubes appears in \cite{N07}, and its signed
bipartite form in \cite{NRS}. Suppose a face $F$ is not bounded
by a tight cycle. Its boundary has a vertex $v$ of degree at
least $3$, since otherwise this cycle would be a component.
Let $x,v,y$ occur consecutively on this boundary. After switching
at $x$ or $y$ as needed, both $xv$ and $vy$ are positive. We
identify $x$ and $y$ across $F$, keeping all edges and their signs.

A cycle of the resulting graph lifts either to a cycle of $G$ or
to a walk between $x$ and $y$ which is closed by $xvy$.
In the latter case its length increases by $2$ and its sign is
unchanged. This proves both parity conditions. If a new negative
cycle had length less than $q$, its length would be at most $q-2$.
The lift would have to use $xvy$ and would be a negative closed
walk of length at most $q$. Since it contains a negative cycle,
it must itself be a tight cycle, and hence bound a face.
At $v$ the only sector bounded by $xv,vy$ is that of $F$,
since $v$ has degree at least $3$. Thus this face would be
$F$, a contradiction.

The identified graph satisfies the cycle conditions and has
one fewer vertex. Its solution gives the same word to $x$ and
$y$ in $G$. Undoing the switches gives the contradiction.
\end{proof}

\subsection{The paths common to two faces}

We return to the induction step at $q\geq4$. By
Lemmas~\ref{cycles} and~\ref{unit}, a counterexample for unit
lengths is precisely a signed planar multigraph as in
Lemma~\ref{tightfaces}. We assume that such a counterexample exists
and minimize $|V(G)|+|E(G)|$ as in that lemma.

For two distinct faces $F,F'$ of a plane graph, let $m(F,F')$
be the number of edges incident with both. Among all plane
drawings of counterexamples attaining this minimum, we maximize
\begin{equation}\label{score}
                         \sum_{\{F,F'\}}2^{m(F,F')},
\end{equation}
where the sum is over unordered pairs of distinct faces.
In Part I a \emph{minimum counterexample at $q$} means a signed
plane graph $(G,\sigma)$ chosen in this way.

A \emph{thread} is a maximal path whose internal vertices have
degree $2$ and whose ends have degree at least $3$. Since $G$
is two-connected and is not a cycle, its edges are partitioned
into threads.

\begin{lemma}\label{threads}
Let $q\geq4$ and let $(G,\sigma)$ be a minimum counterexample at $q$.
If two distinct faces of $G$ have a common edge, the intersection
of their boundaries is exactly one thread. Every face has at least
three threads on its boundary.
\end{lemma}

\begin{proof}
Let $C$ and $C'$ be the boundaries of two distinct faces. The
cycles are distinct since $G$ is not a cycle. Suppose that $u,v$
lie in different components of $C\cap C'$. Each of the two
$uv$-paths on $C'$ has an edge outside $C$ and hence a vertex
outside $C$, since $C$ is induced by Lemma~\ref{tightfaces}.

The complement of the open face bounded by $C'$ is a closed disk
with boundary $C'$. A simple arc from $u$ to $v$ through the open
face bounded by $C$ divides this disk into two parts, one along
each of the two $uv$-paths on $C'$. A path in $G-V(C)$ joining
the two vertices just found would have to meet the arc. This is
impossible, contrary to the connectivity of $G-V(C)$.

A connected proper intersection of two distinct cycles is a vertex
or a path. At an internal vertex of a common path the two edges
bound a sector on both sides, so the vertex has degree $2$.
At an end the degree is at least $3$, since otherwise the
common path would continue. This proves the first assertion.

A thread has distinct ends, so it cannot form a facial cycle by
itself. Suppose that two threads $L_1,L_2$ with ends $u,v$ form
a facial cycle. The other faces incident with $L_1$ and $L_2$
are distinct, since two different faces cannot share the whole
cycle. Both contain $u$ and $v$. By what we have just proved,
their boundaries meet in a path. Its ends must be $u,v$, since
both have degree at least $3$. Thus the two faces share a third
thread $L_3$ with these ends. The three facial cycles are the
pairwise unions of $L_1,L_2,L_3$. The product of their signs is
positive, since each edge occurs twice. Yet all three faces are
negative by Lemma~\ref{tightfaces}.
\end{proof}

\subsection{A comparison of four faces}\label{sec:homchange}

When two faces $U,V$ have an edge in common, we denote their common
thread by $UV$. We shall also speak of an edge between $U$ and $V$,
meaning an edge incident with these two faces. This convention
concerns faces in Part I only.

Let $X,U,V,Y$ be four distinct faces such that $XU,UV,VY$
are threads and $X,Y$ have a common vertex $z$. The threads
need not all end at $z$. Let $e$ be an edge of $XU$ and $e'$ an
edge of $VY$. We wish to decrease the lengths of $XU,VY$ by $1$
each and increase the numbers of edges between $U,V$ and between
$X,Y$ by $1$ each. The four face lengths will then stay the same.
This is the switch of \cite{CES,DKK} expressed in terms of the
faces of the signed graph.

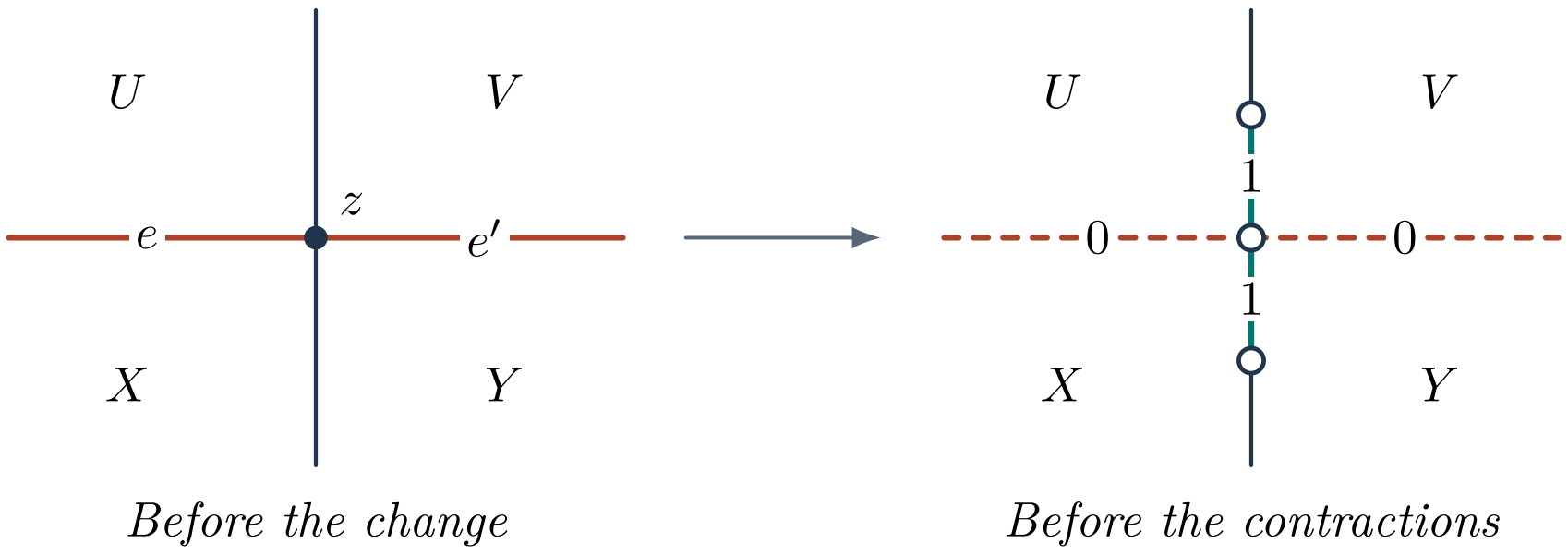
\begin{figure}[htbp]
\centering
\begin{tikzpicture}[graph]
\foreach \s/\mode in {0/0,6.7/1}{
\begin{scope}[xshift=\s cm]
\coordinate (l) at (-2.2,0); \coordinate (r) at (2.2,0);
\coordinate (t) at (0,1.63); \coordinate (b) at (0,-1.63);
\ifnum\mode=0
\draw[old] (l)--node[tag,pos=.45] {$e$}(0,0)--node[tag,pos=.55] {$e'$}(r);
\draw (b)--(0,0)--(t); \node[dot] at (0,0) {};
\node[above right=1pt] at (0,0) {$z$};
\node[panel] at (0,-2.05) {Before the change};
\else
\coordinate (p) at (0,0); \coordinate (n) at (0,-.88);
\draw[old,dashed] (l)--node[tag] {$0$}(p) (p)--node[tag] {$0$}(r);
\draw (0,.88)--(t) (n)--(b);
\draw[added] (p)--node[tag] {$1$}(n) (p)--node[tag] {$1$}(0,.88);
\node[hole] at (0,.88) {};
\foreach \pt in {p,n}\node[hole] at (\pt) {};
\node[panel] at (0,-2.05) {Before the contractions};
\fi
\foreach \x/\y/\n in {-1.35/1.05/U,1.35/1.05/V,-1.35/-1.05/X,1.35/-1.05/Y}
 \node at (\x,\y) {$\n$};
\end{scope}}
\draw[move] (2.65,0)--(4.05,0);
\end{tikzpicture}
\caption{Splitting $z$ and subdividing an edge of $UV$.}
\label{fig:split}
\end{figure}

\Needspace{13\baselineskip}
\begin{lemma}\label{comparison}
Let $q\geq4$ and let $(G,\sigma)$ be a minimum counterexample at $q$.
Let $X,U,V,Y$ be distinct faces such that $X$ and $Y$ have a common
vertex $z$. Let $e$ be an edge between $X$ and $U$, and let $e'$
be an edge between $V$ and $Y$. If the numbers of common
edges satisfy
\[
                       m(U,V)\geq\max\{m(X,U),m(V,Y)\},
\]
then there is a labeling by $q$ coordinates of the edges of $G$ other
than $e,e'$, together
with two additional occurrences, one between $U,V$ and one
between $X,Y$, such that each face has one occurrence of every
coordinate. In any such labeling the set of coordinates between $U,V$ is
disjoint from the set of coordinates between $X,Y$.
\end{lemma}

\begin{proof}
First, one edge of $UV$ is divided into two edges of length $1$
whose signs have the original product. We distinguish one of
these edges as the additional occurrence between $U,V$.
At $z$ the sectors of $X,Y$ divide the cyclic order of the edges
into two nonempty intervals. We split $z$ into two vertices, one
for each interval, and join them by a positive edge of length $1$.
This edge is incident with $X,Y$. Finally $e,e'$ receive length
$0$ and all other edges have length $1$.

Figure~\ref{fig:split} shows the change when $z$ has degree $4$.
The upper hollow vertex subdivides an edge of $UV$, and the two
lower hollow vertices replace $z$. The dashed edges have length
$0$ and the solid edges have length $1$. In general, the split
adds one step to each of $X,Y$ and the subdivision adds one step
to each of $U,V$. Each of the four faces also loses one unit of
length, and no facial sign changes.

Thus every face is negative and has weight $q$. Summing over
the faces on one side of a cycle shows that its weight is
congruent to $q$ times its sign indicator modulo $2$.

A negative cycle of weight less than $q$ would therefore have
weight at most $q-2$. Identifying the split vertices and
suppressing the subdivision point gives a negative closed walk
in $G$. Only $e$ and $e'$ can increase the length, each by $1$.
Thus the walk has length at most $q$ and must be a tight cycle
containing both $e$ and $e'$. By Lemma~\ref{tightfaces} it bounds
a face, whereas no face is incident with both edges.

The two edges of length $0$ form a forest, since $G$ was simple
and splitting a vertex identified no ends. We switch them positive
and contract them. As in Lemma~\ref{subdivide}, the cycle conditions
are preserved. Contraction of a nonloop edge removes its two
boundary occurrences without merging faces, so we can still name
the faces as in $G$. The two contractions compensate for the
split and the subdivision, leaving both the order and the number
of edges unchanged.

Let $p=m(U,V)$. In \eqref{score} the increase for the pair $U,V$
is $2^p$. The decreases for $X,U$ and $V,Y$ are respectively
$2^{m(X,U)-1}$ and $2^{m(V,Y)-1}$, each at most $2^{p-1}$.
The increase for $X,Y$ is $2^{m(X,Y)}>0$, and all other terms
are unchanged. Hence the new graph has a solution by the choice
of $G$. Each facial walk is negative and has length $q$. The sum
of its $q$ unit vectors is therefore $\one$, so every coordinate
occurs exactly once on each face.

If one coordinate occurred on both a $UV$ edge and an $XY$ edge,
we could assign it instead to $e,e'$. For precision, labels of
occurrences between the same two faces can be permuted without
affecting any facial count. We can therefore arrange that the two
additional occurrences carry this common label before removing
them. The resulting labeling of $G$ would use every coordinate
once on every face. Since each face is negative, every coordinate
class would be a signature by Lemma~\ref{parity}. Lemma~\ref{unit}
would give the forbidden solution of $G$.
\end{proof}

\FloatBarrier
\section{A signature with no super-negative cycle}\label{sec:selection}

\subsection{The four coordinates which may change}

In the labeling of Lemma~\ref{comparison} we shall use either
\begin{enumerate}
\item three edges between $U,V$ and one between $X,Y$, or
\item two edges between $U,V$, one between $U,Y$ and one between
$X,Y$.
\end{enumerate}
The selected edges include the two additional occurrences. The
first selection requires at least two original $UV$ edges. The
second requires an original $UV$ edge and an edge between $U,Y$.
Within each selection the four coordinates are distinct. Indeed,
two selected edges at a common face have different coordinates,
and the only other possibility is a $UV$ edge and an $XY$ edge.
Lemma~\ref{comparison} excludes equality for these as well.

We return to the original graph $G$. In either selection, let
$a$ be an original $UV$ edge of the selection. Let $a'$ be the
other original edge, between $U,V$ in the first case and between
$U,Y$ in the second. Let $r=q-4$. The $r$ unselected coordinate
classes are denoted by $H_1,\ldots,H_r$. Each meets each face of
$G$ once, since none of these coordinates was assigned to an
additional occurrence. Each $H_i$ is therefore a signature of $G$.

Let $K=G-\{e,e'\}$. Deleting $e$ merges $X,U$ into a face $A$,
and deleting $e'$ merges $V,Y$ into a face $B$. The two mergers
do not interfere, since the four faces are distinct. For each of
the four selected coordinates we remove its selected occurrence
from its class. Let the remaining classes be $P_1,P_2,P_3,P_4$,
and let $P$ denote their union. Each removed occurrence was incident
with one face of each of the pairs $\{X,U\}$ and $\{V,Y\}$.
Consequently each $P_i$ has exactly one occurrence on every face
of $K$. The edges of $G$ are partitioned into
\[
           H_1,\ldots,H_r,\quad P_1,P_2,P_3,P_4,\quad
           \{e,e',a,a'\}.
\]
In particular, $a,a'$ are edges of $K$ incident with both $A$ and
$B$. Thus either of these edges gives a crossing from $A$ to $B$.

\subsection{Connections between faces}

Let $J=K-P$. We call the faces of $J$ \emph{regions}, to distinguish
them from the faces of $K$. Each face of $K$ lies in exactly one
region. Two faces of $K$ lie in the same region if and only if
one can pass from one to the other by crossing edges of $P$.
We call such a sequence of crossings a connection and allow the
empty sequence from a face to itself.

We give the form of Corollary~\ref{marked} for
connections between faces. Two edges of $P$ play the role of
parallel edges when they have the same two incident faces in $K$.

\Needspace{15\baselineskip}
\begin{lemma}\label{preserve}
Let $K$ be a plane graph and let $P\subseteq E(K)$ have a labeling
by four labels in which each face of $K$ has exactly one occurrence
of each label. In each region of $K-P$ let $F_1,F_2$ be two faces
of $K$, with one edge of $P$ marked on each. The faces may coincide,
as may the marks. In each region let $Q$ be a sequence of faces
of $K$ starting at $F_1$. Consecutive faces in $Q$ share an edge
of $P$ and, with at most one exception, share at least two.

Let $\mathcal X$ be the graph on $P$ in which two distinct edges
are adjacent if they occur on a common face of $K$. After Kempe
interchanges in $\mathcal X$, we can select one label in each
region so that the set $N$ of edges with the label selected in
their region contains no marked edge, and all faces of $Q$ and
$F_2$ are connected by crossings of $P\setminus N$.
\end{lemma}

\begin{proof}
In each region let $D$ have as vertices the faces of $K$ in
the region. Each edge of $P$ in the region joins its two incident
faces in $D$. These are distinct, since otherwise the same label
would occur twice on a face. By the definition of a region, $D$
is connected. It is $4$-regular and the labels give a proper
$4$-edge-coloring. Its line graph is the corresponding component
of $\mathcal X$.

The sequence $Q$ gives a walk in $D$ starting at an end of the
first marked edge. Corollary~\ref{marked} applied to the two
marks and this walk gives the required label in each region.
\end{proof}

If we wish to leave the four labels on a given face of each
region unchanged, the same conclusion follows by the argument
for a clique after the proof of \theoremA{}. The permutation of
the labels in a region also permutes the choice of the label
to be removed.

We next show how to choose the two faces in each region so that
the resulting signature has no super-negative cycle.

\subsection{The simultaneous choice}

\begin{lemma}\label{choose}
Let $(G,\sigma)$ be a simple connected signed plane graph in which
every face is bounded by a negative cycle of length $q\geq4$ and
every negative cycle has length at least $q$. Let $X,U,V,Y$ be
distinct faces. Let $e,e',a,a'$ be four distinct edges such that
$e$ is between $X,U$, $e'$ is between $V,Y$, $a$ is between $U,V$,
and $a'$ is between $U,V$ or between $U,Y$. Let the other edges
be partitioned into $q-4$ sets $H_i$ meeting each face of $G$ once and four sets
$P_i$ meeting each face of $K=G-\{e,e'\}$ once. Let $A,B$ be the
merged faces from $X,U$ and $V,Y$, respectively. Let $P$ be the
union of the four $P_i$, and let $J=K-P$.

We assume that at least one of the following conditions holds.
\begin{enumerate}
\item The faces $A,B$ are in the same face of $J$.
\item Some edge $g$ in one of the $H_i$ is incident in $K$ with
faces $A',B'$. There are sequences of faces from $A$
to $A'$ and from $B$ to $B'$ in which consecutive faces share an
edge of $P$. In each sequence, with at most one exception, consecutive
faces share at least two edges of $P$. Either sequence may consist
of a single face.
\end{enumerate}
Then there is a signature $\sigma'$ switching equivalent to $\sigma$
such that $S=E^-_{\sigma'}$ is disjoint from every $H_i$ and
$(G,\sigma')$ has no super-negative cycle.
\end{lemma}

\begin{proof}
Let $r=q-4$. Each $H_i$ meets every face of $G$ once and is
therefore a signature by Lemma~\ref{parity}. We first mark an
edge at each of $A,B$. We shall see which connections to ask
for in Lemma~\ref{preserve} by examining the edges of a
super-negative cycle.

\medskip
\noindent\emph{The two marks.}
Of the $q$ edges on $U$, exactly $r$ belong to the $H_i$ and
three more are $e,a,a'$. Thus precisely one edge of $P$ occurs
on $U$. On $X$ there are three. At $A$ we mark the unique edge
of $P$ on $U$. At $B$ there are two possibilities.
If $a'$ is between $U,V$, one edge of $P$ occurs on $V$ and
three on $Y$, and we mark the unique edge on $V$. If $a'$ is
between $U,Y$, two edges occur on each face, and we may
mark any of these four edges. In Figure~\ref{fig:marks} the
dashed edges are $e,e'$, which we delete to obtain $K$. The dots
represent occurrences of edges of $P$. A circle indicates that
the choice of the marked edge is forced.

\begin{figure}[htbp]
\centering
\begin{tikzpicture}[graph]
\foreach \s/\topface/\lowface/\mid/\titletext in
{0/X/U/e/{$A$},4.75/Y/V/{e'}/{$B$ when $a'$ is on $UV$},9.5/Y/V/{e'}/{$B$ when $a'$ is on $UY$}}{
\begin{scope}[xshift=\s cm]
\fill[sea!5] (-1.68,0) arc[start angle=180,end angle=0,x radius=1.68cm,y radius=1.16cm]--cycle;
\fill[iris!5] (-1.68,0) arc[start angle=180,end angle=360,x radius=1.68cm,y radius=1.16cm]--cycle;
\draw (0,0) ellipse[x radius=1.68cm,y radius=1.16cm];
\draw[minus,line width=.8pt] (-1.68,0)--node[tag] {$\mid$}(1.68,0);
\node at (0,.57) {$\topface$}; \node at (0,-.57) {$\lowface$};
\ifdim\s pt<8pt
\foreach \ang in {45,90,135} \node[dot] at ({1.68*cos(\ang)},{1.16*sin(\ang)}) {};
\node[dot] at (0,-1.16) {}; \draw[rust,thick] (0,-1.16) circle(4.5pt);
\else
\foreach \ang in {60,120,240,300} \node[dot] at ({1.68*cos(\ang)},{1.16*sin(\ang)}) {};
\fi
\node at (0,-1.78) {\titletext};
\end{scope}}
\end{tikzpicture}
\caption{The choice of marks at $A$ and $B$.}
\label{fig:marks}
\end{figure}
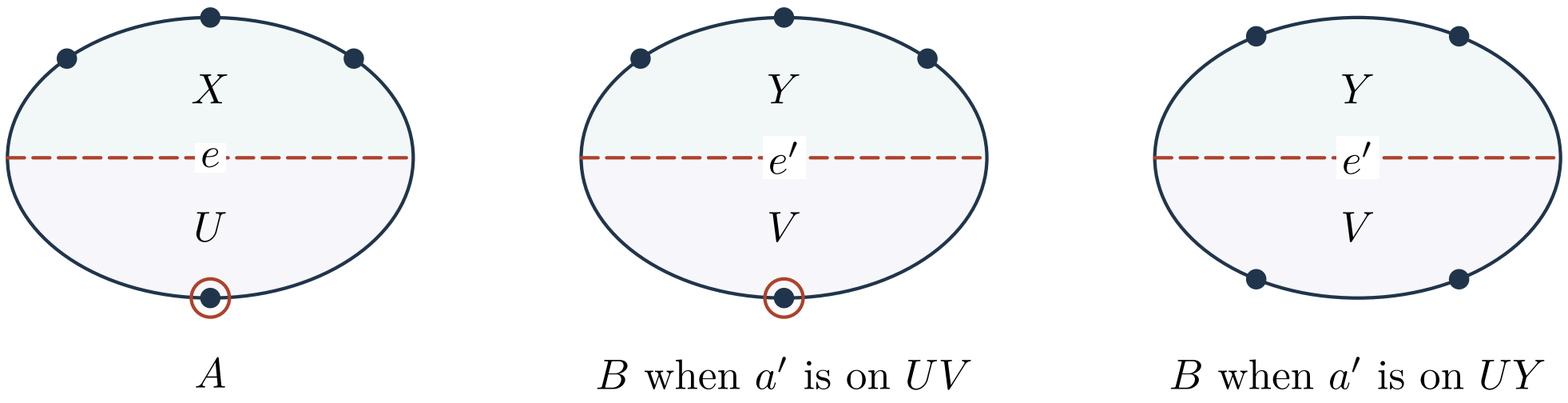

For the moment let $N$ be any set obtained as in
Lemma~\ref{preserve} with both marks outside $N$. We will choose
the other faces and marks below. The unique
edge of $N$ on $A$ lies on $X$. When $a'$ is between $U,V$ the
edge of $N$ on $B$ lies on $Y$. In the other case $N$ misses exactly one of $V,Y$.
Whichever face is missed, there is an edge among $a,a'$ joining
it to $U$. Thus in both cases one of $a,a'$ is incident with the
two faces of $G$ missed by $N$. Let $a_0$ be such an
edge, and let $a_1$ be the other. The set
\[
                            S=N\cup\{a_0\}
\]
meets each face of $G$ once. Thus $S$ is disjoint from the $H_i$
and, by Lemma~\ref{parity}, $S=E^-_{\sigma'}$ for some signature
$\sigma'$ switching equivalent to $\sigma$.

\medskip
\noindent\emph{The edges of a super-negative cycle.}
Let $T$ consist of the edges belonging to none of the sets
$S,H_1,\ldots,H_r$. Thus
\[
               T=(P\setminus N)\cup\{e,e',a_1\}.
\]
Each face has one edge of $S$ and one of each $H_i$, leaving
three edges of $T$. Thus $T$ is also a signature by
Lemma~\ref{parity}. For a negative cycle $C$ the number of
edges outside $S$ is the sum of the $q-3$ positive odd integers
$|E(C)\cap T|$ and $|E(C)\cap H_i|$, $1\leq i\leq r$.
If $C$ is super-negative in $(G,\sigma')$, the sum is less
than $q-1$, so all these integers are $1$.

We show that the unique edge of $T$ on such a cycle must be
$a_1$. For this we express $T\setminus\{a_1\}$ as the union
of two cuts, using the four colors of Tait's reformulation.

In each region we name the three labels left on $P\setminus N$
by $\bin{01},\bin{10},\bin{11}$, in any order. We give every
other edge of $K$ the label $\bin{00}$. On each face of $K$ the
three nonzero labels occur once each, so their sum is $0$.
Lemma~\ref{parity} gives a vector at each vertex of $K$ such
that every edge label is the sum of the vectors at its ends.

These vertex colors also give labels to $e,e'$ by taking
the sums at their ends. On each of the two faces incident
with $a_1$, the three edges of $T$ are $a_1$, one of $e,e'$,
and one edge of $P\setminus N$. Since $a_1$ has label $\bin{00}$
and the sum on the face is $\bin{00}$, the other two labels
are equal and nonzero. This accounts for both $e$ and $e'$.
Thus $T\setminus\{a_1\}$ is precisely the union of the cuts
given by the two coordinates of the vertex colors.

Figure~\ref{fig:cuts} illustrates the assignment on the cube
for $q=4$. Here $U$ is the outer face, $a_0=a'$ and $a_1=a$.
The negative edges are $a_0$ and the two edges marked $N$,
so each face is negative. On the left, the dashed lines indicate
the two edges $e,e'$ deleted to form $K$. The labels
$1,2,3$ stand for $\bin{01},\bin{10},\bin{11}$, respectively.
On the right the colors at the ends of $e$ give $\bin{01}$,
the vector on the third edge of $T$ at $U$. Similarly $e'$ has
vector $\bin{10}$, the vector on the third edge of $T$ at $V$.
The four gray edges have ends of the same color. The other
eight edges form $T\setminus\{a_1\}$.

\begin{figure}[htbp]
\centering
\begin{tikzpicture}[graph]
\foreach \sx in {-3.45,3.45}{
 \begin{scope}[xshift=\sx cm]
 \foreach \p/\xx/\yy in {a/-1/1,b/1/1,c/1/-1,d/-1/-1}{
   \coordinate (\p) at (2.43*\xx,1.58*\yy);
   \coordinate (i\p) at (.98*\xx,.58*\yy);
 }
 \node[font=\small\itshape] at (0,0) {$W$};
 \node at (0,1.06) {$Y$};
 \node at (0,-1.06) {$Z$};
 \node at (-1.71,0) {$X$};
 \node at (1.71,0) {$V$};
 \node at (2.92,-.52) {$U$};
 \ifdim\sx pt<0pt
   \draw[draw=ink,dashed,line width=1.15pt] (a)--node[tag] {$e$}(d) (b)--node[tag] {$e'$}(ib);
   \draw (a)--node[tag] {$a_0$}(b)--node[tag] {$a_1$}(c);
   \draw[plus] (d)--node[tag,text=sea] {$1$}(c)
               (ia)--node[tag,text=sea] {$1$}(ib);
   \draw[draw=iris,line width=1.15pt] (d)--node[tag,text=iris] {$2$}(id)
               (ib)--node[tag,text=iris] {$2$}(ic);
   \draw[draw=gold,line width=1.15pt] (a)--node[tag,text=gold] {$3$}(ia)
               (id)--node[tag,text=gold] {$3$}(ic);
   \draw (c)--node[tag] {$N$}(ic) (ia)--node[tag] {$N$}(id);
   \foreach \p in {a,b,c,d,ia,ib,ic,id} \node[dot] at (\p) {};
 \else
   \draw[draw=ink!55] (a)--node[tag] {$a_0$}(b)--node[tag] {$a_1$}(c)--(ic)
                    (ia)--(id);
   \draw[plus] (a)--node[tag] {$e$}(d)--(c) (ia)--(ib);
   \draw[draw=iris,line width=1.15pt] (d)--(id) (b)--node[tag] {$e'$}(ib)--(ic);
   \draw[draw=gold,line width=1.15pt] (a)--(ia) (id)--(ic);
   \foreach \p/\word/\col in {a/00/ink,b/00/ink,c/00/ink,d/01/sea,
                  ia/11/gold,ib/10/iris,ic/00/ink,id/11/gold}
       \node[draw=\col,fill=\col!5,rounded corners=2pt,inner sep=2pt]
           at (\p) {$\bin{\word}$};
 \fi
 \end{scope}}
\end{tikzpicture}
\caption{The two cuts on the cube.}
\label{fig:cuts}
\end{figure}
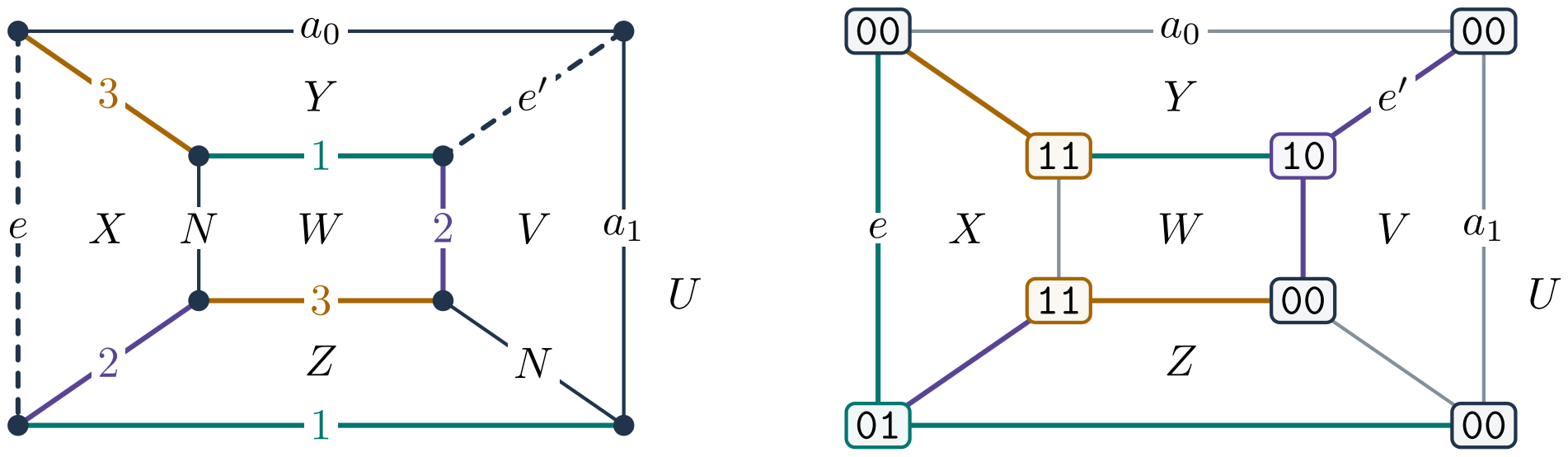

Since a cycle meets each cut evenly, it cannot meet the union
of the two cuts in just one edge. Consequently, every
super-negative cycle $C$ in $(G,\sigma')$ satisfies
\begin{equation}\label{violating}
         E(C)\cap T=\{a_1\}, \qquad
         |E(C)\cap H_i|=1\quad(1\leq i\leq r).
\end{equation}
Thus any such cycle belongs to the plane graph
\[
                 K_0=K-(P\setminus N)=J\cup N.
\]
Two faces of $K$ connected by crossings of $P\setminus N$ lie
in the same face of $K_0$. Each face of $K_0$ in turn lies in
one region. We now specify the connections we need.

\medskip
\noindent\emph{A common region.}
If $A,B$ are in the same region, we apply Lemma~\ref{preserve}
to these two faces with the marks chosen above. In all other
regions the choices are arbitrary. Thus $A,B$ lie in one face
of $K_0$. Both sides of $a_1$ belong to this face, so $a_1$
is a bridge of $K_0$, excluding \eqref{violating}.
This includes $q=4$, when the only edges of $J$ are $a,a'$,
which form a forest since $G$ is simple.

\medskip
\noindent\emph{Different regions.}
Otherwise the second hypothesis gives an edge $g=st$ with
incident faces $A',B'$ in the regions of $A,B$, respectively.
In particular $r\geq1$, and we may assume $g\in H_1$.

We first work in $J$, before choosing $N$. For $2\leq i\leq r$
the set $H_1\cup H_i$ is the symmetric difference of two signatures,
so it is a cut of $G$. Let $z_i$ be the indicator of its shore
containing $t$. Thus $z_i(s)=0$, $z_i(t)=1$, and $z_i$ changes
exactly on the edges of $H_1\cup H_i$.

We allow no traversal of an edge of $H_1$ and allow both directions
on $a,a'$. On an edge of $H_i$ for $i\geq2$, only the direction
from $z_i=0$ to $z_i=1$ is allowed. These rules cover all edges
of $J$. There is no permitted path from $s$ to $t$ in $J$.
Indeed, on such a path each $z_i$ could change only from $0$
to $1$, so the path would use exactly one edge of each of
$H_2,\ldots,H_r$ and at most the two further edges $a,a'$.
Together with $g$ it would form a cycle meeting the signature
$H_1$ just once. This negative cycle would have length at most
$1+(r-1)+2=r+2<q$, a contradiction. For $r=1$ the same argument
uses just $a,a'$ and $g$.

\medskip
\noindent\emph{One connection in each region visited.}
Let $R$ consist of the vertices reachable from $s$ in $J$ by
the allowed traversals. Since $s\in R$ and $t\notin R$, the
cut $\delta_J(R)$ contains $g$. No edge of this cut allows
a traversal out of $R$.

We form a multigraph on the regions. Each edge of $\delta_J(R)$
joins the regions on its two sides. All degrees are even, since
the cut meets every boundary walk of $J$ evenly. Thus $g$ lies
on a cycle of this multigraph. Let $D$ be the edge set of such
a cycle. In each region visited by the cycle there are just two
occurrences of edges of $D$. We wish to connect the two faces
of $K$ at these occurrences by crossings of $P\setminus N$.

In the region of $A$ we apply Lemma~\ref{preserve}
with $F_1=A$, with its mark chosen above, and with the sequence
from $A$ to $A'$ as $Q$. For $F_2$ we use the face incident with
the other occurrence of an edge of $D$ in this region. Thus
$A,A'$ and $F_2$ are connected by crossings of $P\setminus N$.
We do the same in the region of $B$. In every intermediate region
the two occurrences give the two faces and $Q$ consists of just
the first face. All remaining choices are arbitrary.

Figure~\ref{fig:regions} illustrates the case $D=\{g,d_1,d_2\}$
and $B'=B$. The edge between $A$ and $A'$ is the only edge of
$P$ common to these two faces. Together with the mark at $A$ it
belongs to the set $E_0$ in the proof of Corollary~\ref{marked}.
Thus it remains available for the crossing from $A'$ to $A$.

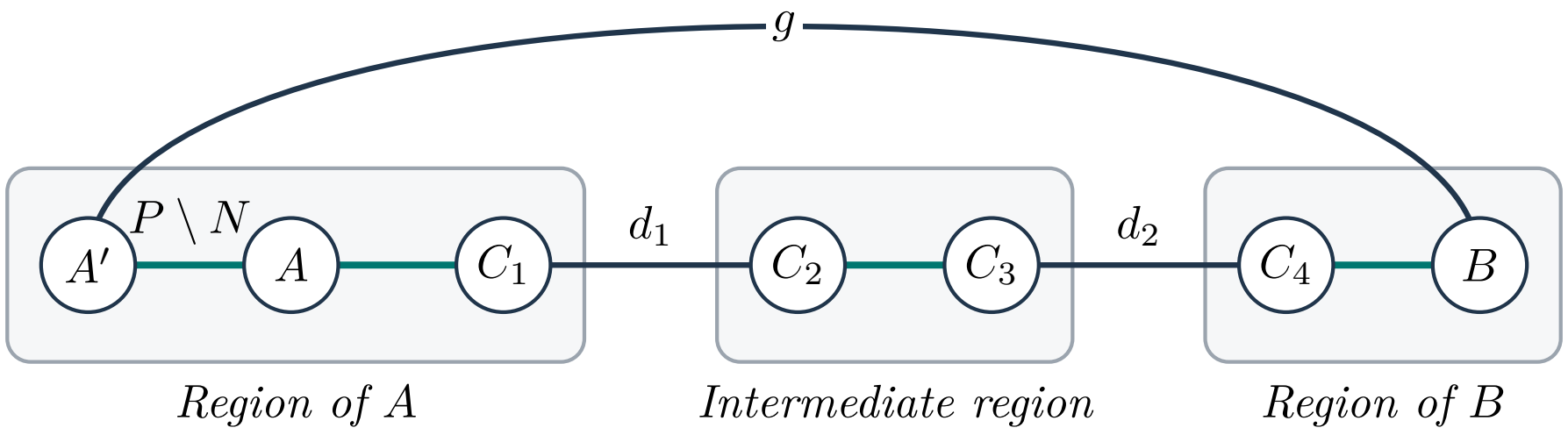
\begin{figure}[htbp]
\centering
\begin{tikzpicture}[graph]
\foreach \x/\y in {-.61/3.74,4.74/7.42,8.42/11.1}{
  \filldraw[fill=ink!4,draw=ink!45,rounded corners=5pt]
    (\x,-.73) rectangle (\y,.73);}
\foreach \i/\x in {0/0,1/1.53,2/3.13,3/5.35,4/6.81,5/9.03,6/10.49}
  \coordinate (c\i) at (\x,0);
\draw[ink,very thick] (c0) .. controls +(0,2.4) and +(0,2.4) ..
  node[tag] {$g$} (c6);
\draw[ink,very thick] (c2)--node[above] {$d_1$}(c3)
                       (c4)--node[above] {$d_2$}(c5);
\draw[added,line width=1.5pt] (c0)--node[above] {$P\setminus N$} (c1);
\foreach \i/\j in {1/2,3/4,5/6}{
 \draw[added,line width=1.5pt] (c\i)--(c\j);}
\foreach \i/\name in {0/{A'},1/A,2/{C_1},3/{C_2},4/{C_3},5/{C_4},6/B}{
 \node[circle,inner sep=0pt,minimum size=7.1mm,fill=white,draw=ink]
   at (c\i) {$\name$};}
\node[panel] at (1.565,-1.06) {Region of $A$};
\node[panel] at (6.08,-1.06) {Intermediate region};
\node[panel] at (9.76,-1.06) {Region of $B$};
\end{tikzpicture}
\caption{Connecting faces in three successive regions.}
\label{fig:regions}
\end{figure}

\medskip
\noindent\emph{Why these connections suffice.}
In each visited region the two occurrences of edges of $D$
now belong to the same face of $K_0$. Thus $D$ meets every
facial boundary of $K_0$ evenly and is a cut by
Lemma~\ref{parity}. Moreover, $A,A'$ lie in one face of $K_0$
and $B,B'$ in another. Hence $a_1$ and $g$ have the same two
incident faces in $K_0$, so $\{a_1,g\}$ is also a cut.

Since $g\in D$, the cut $D$ separates $s$ and $t$. Every
vertex of $R$ lies on the shore of $s$, since it is joined to
$s$ inside $R$ and $D\subseteq\delta_J(R)$. Thus a crossing
of $D$ from the shore of $s$ to that of $t$ must leave $R$.

A cycle $C$ satisfying \eqref{violating} contains $a_1$ and
therefore $g$. Along $C-g$ from $s$ to $t$ there is no edge of
$H_1$ and each $z_i$ changes just once, from $0$ to $1$.
Thus every edge of $J$ on this path is traversed in an allowed
direction. The path may also use edges of $N$, but every edge
of $D$ belongs to $J$. Its first crossing of $D$ would therefore
be an allowed traversal out of $R$, a contradiction.
\end{proof}

\FloatBarrier
\section{Completion of the homomorphism proof}\label{sec:finishmap}

We return to the minimum counterexample $(G,\sigma)$ of
Section~\ref{sec:plane}. Our aim is to find four faces to which
we can apply both the comparison of Lemma~\ref{comparison} and
the choice of a signature in Lemma~\ref{choose}.

\subsection{The four faces}

We replace each thread by a single edge drawn along the thread,
with its length as weight. Let $L$ be the resulting plane graph.
Its minimum degree is at least $3$, and it has no loop since
each thread has distinct ends. Each facial boundary is still a
cycle. By Lemma~\ref{threads} it has at least three edges, and
two distinct faces of $L$ have at most one edge in common.
The weights on each face sum to $q$, the length of the original
facial cycle.

We apply Lemma~\ref{four} with $\mathcal A=V(L)$ and
$\mathcal B=F(L)$. The number $m(U,V)$ is precisely the number
of edges common to the faces $U,V$ of $G$. For the four faces
$X,U,V,Y$ given by the lemma, $X$ and $Y$ have a common vertex
in $L$ and hence in $G$.

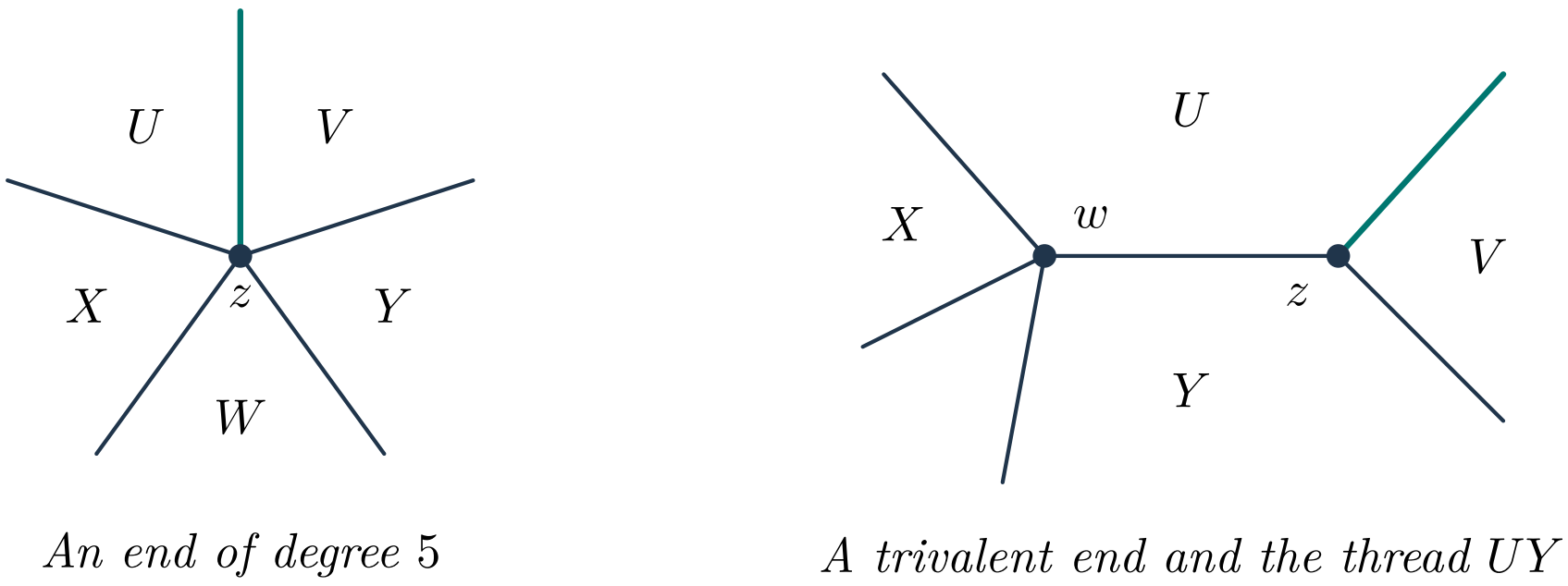
\begin{figure}[htbp]
\centering
\begin{tikzpicture}[graph]
\begin{scope}[xshift=-3.45cm]
\foreach \i in {18,90,162,234,306} \draw (0,0)--(\i:1.75);
\draw[added] (0,0)--(90:1.75);
\foreach \ang/\letter in {126/U,54/V,198/X,342/Y,270/W}
 \node at (\ang:1.15) {$\letter$};
\node[dot] at (0,0) {}; \node[below=2pt] at (0,0) {$z$};
\node[panel] at (0,-2.14) {An end of degree $5$};
\end{scope}
\begin{scope}[xshift=3.35cm]
\coordinate (w) at (-1.05,0); \coordinate (z) at (1.05,0);
\draw (w)--(z) (w)--(-2.2,1.3) (w)--(-2.35,-.65)
      (w)--(-1.35,-1.62) (z)--(2.23,-1.18);
\draw[added] (z)--(2.23,1.3);
\node[dot,label=below left:$z$] at (z) {};
\node[dot,label=above right:$w$] at (w) {};
\node at (0,1.05) {$U$}; \node at (0,-.96) {$Y$};
\node at (2.12,0) {$V$}; \node at (-2.06,.23) {$X$};
\node[panel] at (0,-2.14) {A trivalent end and the thread $UY$};
\end{scope}
\end{tikzpicture}
\caption{The choice of $X,U,V,Y$ around a thread.}
\label{fig:thread}
\end{figure}

Figure~\ref{fig:thread} illustrates the two choices in the proof
of Lemma~\ref{four}. Each line represents a thread, with $UV$
highlighted. On the left all four faces meet at $z$ and the
corner of $W$ is opposite $UV$. On the right $z$ has degree
$3$ and $X,Y$ meet at the other end $w$ of the thread $UY$.
If $w$ also has degree $3$, then $X$ and $Y$ share a thread.

Let $e$ be an edge of $XU$ and $e'$ an edge of $VY$ in $G$.
The first two inequalities in \eqref{fourweights} allow us to
apply Lemma~\ref{comparison}. Its labeling has two additional
occurrences, one between $U,V$ and one between $X,Y$. We select
both. We also select two original edges of $UV$ if it has at
least two edges. Otherwise we select its only edge and an edge
of $UY$, which exists by the last inequality in
\eqref{fourweights}. These are the two selections of
Section~\ref{sec:selection}. As there, let $a,a'$ be the two
selected original edges.

\subsection{The choice of a signature}

As in Section~\ref{sec:selection}, deleting $e,e'$ gives a graph
$K$ with merged faces $A$ from $X,U$ and $B$ from $V,Y$.
The unselected coordinates give $H_1,\ldots,H_{q-4}$, and the
union of the four selected classes after removal of the selected
occurrences is $P$. It remains to check one of the two conditions
on $A,B$ in Lemma~\ref{choose}.

If $q=4$, the graph $K-P$ has only the two selected original
edges. They form a forest since $G$ is simple. Thus $A$ and $B$
are in the same region.

Suppose that $m(U,V)+m(U,Y)+m(X,Y)\geq3$. Only two of these
original edges were selected. All occurrences between $U,V$,
between $U,Y$ and between $X,Y$ have distinct coordinates.
Indeed, two occurrences sharing a face have distinct coordinates,
and Lemma~\ref{comparison} deals with the remaining pair of
types $UV,XY$. Hence any of the unselected original edges among
the three types belongs to some $H_i$. Since it is incident with
$A$ and $B$ in $K$, we may choose it as $g$ in Lemma~\ref{choose}.

In the last case of Lemma~\ref{four}, at least $q-2$ edges
of $W$ lie on $XW$ or $WY$. Since only $q-4$ edges of $W$
belong to the $H_i$, at least two edges of these threads
belong to $P$. If both threads meet $P$, then $A,B$ are in
the same region. Otherwise one thread gives two edges of $P$
for the crossing to $W$, and any edge of the other serves
as $g$. The exception allowed in Lemma~\ref{choose} is
therefore unnecessary here.

In each case Lemma~\ref{choose} gives a signature $\sigma'$
with no super-negative cycle. By Section~\ref{sec:choice},
$E^-_{\sigma'}$ extends to a partition into $q$ signatures.
This contradicts the choice of $(G,\sigma)$.

This completes the induction for unit lengths. Lemma~\ref{subdivide}
gives existence for all nonnegative integral lengths, and the
permutation and translation on a tight cycle give the extension
assertion of Theorem~\ref{words}.

\begin{proof}[Proof of Theorem~\ref{main}]
A map restricts to a map on each cycle, with the same switching
at its vertices. Conversely, if every cycle maps to $\SPC(k)$,
Lemma~\ref{cycles} gives the hypotheses of Theorem~\ref{words}
on cycles with $q=k+1$ and all lengths $1$. The edge vectors
given by Theorem~\ref{words} are then unit vectors, so the
assertion follows from Lemma~\ref{unit}.
\end{proof}

\begin{corollary}\label{unsigned}
For every integer $t\geq1$, every planar graph of odd girth at
least $2t+1$ maps to the projective cube $\PC(2t)$.
\end{corollary}
\begin{proof}
With all edges negative the negative cycles are exactly the odd
cycles. The length conditions of Lemma~\ref{cycles} hold for
$k=2t$, so Theorem~\ref{main} gives a signed map. Forgetting the
signs gives the desired homomorphism.
\end{proof}

\subsection{Extending an assignment of words}\label{sec:extension}

In Theorem~\ref{words} we may start with an assignment on one
tight cycle. We now allow the tight cycle to depend on the pair
of vertices. For a set of at most three vertices the distances
between the words determine the assignment up to a translation
and a permutation of the coordinates. Under the hypothesis on
tight cycles, we show that the same holds for any number of
vertices on a common facial cycle.

\Needspace{13\baselineskip}
\hypertarget{extensionC}{}
\begin{extensionC}
Let $q\geq3$ be an integer. Let $(G,\sigma)$ be a signed plane
graph with nonnegative integral edge lengths $h$ such that each
positive cycle has even weight and each negative cycle has weight
at least $q$ and the parity of $q$. Let $Z$ be a set of vertices
such that either $|Z|\leq3$ or all vertices of $Z$ lie on one
facial cycle. Suppose that each pair of distinct vertices $u,v$
of $Z$ lies on a negative cycle of weight $q$. For each such pair
let $L_{uv}$ be one of the two $uv$-paths on one such cycle.

An assignment of words $p(u)\in\wordset{q}$ to the vertices
$u\in Z$ extends to an assignment satisfying \eqref{weights}
on all edges of $G$ if and only if, for each pair $u,v$,
\[
             |p(u)+p(v)+\epsilon(L_{uv})\one|=h(L_{uv}).
\]
\end{extensionC}

\begin{proof}
On a tight cycle the supports of the edge vectors partition the
coordinates and each has size equal to the length of the edge.
Summing along $L_{uv}$ proves necessity.

Conversely, let $f$ be a solution given by Theorem~\ref{words}.
By necessity, the words of $f$ and those of $p$ on $Z$ have the
same pairwise distances. Indeed, the distance for $u,v$ is
$h(L_{uv})$ if $L_{uv}$ is positive and $q-h(L_{uv})$ otherwise.
For $|Z|\leq1$ a translation suffices, so we may assume $|Z|\geq2$.

We use the cyclic order of $Z$ on the facial cycle, or any cyclic
order if $|Z|\leq3$. For two coordinates $i,j$, the vertices $v$
of $Z$ for which $f(v)_i\ne f(v)_j$ form a circular interval,
possibly empty or all of $Z$. To see this, let
$\varphi(v)=f(v)_i+f(v)_j$ in $\mathbb F_2$ for every vertex
$v$ of $G$. On a tight cycle $\varphi$ changes at most twice,
since each of $i,j$ occurs in just one edge vector and the sign
contributes equally to the two coordinates. Hence two vertices
of $Z$ with the same value of $\varphi$ can be joined by a path
on which $\varphi$ is constant. Four vertices in cyclic order
with values $0,1,0,1$ would therefore give disjoint paths joining
the two opposite pairs, which is impossible on a facial cycle.

We compare the two assignments by looking at the places where
a coordinate changes as we go around $Z$. At each vertex $v$
of $Z$ for which $f(v)_1=1$, we complement both $f(v)$ and
$p(v)$. This preserves equality of the two distance matrices,
since complementing just one of two words changes their
distance from $d$ to $q-d$. On $Z$ the first coordinate of $f$
is now constant, and the sum of any two coordinates is unchanged.

For each coordinate $i$, let $D_i$ be the set of gaps between
successive vertices of $Z$ at which this coordinate of $f$
changes. By the circular interval property,
$|D_i\dd D_j|\leq2$ for all $i,j$. Since $D_1$ is empty,
each nonempty $D_i$ consists of two gaps, and any two such
sets intersect.

Suppose first that some gap belongs to every nonempty $D_i$.
Starting just after this gap, we list the vertices of $Z$ in
order. Each coordinate of $f$ changes at most once along the
list. Thus the distance between the first and last words is
the sum of the distances between successive words. The same
equality holds for $p$, so each of its coordinates also changes
at most once. At each step the number of coordinates that
change is the same in both assignments. After translating the
first word of each list to $0$, we can therefore match the
coordinates by a permutation.

Otherwise the nonempty $D_i$ are the three pairs of a set of
three gaps. Indeed, if two of the pairs are $\{a,b\}$ and
$\{a,c\}$, a pair missing $a$ must be $\{b,c\}$, and no other
pair meets all three. The three gaps divide $Z$ into three
intervals. On each interval $f$ is constant, and hence so is
$p$. Translating the first of the three words to $0$ in each
assignment, we are left with two words to compare. Their weights
and their distance determine the size of the intersection of
their supports, hence the number of coordinates of each of the
four types. Again a permutation matches the coordinates.

In either case a permutation followed by a translation takes
$f$ to $p$ on $Z$. Both operations commute with complementation,
so the same holds for the original words. Applying these
operations to $f$ on all of $G$ gives the desired extension.
\end{proof}

\FloatBarrier
\Needspace{16\baselineskip}
\part*{II.\quad The edge-coloring proof}
\section{Removing one perfect matching}\label{sec:matching}

We now prove Theorem~\ref{regular} independently of
Theorem~\ref{main}. In this part adding or deleting $xy$ changes
the multiplicity of the pair $x,y$ by $1$.

Let $q\geq2$, let $G$ be a $q$-graph and let $M$ be a perfect matching of $G$.
Each perfect matching meets each odd cut in an odd number of
edges. The graph $G-M$ is a $(q-1)$-graph if and only if
\begin{equation}\label{matchingtest}
           |M\cap\delta_G(Z)|\leq|\delta_G(Z)|-q+1
                      \qquad(|Z|\text{ odd}).
\end{equation}
Thus an odd cut of size $q$ must be met once, while an odd cut of size $q+2$
may be met once or three times. A perfect matching need not
satisfy these conditions.

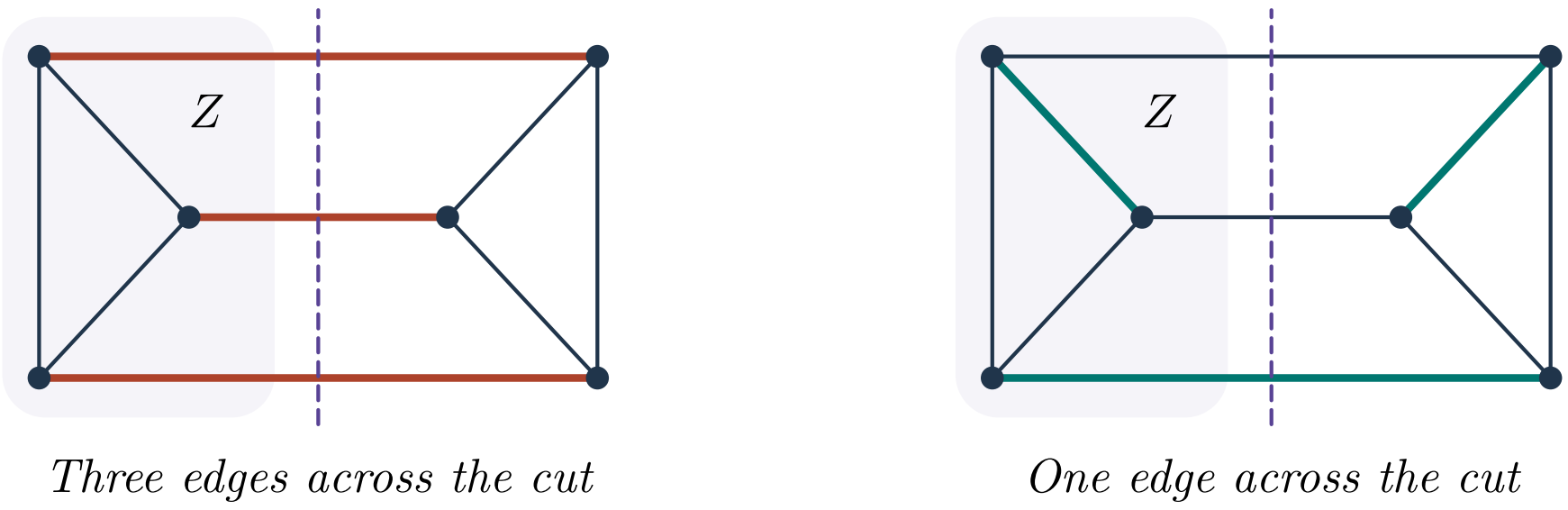
\begin{figure}[htbp]
\centering
\begin{tikzpicture}[graph]
\foreach \s/\case in {0/1,7/2}{
 \begin{scope}[xshift=\s cm]
 \fill[iris!6,rounded corners=9pt] (-2.32,-1.47) rectangle (-.32,1.47);
 \foreach \i/\y in {1/1.18,2/0,3/-1.18}{
   \coordinate (l\i) at ({-2.05+1.10*(\i==2)},\y);
   \coordinate (r\i) at ({2.05-1.10*(\i==2)},\y);}
 \draw (l1)--(l2)--(l3)--cycle (r1)--(r2)--(r3)--cycle;
 \foreach \i in {1,2,3} \draw (l\i)--(r\i);
 \ifnum\case=1
   \foreach \i in {1,2,3} \draw[old,line width=1.6pt] (l\i)--(r\i);
   \node[panel] at (0,-1.93) {Three edges across the cut};
 \else
   \draw[added,line width=1.6pt] (l2)--(l1) (r1)--(r2);
   \draw[added,line width=1.6pt] (l3)--(r3);
   \node[panel] at (0,-1.93) {One edge across the cut};
 \fi
 \foreach \p in {l1,l2,l3,r1,r2,r3}\node[dot] at (\p) {};
 \draw[densely dashed,iris] (0,-1.52)--(0,1.52);
 \node at (-.82,.78) {$Z$};
 \end{scope}}
\end{tikzpicture}
\caption{Two perfect matchings of the triangular prism.}
\label{fig:prism}
\end{figure}

For example, the perfect matching on the left of
Figure~\ref{fig:prism} is itself an odd cut of the triangular
prism. Its deletion leaves two triangles, whereas deletion of
the matching on the right leaves a $6$-cycle.

\subsection{The change along a path}

\begin{figure}[htbp]
\centering
\begin{tikzpicture}[graph]
\foreach \s/\case in {0/0,7.3/1}{
\begin{scope}[xshift=\s cm]
\coordinate (x) at (-1.8,1.02); \coordinate (u) at (-1.8,-1.02);
\coordinate (v) at (1.8,-1.02); \coordinate (y) at (1.8,1.02);
\foreach \h in {-1.8,1.8}{
 \fill[ink!5,rounded corners=10pt] (\h-.46,-1.46) rectangle (\h+.46,1.46);}
\draw (u)--(v);
\ifnum\case=0
 \draw[old] (x)--(u) (v)--(y);
 \node at (0,0) {$G$};
\else
 \draw[added] (x)--(y) (u) to[bend left=15] (v);
 \node at (0,.13) {$G'$};
\fi
\foreach \p in {x,u,v,y} \node[dot] at (\p) {};
\node[left] at (x) {$x$}; \node[left] at (u) {$u$};
\node[right] at (v) {$v$}; \node[right] at (y) {$y$};
\node[below] at (-1.8,-1.49) {$A$}; \node[below] at (1.8,-1.49) {$B$};
\end{scope}}
\draw[move] (2.65,0)--(4.65,0);
\end{tikzpicture}
\caption{The switch along $xuvy$.}
\label{fig:switch}
\end{figure}
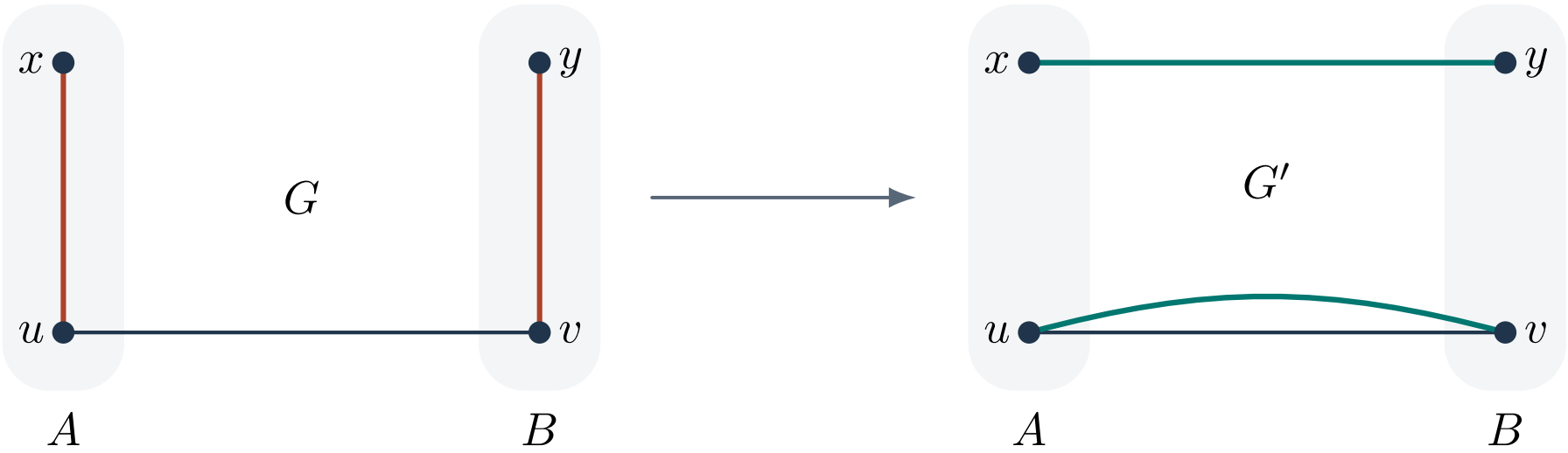

Let $xuvy$ be a path on four distinct vertices of $G$.
Following \cite{CES,DKK}, we replace one copy each of $xu$ and
$vy$ by one new copy each of $uv$ and $xy$. Thus
\begin{equation}\label{switchformula}
                       G'=G-xu-vy+uv+xy.
\end{equation}
We call this change a switch along the path. It preserves all
degrees. Figure~\ref{fig:switch} shows the path and the two new
edges. The shaded pairs indicate the vertices we shall identify
in a subgraph. We first work without a planarity assumption.
In Section~\ref{sec:planar} we justify the switch in a minimum
planar counterexample.

If $G'$ has a proper $q$-edge-coloring, each color class is a
perfect matching. If some color occurs both on a copy
of $uv$ and on a copy of $xy$, we may permute parallel copies
so that the two new edges have that color. Replacing these two
edges of its matching by $xu,vy$ gives a coloring of $G$.
We are interested in the case where this direct reversal is not
available.

\begin{lemma}\label{switch}
Let $q\geq4$ and let $xuvy$ be a path on four distinct vertices
in a $q$-graph $G$. Let $G'=G-xu-vy+uv+xy$ be given a proper
$q$-edge-coloring. We assume that four edges with four different
colors have been selected in one of the following ways and that
the selection includes both new edges.
\begin{enumerate}
\item Three copies of $uv$ and one copy of $xy$ are selected.
\item Two copies of $uv$, one copy of $uy$ and one copy of $xy$
are selected.
\end{enumerate}
Let $P$ consist of the four selected color classes with the four
selected edges removed. Let $H$ be the union of the other $q-4$
color classes. Both $P$ and $H$ are viewed as spanning subgraphs
on the original vertex set. Let $A=\{x,u\}$ and $B=\{v,y\}$.

If $q>4$ and $P$ has no path from $A$ to $B$, we assume that
there is an edge $h=st$ of $H$ with the following property.
There are paths in $P$ from $A$ to $s$ and from $B$
to $t$, on each of which at most one edge has no parallel edge
in $P$. Either path may have length $0$.

Then $G$ has a perfect matching $M$ such that $G-M$ is a
$(q-1)$-graph.
\end{lemma}

\subsection{Proof of the matching lemma}

\begin{proof}[Proof of Lemma~\ref{switch}]
Let $r=q-4$, and let $H_1,\ldots,H_r$ be the perfect matchings
whose union is $H$. Among the four selected edges, two are old
edges, denoted by $a,a'$. These are two copies of $uv$ in the
first selection, and a copy each of $uv$ and $uy$ in the second.
The edges of $G$ consist of the edges of $P$, the edges of $H$
and the four edges $xu,vy,a,a'$.

Each color class of $P$ misses one vertex of $A$ and one of
$B$, the ends of the removed edge, and meets every other
vertex once. In particular no edge of $P$ has both ends in
the same pair. Identifying $x,u$ to $\alpha$ and $v,y$ to
$\beta$ in $P$ therefore gives a loopless $4$-regular graph
$\overline P$ with a proper $4$-edge-coloring. Let $\pi(w)$
be the image of a vertex $w$ under these identifications.

The degrees in $P$ at $x,u$ are $3$ and $1$, respectively,
since the four removed edges meet $x$ once and $u$ three times.
At $v,y$ the degrees are $1$ and $3$ in the first selection
and $2$ and $2$ in the second. We mark the unique edge of $P$
at $u$, and in the first selection we also mark the unique edge
at $v$. An edge may carry both marks. We seek a perfect matching
of $\overline P$ which avoids the marks and leaves a connection
from $\alpha$ to $\beta$, possibly using edges of $H$.

\medskip
\noindent\emph{The allowed directions in $H$.}
If $\alpha,\beta$ belong to the same component of $\overline P$,
we allow both directions on each edge of $H$. We now describe
the directions when they belong to different components and
$r>0$. In this case $P$ has no path from $A$ to $B$. We shall
restrict the directions so that an odd cut violating the required
bound would prevent us from reaching $\beta$ from $\alpha$.

Let $h=st$ be the edge given by the hypothesis. Thus $\pi(s)$
belongs to the component of $\alpha$ and $\pi(t)$ to that of
$\beta$. We may assume $h\in H_1$. We allow $h$ to be traversed
only from $t$ to $s$.

For each $i$ with $2\leq i\leq r$, the union $H_1\cup H_i$ is
a disjoint union of even cycles. Deleting $h$ from its cycle
gives a path $L_i$ from $t$ to $s$, possibly of length $1$.
On $L_i$ we direct the edges of $H_i$ from $t$ towards $s$.
All other edges of $H$ apart from $h$ may be traversed in
either direction. In particular this applies to every edge of
$H_1\setminus\{h\}$, even if it belongs to several paths $L_i$.
Figure~\ref{fig:oriented} illustrates the directions on a
cycle of length $6$.

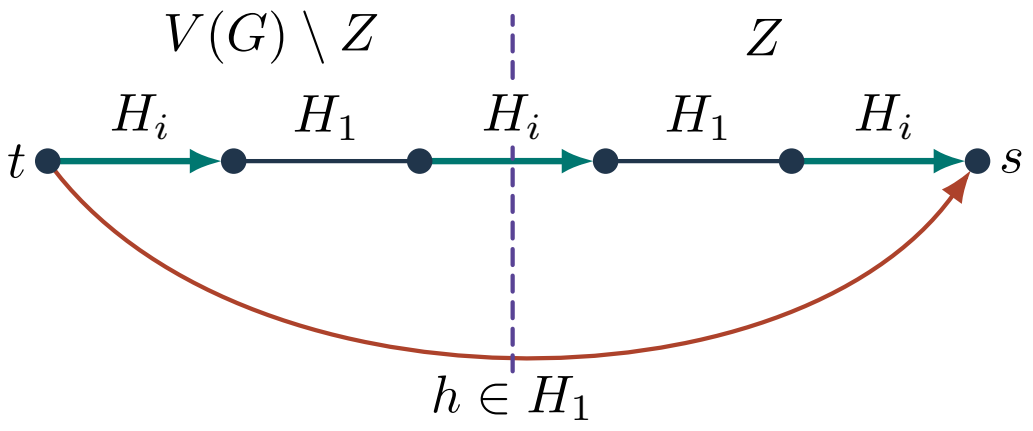
\begin{figure}[htbp]
\centering
\begin{tikzpicture}[graph,x=1.23cm,y=1cm]
\foreach \i in {0,...,5} \coordinate (p\i) at (\i,0);
\draw[added,-{Latex[length=2.2mm]},shorten >=2pt] (p0)--node[above] {$H_i$}(p1);
\draw (p1)--node[above] {$H_1$}(p2);
\draw[added,-{Latex[length=2.2mm]},shorten >=2pt] (p2)--node[above] {$H_i$}(p3);
\draw (p3)--node[above] {$H_1$}(p4);
\draw[added,-{Latex[length=2.2mm]},shorten >=2pt] (p4)--node[above] {$H_i$}(p5);
\draw[rust,thick,-{Latex[length=2.2mm]},shorten >=2pt] (p0) .. controls (1,-1.7) and (4,-1.7) .. node[below] {$h\in H_1$} (p5);
\foreach \i in {0,...,5}\node[dot] at (p\i) {};
\node[left] at (p0) {$t$}; \node[right] at (p5) {$s$};
\draw[iris,densely dashed] (2.5,-1.39)--(2.5,.09) (2.5,.55)--(2.5,.96);
\node at (1.2,.82) {$V(G)\setminus Z$}; \node at (3.85,.82) {$Z$};
\end{tikzpicture}
\caption{The permitted directions on $L_i$ and $h$.}
\label{fig:oriented}
\end{figure}

With these directions, for any vertex set $Z$ with $s\in Z$
and $t\notin Z$ we have
\begin{equation}\label{directions}
 \text{No edge of $H$ permits leaving $Z$}
 \quad\Longleftrightarrow\quad
 |\delta_G(Z)\cap H_i|=1\quad (1\leq i\leq r).
\end{equation}
Indeed, $h$ enters $Z$. If no edge of $H$ permits leaving $Z$, no
edge available in both directions crosses the cut. Thus $h$
is the only crossing in $H_1$, and each path $L_i$ enters
$Z$ exactly once, on an edge of $H_i$. For $i\geq2$
the edges of $H_i$ outside $L_i$ are available in both
directions.

Conversely, if each matching crosses just once, no edge of
$H_1$ on $L_i$ crosses. Thus $L_i$ uses the unique crossing
of $H_i$ to enter $Z$. This edge is directed into $Z$, as
is $h$. This proves \eqref{directions}, also for $r=1$.

\medskip
\noindent\emph{One connection in each component.}
We form a multigraph $D$ on the components of $\overline P$.
Each edge $ww'$ of $H$ for which $\pi(w),\pi(w')$ lie in
different components joins those components in $D$. We claim
that there is a path in $D$ from the component of $\alpha$
to that of $\beta$ respecting the allowed directions. If the
components coincide, we use the path of length $0$.

Suppose that no such path exists. Let $Z$ consist of
the vertices $w$ of $G$ for which the component of $\pi(w)$
is reachable from that of $\alpha$. Then $A\subseteq Z$,
$B\cap Z=\emptyset$ and no edge of $P$ leaves $Z$. Each
color class of $P$ therefore pairs all but one vertex of
$Z$, so $|Z|$ is odd. If $r>0$, we have $s\in Z$ and
$t\notin Z$. By \eqref{directions} each $H_i$ crosses just
once. The only other crossing edges are $a,a'$. Thus in
all cases $|\delta_G(Z)|=r+2=q-2$, a contradiction.

Along this path in $D$, each component is visited at most
once. In each visited component the incoming and outgoing
edges of $H$ give the points of entry and exit, with $\alpha$
as the first point of entry and $\beta$ as the last point
of exit.

In each visited component we use Corollary~\ref{marked}
with one edge at the point of entry and one at the point of exit.
At $\alpha$ and $\beta$ we use the marked edges whenever there
is a mark. Where there is no mark, any incident edge suffices.

If the path has positive length, we use in the first component
the image under $\pi$ of the path from $A$ to $s$ as $Q$.
In the last component we start at $\beta$ and use the image
of the path from $B$ to $t$. Parallel edges in $P$ remain
parallel in $\overline P$, so these walks satisfy the hypothesis
of the corollary. In all other applications $Q$ has length $0$.

Let $N$ be the union of the color classes given by the corollary,
one in each visited component, and any one color class in each
unvisited component. This perfect matching of $\overline P$
misses the marks. In $\overline P-N$ each point of entry is
still joined to its point of exit. Thus the path in $D$ lifts
to a walk from $\alpha$ to $\beta$ using edges of $\overline P-N$
and permitted traversals of $H$. If the walk uses $H$, we also
have connections in $\overline P-N$ from $\alpha$ to $\pi(s)$
and from $\beta$ to $\pi(t)$.

On separating the pairs again, the edges of $N$ match exactly one
vertex of $A$ and one vertex of $B$, and every vertex outside
the two pairs. The edge at $u$ was marked, so $N$ misses $u$.
In the first selection $N$ also misses $v$, and we can add one
copy of $uv$. In the second selection $N$ misses exactly one
of $v,y$, and there is a selected old edge from $u$ to each of
them. Let $a_0$ be the edge added to $N$ and $a_1$ the other one
of $a,a'$. Thus $M=N\cup\{a_0\}$ is a perfect matching of $G$.

\medskip
\noindent\emph{The cubic graph that remains.}
Let $T$ be the spanning subgraph obtained from $G-M$ by deleting
the $q-4$ perfect matchings $H_1,\ldots,H_r$. Every vertex of $T$
has degree $(q-1)-(q-4)=3$, and
\[
                    E(T)=(E(P)\setminus N)\cup\{xu,vy,a_1\}.
\]
We claim that the only possible bridge of $T$ is $a_1$.

Indeed, in $T-a_1$ the two ends of $a_1$ have degree $2$,
one incident with $xu$ and the other with $vy$. Contracting
$xu$ and $vy$ gives precisely $\overline P-N$. Thus $T-a_1$
is obtained from $\overline P-N$ by two subdivisions, possibly
of the same edge as in Figure~\ref{fig:undo}. Every edge of
$\overline P-N$ lies on a cycle, being in the union of two of
the remaining color classes in its component. The same holds
after subdivision.

\begin{figure}[htbp]
\centering
\begin{tikzpicture}[graph]
\begin{scope}[xshift=-3.3cm]
\foreach \s/\n in {-1/alpha,1/beta}{
 \coordinate (\n) at (\s*1.05,0);
 \draw (\s*2.15,1)--(\n)--(\s*2.15,-1);
 \node[dot] at (\n) {};}
\draw[added] (alpha)--(beta);
\node[above=4pt] at (alpha) {$\alpha$}; \node[above=4pt] at (beta) {$\beta$};
\node[panel] at (0,-1.48) {An edge of $\overline P-N$};
\end{scope}
\draw[move] (-.75,0)--(.75,0);
\begin{scope}[xshift=3.45cm]
\foreach \s in {-1,1} \draw (\s*2.35,1)--(\s*1.56,0)--(\s*2.35,-1);
\draw (-1.56,0)--(-.6,0) (.6,0)--(1.56,0);
\draw[added] (-.6,0)--(.6,0);
\draw[old] (-.6,0) to[bend left=60] node[above] {$a_1$} (.6,0);
\foreach \x/\l in {-1.56/x,-.6/u,.6/v,1.56/y}{
 \node[dot] at (\x,0) {}; \node[below=2pt] at (\x,0) {$\l$};}
\node[panel] at (0,-1.48) {The two subdivisions and $a_1$};
\end{scope}
\end{tikzpicture}
\caption{Two subdivisions of the same edge.}
\label{fig:undo}
\end{figure}
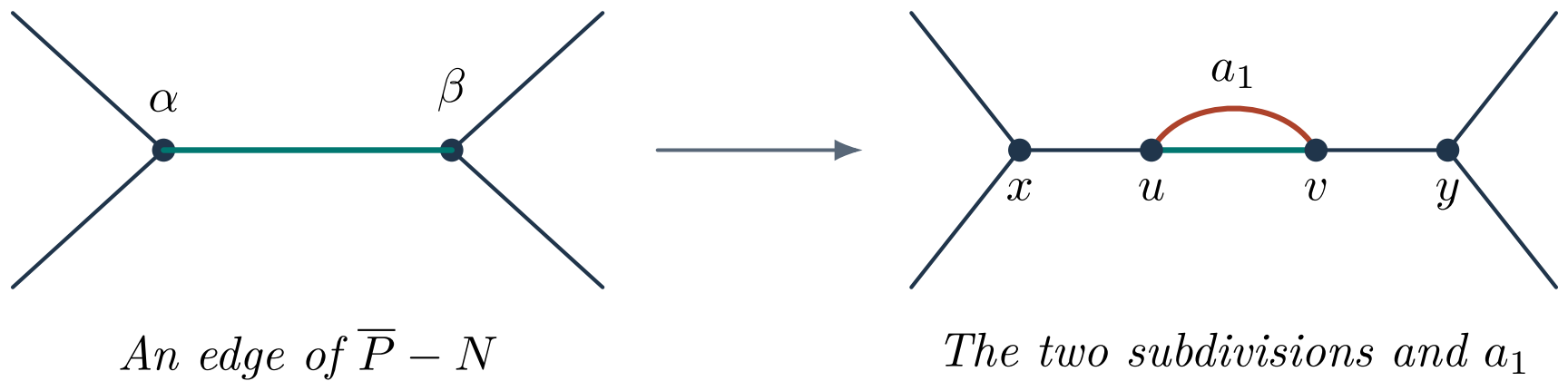

\medskip
\noindent\emph{The odd cuts of $G-M$.}
Let $Z$ be an odd set with fewer than $q-1$ edges leaving it
in $G-M$. Each of the $r$ perfect matchings $H_i$ meets this
cut oddly. So does $T$, since $|\delta_T(Z)|\equiv3|Z|\pmod2$.
These $q-3$ positive odd summands have sum less than $q-1$,
so each is $1$. The unique edge of $\delta_T(Z)$ is a bridge
of $T$ and must therefore be $a_1$.

In particular neither $xu$ nor $vy$ crosses the cut. Thus
the identifications respect its shores. Since $a_1$ crosses,
the pairs lie on opposite shores. As $G$ has even order, we
may assume that
$A\subseteq Z$ and $B\cap Z=\emptyset$. No edge of
$\overline P-N$ crosses, so our walk from $\alpha$ to $\beta$
uses an edge of $H$. The connections to $\pi(s)$ and $\pi(t)$
then give $s\in Z$ and $t\notin Z$. By \eqref{directions}
no edge of $H$ permits leaving $Z$, contradicting the
existence of the walk. Thus $G-M$ is a $(q-1)$-graph.
\end{proof}

\FloatBarrier
\section{The planar induction}\label{sec:planar}

\subsection{The choice of a counterexample}

We prove Theorem~\ref{regular} by induction on $q$. The cases
$q=1,2$ are immediate, since every component of a $2$-graph is
an even cycle. For $q=3$ the result follows from the Four-Color
Theorem by Tait's reformulation.

Let $q\geq4$ and assume that every planar $(q-1)$-graph has a proper
$(q-1)$-edge-coloring. If a planar $q$-graph $G$ has a perfect matching
$M$ satisfying \eqref{matchingtest}, then $G-M$ can be colored
by induction, and a new color on $M$ finishes the proof. Thus
Lemma~\ref{switch} will suffice whenever we can find the indicated
path, coloring and four edges.

We assume for a contradiction that some planar $q$-graph has no proper $q$-edge-coloring.
We first minimize its order. For vertices $u,v$ let $m(u,v)$ be
the number of edges joining them. The \emph{simple support} of the
graph has one edge for each pair with positive multiplicity.
Among counterexamples of minimum order, we fix a graph $G$ maximizing
\begin{equation}\label{edgescore}
                  \sum_{\{u,v\}\subseteq V(G)}2^{m(u,v)}
\end{equation}
over unordered pairs of distinct vertices. In Part II a
\emph{minimum counterexample at $q$} means a planar $q$-graph
chosen with this minimum order and maximum sum.

\begin{lemma}\label{largecut}
Let $q\geq4$ and let $G$ be a minimum counterexample at $q$.
The graph $G$ is connected and every odd cut with at least two
vertices on each shore has at least $q+2$ edges. Its simple
support is two-connected and has minimum degree at least $3$.
\end{lemma}

\begin{proof}
By minimality $G$ is connected and has even order at least $4$.
If $v$ were a cut vertex, some component of $G-v$ would have odd
order and hence would send at least $q$ edges to $v$. This
leaves no edge from $v$ to any other component. Thus the simple
support is two-connected.

For every set $Z$ of odd order,
\[
                 |\delta_G(Z)|=q|Z|-2|E_G(Z)|\equiv q\pmod2 .
\]
It suffices to exclude a cut of size $q$ with both shores of odd
order greater than $1$. Let $Z$ be one shore of such a cut.
Some component of $G[Z]$ has odd order and has at least $q$
edges leaving it. All these edges leave $Z$. Any other component
of $G[Z]$ would also require an edge to the other shore by
connectivity. Thus $G[Z]$ is connected. The same proof applies to
the complement of $Z$.

Contracting either shore and deleting the resulting loops gives
a smaller planar $q$-graph. Indeed, the contracted shore is
connected and of odd order, so each odd cut lifts to an odd cut
of the same size. By minimality both graphs have proper
$q$-edge-colorings. The cut edges receive all $q$ colors in each
coloring. Permuting the colors in one of them gives agreement on
the cut and hence a proper $q$-edge-coloring of $G$, a contradiction.

It remains to check the minimum degree of the support. On four
vertices, any pair and its complementary pair have the same
multiplicity. Indeed, the degree sum on either pair is $2q$ and
counts the same cut edges once and its internal edges twice.
Pairing the edges on complementary pairs would therefore partition
the graph into perfect matchings. Thus $G$ has at least six
vertices. If a vertex had only two neighbors, the set of these
three vertices would contain at least $q$ edges. At most
$3q-2q=q$ edges would leave this set, contrary to the odd cut
bound just proved.
\end{proof}

\subsection{When the switched graph has a coloring}

We fix a plane drawing of the simple support $L$ of $G$, and draw
the copies of each edge in a narrow strip along that edge.
Faces and cyclic orders in the rest of the proof refer to
the drawing of $L$.

\begin{lemma}\label{legal}
Let $q\geq4$ and let $G$ be a minimum counterexample at $q$.
Let $L$ be a plane drawing of its simple support, and let $m(u,v)$
denote the multiplicity in $G$ of a pair of distinct vertices $u,v$.
Let $xuvy$ be a path on four distinct vertices of $L$ with
$x,y$ on a common face of $L$. If
\[
                   m(u,v)\geq\max\{m(x,u),m(v,y)\},
\]
then $G'=G-xu-vy+uv+xy$ is a planar $q$-graph with a proper
$q$-edge-coloring. In every such coloring the sets of colors on
the copies of $uv$ and on the copies of $xy$ are disjoint.
\end{lemma}

\begin{proof}
The new $xy$ edge can be drawn inside the common face, with its
ends approaching $x,y$ in the corresponding sectors between the
strips. The new $uv$ edge is drawn next to an old copy. The strips
can be made sufficiently narrow that the two additions do not
intersect. No loop is created, and all four affected vertices
keep their degrees. Any cut decreases by at most $2$, since only
two edges are removed. A cut with a singleton shore has unchanged
size. All other odd cuts had size at least $q+2$ by
Lemma~\ref{largecut}, so $G'$ is a planar $q$-graph.

In \eqref{edgescore}, the gain for $u,v$ is $2^{m(u,v)}$. The
losses for $x,u$ and $v,y$ are $2^{m(x,u)-1}$ and $2^{m(v,y)-1}$,
whose sum is at most that gain. The pair $x,y$ gives a further
gain of $2^{m(x,y)}$, even if there was no $xy$ edge in $G$.
Thus $G'$ has a coloring by the choice of $G$. A common color
on $uv$ and $xy$ would give a coloring of $G$ by the reversal
described after \eqref{switchformula}.
\end{proof}

\subsection{Completion of the edge-coloring proof}\label{sec:endregular}

We apply Lemma~\ref{four} with $\mathcal A=F(L)$ and
$\mathcal B=V(L)$, giving each edge of the simple support $L$
its multiplicity in $G$ as weight. Indeed, $L$ is two-connected
with minimum degree at least $3$ by Lemma~\ref{largecut}.
Its faces are bounded by cycles of length at least $3$ since
it is simple. The weights at each vertex sum to $q$.

Let $x,u,v,y$ be the four vertices given by Lemma~\ref{four},
in the roles of $X,U,V,Y$, respectively. The vertices $x,y$
belong to a common face. The path $xuvy$ satisfies the inequalities
of Lemma~\ref{legal} by \eqref{fourweights}, so the switched
graph $G'$ has a proper $q$-edge-coloring.

\begin{figure}[htbp]
\centering
\begin{tikzpicture}[graph]
\begin{scope}
\coordinate (u) at (-.93,-.78); \coordinate (v) at (.93,-.78);
\coordinate (y) at (0,1.05); \coordinate (x) at (-1.9,.75);
\draw (x)--(u)--(v)--(y)--(u);
\draw[iris,densely dashed] (x) to[bend left=22] (y);
\foreach \p/\where in {u/below,v/below,x/above,y/above}
 {\node[dot] at (\p) {}; \node[\where] at (\p) {$\p$};}
\node[panel] at (-.45,-1.7) {A triangle};
\end{scope}
\begin{scope}[xshift=4.15cm]
\coordinate (u) at (-1,-.78); \coordinate (v) at (1,-.78);
\coordinate (x) at (-1,1.02); \coordinate (y) at (1,1.02);
\draw (x)--(u)--(v)--(y)--cycle (u) to[bend left=14] (v);
\foreach \p/\where in {u/below,v/below,x/above,y/above}
 {\node[dot] at (\p) {}; \node[\where] at (\p) {$\p$};}
\node[panel] at (0,-1.7) {A quadrilateral};
\end{scope}
\begin{scope}[xshift=8.8cm]
\foreach \ang/\name in {90/w,162/x,234/u,306/v,18/y}
 \coordinate (\name) at (\ang:1.32);
\draw (x)--(u)--(v)--(y) (u) to[bend left=16] (v);
\draw[added] (x)--(w)--(y);
\draw[iris,densely dashed] (x)--(y);
\foreach \p/\where in {u/below,v/below,x/left,y/right,w/above}
 {\node[dot] at (\p) {}; \node[\where] at (\p) {$\p$};}
\node[panel] at (0,-1.7) {A pentagon};
\end{scope}
\end{tikzpicture}
\caption{Three choices of the path $xuvy$.}
\label{fig:local}
\end{figure}
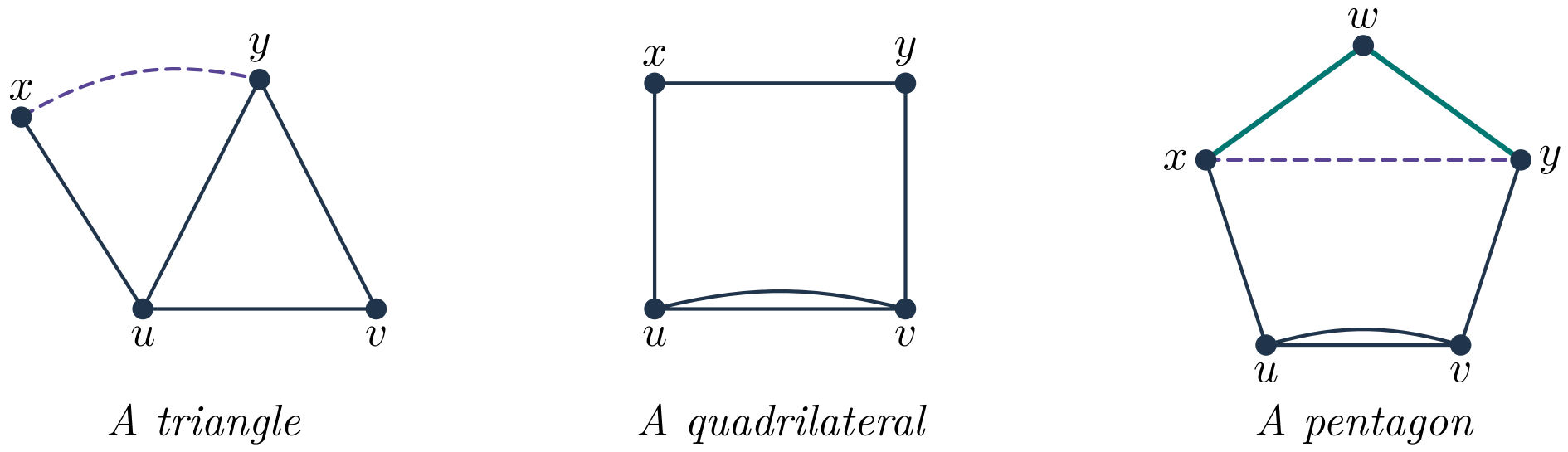

Figure~\ref{fig:local} shows how the path arises on small faces.
At the triangle $uvy$, the edge $ux$ is next to $uy$ at $u$ on
the side away from the triangle. In the quadrilateral there is
already an edge $xy$. In the pentagon the two highlighted sides
meet at the fifth vertex $w$. The dashed arcs in the first and
third drawings indicate where the new edge $xy$ can be drawn.

We select the two new edges. If $m(u,v)\geq2$, we also select
two old copies of $uv$. Otherwise we select the old copy of $uv$
and a copy of $uy$, which exists because $m(u,v)+m(u,y)\geq2$.
All copies of $uv,uy,xy$ in $G'$ have distinct colors. Indeed,
each copy of $uy$ meets every copy of $uv$ and of $xy$, and
Lemma~\ref{legal} excludes a common color on $uv$ and $xy$.
In particular the four selected colors are distinct.

Let $A=\{x,u\}$ and $B=\{v,y\}$, and let $P,H$ be the graphs
of Lemma~\ref{switch}. When $q=4$ no further hypothesis is
needed in that lemma. If $m(u,v)+m(u,y)+m(x,y)\geq3$, at least
one old edge of these three types was not selected. Its color
differs from all four selected colors, so it belongs to $H$.
Since it joins $A$ to $B$, we may choose it as $h$.

In the last case of Lemma~\ref{four} we have
$m(x,w)+m(w,y)\geq q-2$ at the fifth vertex $w$. Only $q-4$
edges at $w$ belong to $H$, so at least two edges from $w$
to $\{x,y\}$ belong to $P$. Either $P$ contains a path $xwy$,
or these edges are parallel. In the latter case an edge from
$w$ to the other vertex serves as $h$, with paths of lengths
$1$ and $0$ in Lemma~\ref{switch}.

In all cases Lemma~\ref{switch} gives a perfect matching $M$ for
which $G-M$ is a planar $(q-1)$-graph. By induction $G-M$ has
a proper $(q-1)$-edge-coloring. Giving the edges of $M$ the
remaining color contradicts the choice of $G$ and completes
the proof of Theorem~\ref{regular}.

\FloatBarrier
\section{The correspondence at each degree}\label{sec:duality}

In both parts the Four-Color Theorem is the only nontrivial
initial case. In each proof the same induction step applies
for every $q\geq4$. Thus Part~I gives a common proof of the
planar results on $\SPC(3)$ and $\SPC(4)$ in \cite{NY3,NY4}.
Part~II gives a common proof of the cases $q=4,5$ \cite{Guenin},
$q=6$ \cite{DKK}, $q=7$ \cite{Edwards,CEKS} and $q=8$ \cite{CES}
of Seymour's conjecture for planar $q$-graphs.

We now explain how the two statements correspond to one another
when $q=k+1$. This correspondence was proved in \cite{N07,NRS}.
For the direction from edge-colorings to homomorphisms we use
the folding argument of Lemma~\ref{tightfaces}. Only its proof
at the fixed value of $q$ is needed.

\begin{proposition}\label{equiv}
For every fixed integer $q\geq3$, the following statements are
equivalent.
\begin{enumerate}
\item Every signed planar graph whose cycles all map to $\SPC(q-1)$
maps to $\SPC(q-1)$.
\item Every loopless planar $q$-regular multigraph in which at least
$q$ edges leave each odd set of vertices has a proper $q$-edge-coloring.
\end{enumerate}
\end{proposition}

\begin{proof}
We first assume the homomorphism statement. We work with a
connected plane $q$-graph $D$, since components can be colored
separately. It has no bridge. Indeed, a cut of size $1$ would give
$q|Z|\equiv1\pmod2$ for a shore $Z$, so $Z$ would be odd, contrary
to the cut bound. Let $G$ be its plane dual. We shall give signs
to $G$ so that a cycle is negative exactly when it encloses an odd
number of vertices of $D$ on either side.

Since $D$ has even order, we may partition its vertices into
pairs. Let $B$ be the symmetric difference of the edge sets of
paths joining the respective pairs. Every vertex has odd degree
in $B$. In $G$ we declare the edges corresponding to $B$ negative
and the others positive.

A cycle $C$ of $G$ corresponds to a cut $\delta_D(Z)$ of $D$.
Counting degrees on $Z$ first in $B$ and then in $D$ gives
\[
  \epsilon(C)\equiv |B\cap\delta_D(Z)|\equiv |Z|\pmod 2,
       \qquad |E(C)|=|\delta_D(Z)|\equiv q|Z|\pmod 2.
\]
If $C$ is negative then $Z$ is odd and the cut has size at least
$q$. Lemma~\ref{cycles} gives a map on each cycle. By the first
statement and Lemma~\ref{unit} the edges of $G$ partition into
$q$ signatures. At each vertex $v$ of $D$ the incident edges in
cyclic order correspond to a closed walk of length $q$ in $G$.
This walk is negative by the odd degree of $v$ in $B$. Each
signature meets it oddly, since switching preserves the sign of
every closed walk. There are exactly $q$ occurrences, so every
signature occurs once. Coloring each edge of $D$ by the index of
the corresponding signature gives the second statement.

Conversely, we assume the edge-coloring statement. If the
homomorphism statement fails at this value of $q$, let
$(G,\sigma)$ be a counterexample minimizing $|V(G)|+|E(G)|$.
We fix a plane drawing. By
Lemma~\ref{tightfaces}, the graph $G$ is simple and two-connected,
and every face is bounded by a negative cycle of length $q$.
This conclusion used neither the induction hypothesis nor
any edge-coloring assertion.

Let $D$ be the plane dual of $G$. Then $D$ is $q$-regular.
It is loopless because $G$ has no bridge. We verify the odd cut
condition. Let $Z$ be an odd set of vertices of $D$. In $G$ we
form the symmetric difference of the edge sets of the facial
cycles corresponding to $Z$.
The resulting edge set $B$ corresponds to $\delta_D(Z)$. It
induces even degrees and $|B\cap E^-_\sigma|$ is odd, since each
of the $|Z|$ facial cycles is negative. Thus a cycle decomposition
of $B$ contains a negative cycle, and Lemma~\ref{cycles} gives
\[
                         |\delta_D(Z)|=|B|\geq q.
\]

Thus $D$ is a planar $q$-graph and has a proper $q$-edge-coloring
by the assumed statement. At each vertex every color occurs once.
In $G$ the edges of any one color therefore meet each face once.
Since each face is negative, each such set is a signature by
Lemma~\ref{parity}. The resulting partition into $q$ signatures
gives a map to $\SPC(q-1)$ by Lemma~\ref{unit}, a contradiction.
\end{proof}

There is also a direct correspondence between the two uses of
\theoremA{}. In Lemma~\ref{choose}, deleting $e$ merges $X,U$
into $A$, and deleting $e'$ merges $V,Y$ into $B$. In the dual
these operations identify the corresponding pairs of vertices.
The dual edges of $P$ now form a $4$-regular graph on the faces
of $K$, just as identifying the two pairs in Lemma~\ref{switch}
gives $\overline P$. Two edges of $P$ on a common face of $K$
correspond to dual edges with a common end. Thus the auxiliary
graph $\mathcal X$ in Lemma~\ref{preserve} is the line graph of
this $4$-regular graph, and its components correspond to the
regions.

In the last case of Lemma~\ref{four}, even the bound
$m(X,W)+m(W,Y)\geq q-3$ would suffice in both proofs.
Of these edges, $q-4$ may belong to the sets $H_i$, leaving
only one edge of $P$. This is the reason for allowing one
exception in Corollary~\ref{marked}. By \theoremA{} we can
keep the color of this edge fixed as well as that of the
marked edge.

The two cuts in the proof of Lemma~\ref{choose} explain why
only one edge of the cubic graph in Lemma~\ref{switch} can be
a bridge. Each cut of $G$ gives a subgraph of its dual with even
degree at every vertex, since the cut meets every facial boundary
evenly. With corresponding choices in the two proofs, the union
of these two subgraphs is $T-a_1$ in the notation of
Lemma~\ref{switch}. Each subgraph meets every cut evenly, by
summing degrees on one shore. Thus no edge in their union can
be a bridge of $T$.

\subsection{One interchange seen in the two drawings}

\begin{figure}[htbp]
\centering
\begin{tikzpicture}[graph]
\begin{scope}[xshift=-3.82cm,yshift=-.24cm]
\foreach \i in {0,1,2}{
  \coordinate (u\i) at ({2.12*(\i-1)},1.22);
  \coordinate (v\i) at ({2.12*(\i-1)},-1.22);}
\foreach \a in {u,v}{
  \draw[gold] (\a0)--node[tag] {$2$}(\a1);
  \draw[iris] (\a1)--node[tag] {$3$}(\a2);}
\draw[sea,very thick] (u0) .. controls +(-1.04,-.55) and +(-1.04,.55) ..
  node[tag,circle,draw=sea,inner sep=1.6pt] {$1$}(v0);
\draw[iris] (u0)--node[tag] {$3$}(v0);
\draw[rust] (u0) .. controls +(1,-.55) and +(1,.55) .. node[tag] {$4$}(v0);
\draw[sea] (u1) .. controls +(-.57,-.55) and +(-.57,.55) .. node[tag] {$1$}(v1);
\draw[rust] (u1) .. controls +(.57,-.55) and +(.57,.55) .. node[tag] {$4$}(v1);
\draw[gold] (u2) .. controls +(-1,-.55) and +(-1,.55) .. node[tag] {$2$}(v2);
\draw[sea] (u2)--node[tag] {$1$}(v2);
\draw[rust,very thick] (u2) .. controls +(1.04,-.55) and +(1.04,.55) ..
  node[tag,circle,draw=rust,inner sep=1.6pt] {$4$}(v2);
\foreach \i in {0,1,2}{
 \node[dot,label=above:$u_{\i}$] at (u\i) {};
 \node[dot,label=below:$v_{\i}$] at (v\i) {};}
\node at (-3.31,0) {$e$}; \node at (3.31,0) {$f$};
\node[panel] at (0,-2.14) {The four edge colors of $D$};
\end{scope}
\begin{scope}[xshift=3.78cm,yshift=.32cm]
\coordinate (o) at (0,0);
\foreach \i in {-3,-2,-1,0,1,2,3}
 \coordinate (h\i) at ({.97*\i},0);
\foreach \i/\j/\num/\col in {-3/-2/4/rust,-2/-1/3/iris,1/2/1/sea,2/3/2/gold}
 \draw[\col] (h\i)--node[tag] {$\num$}(h\j);
\draw[sea,very thick] (h-1)--node[tag,circle,draw=sea,inner sep=1.6pt] {$1$}(o);
\draw[rust,very thick] (o)--node[tag,circle,draw=rust,inner sep=1.6pt] {$4$}(h1);
\foreach \d in {1,-1}{
 \draw[gold] (h-3) .. controls +(.25,1.3*\d) and +(-.25,1.3*\d) ..
             node[tag] {$2$}(o);
 \draw[iris] (o) .. controls +(.25,1.3*\d) and +(-.25,1.3*\d) ..
             node[tag] {$3$}(h3);}
\coordinate (m) at (0,-1.96);
\draw[sea] (h-3) .. controls +(-.43,-1.66) and +(-1.58,0) .. node[pos=.59,tag] {$1$}(m);
\draw[rust] (h3) .. controls +(.43,-1.66) and +(1.58,0) .. node[pos=.59,tag] {$4$}(m);
\foreach \i in {-3,-2,-1,0,1,2,3} \node[dot] at (h\i) {};
\node[dot] at (m) {};
\foreach \i/\x in {0/-1.44,2/1.44}{
 \node at (\x,.47) {$u_\i$}; \node at (\x,-.47) {$v_\i$};}
\node at (0,1.05) {$u_1$}; \node at (0,-1.24) {$v_1$};
\node[panel] at (0,-2.7) {The four labels on the dual edges};
\end{scope}
\end{tikzpicture}
\caption{One Kempe interchange in a plane graph and its dual.}
\label{fig:both}
\end{figure}
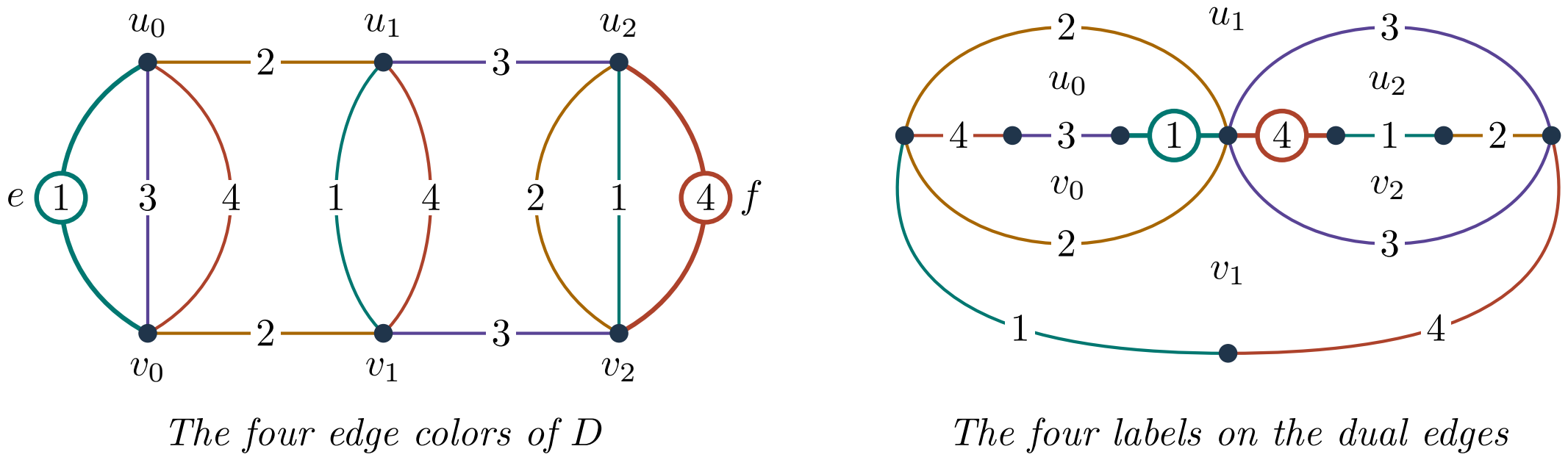

We illustrate the use of \theoremA{} in Figure~\ref{fig:both}.
The plane multigraph $D$ on the left has
three columns. For $i=0,1,2$ let $u_i,v_i$ be the upper and lower
vertices of column $i$. There are three parallel edges in each
outside column and two in the middle one. The two edges joining
the first column to the second have color $2$. Those joining the
second column to the third have color $3$. The vertical edges
in a column use the remaining colors once each. This gives a
proper four-edge-coloring.

Let $e$ be the edge of color $1$ in the first column and let $f$
be the edge of color $4$ in the last. The circled numbers in
Figure~\ref{fig:both} indicate these two edges and their duals.
Any sequence from $e$ to
$f$ in which consecutive edges have a common end has to pass
between the first two columns and also between the last two.
Thus all four colors occur. In particular no color can yet be
deleted while keeping the two marked edges connected.

The edges of colors $1$ and $4$ in the first column form
a component of those two colors. Interchanging them leaves
every edge at $u_2$ unchanged and gives the sequence
\[
                     e,\ u_0u_1,\ u_1u_2,\ f
\]
the colors $4,2,3,4$. We can now remove the perfect matching of
color $1$. This gives precisely the connection used in the proof
of Lemma~\ref{switch}.

In the drawing on the right of Figure~\ref{fig:both}, each face
of the dual is named after the corresponding vertex of $D$.
The unbounded face is $u_1$. The dual edges corresponding to
$e,f$ have a common end but no common face. The four edges of
the sequence give successive crossings from face $v_0$ to face
$v_2$ through $u_0,u_1,u_2$. The two edges whose labels are interchanged are
common to the faces $u_0$ and $v_0$. After the interchange the
edges labeled $1$ still meet each face once, and the indicated
crossings avoid them. This is the conclusion of Lemma~\ref{preserve}
for the faces $v_0$ and $v_2$ with the stated marks.

\FloatBarrier
\section{Cuts of graphs with no \texorpdfstring{$K_5$}{K5} minor}\label{sec:cuts}

A list of $q$ cuts of a graph gives a word of length $q$ at each
vertex. Indeed, for each cut we may use the indicator of one of
its shores as a coordinate. The distance between the words at
the ends of an edge is then the number of cuts in the list
containing that edge. We shall use this observation to extend
Theorem~\ref{main} to signed graphs whose underlying graph has no
$K_5$ minor.

\subsection{The normality conjecture of Sturmfels and Sullivant}

Let $G$ be a simple graph. For a cut $D$ of $G$, let $\chi_D$
be its $0,1$-incidence vector in $\mathbb R^{E(G)}$. The convex
hull of these vectors is the \emph{cut polytope} of $G$, denoted
by $\operatorname{Cut}(G)$. Let
\[
       A_G=\{(\chi_D,1):D\text{ is a cut of }G\}.
\]
The nonnegative integral combinations of the elements of $A_G$
form the \emph{homogeneous cut semigroup} of $G$. The last
coordinate records the number of cuts, counting repetitions
and allowing the empty cut. The semigroup is \emph{normal} if
every element of the lattice generated by $A_G$ which belongs
to the cone generated by $A_G$ belongs to the semigroup.

This has a formulation in algebraic geometry. The cuts of $G$
determine a projective toric variety, the \emph{cut variety}
of $G$ \cite{SS}. Its homogeneous coordinate ring is the algebra
generated over a field by the monomials
$t\prod_{e\in D}x_e$, one for each cut $D$. Their exponent vectors
are precisely the elements of $A_G$. Normality of the semigroup
is equivalent to projective normality of this embedding.

For a positive integer $q$, the elements of the cone with last
coordinate $q$ are the pairs $(z,q)$ with
$z/q\in\operatorname{Cut}(G)$. For an integral vector $z$,
the pair $(z,q)$ belongs to the lattice if and only if
\begin{equation}\label{cutparity}
                  \sum_{e\in E(C)}z_e\equiv0\pmod 2
                  \qquad\text{for every cycle }C\text{ of }G.
\end{equation}
Indeed, each cut meets every cycle evenly. Conversely,
by Lemma~\ref{parity} the edges on which $z_e$ is odd form
a cut. After subtracting its incidence vector we are left
with an even vector. For each edge $uv$, twice the unit vector
at $uv$ is
\[
 \chi_{\delta_G(\{u\})}+\chi_{\delta_G(\{v\})}
                         -\chi_{\delta_G(\{u,v\})}.
\]
The empty cut allows us to adjust the last coordinate.

The following is the normality assertion of Conjecture~3.7
of Sturmfels and Sullivant \cite{SS}.

\begin{theorem}\label{normal}
For every finite simple graph $G$, the homogeneous cut semigroup
of $G$ is normal if and only if $G$ has no $K_5$ minor.
\end{theorem}

\begin{proof}
Lee \cite[Theorem~1.2]{Lee} proved the following equivalence
for each positive integer $q$. Every planar $q$-graph has a proper
$q$-edge-coloring if and only if, for every simple graph $G$
with no $K_5$ minor, each integral vector $z$ satisfying
\eqref{cutparity} and $z/q\in\operatorname{Cut}(G)$ is a sum of
$q$ incidence vectors of cuts. Thus Theorem~\ref{regular} gives
normality at every positive value of the last coordinate. The
only element of the cone with last coordinate $0$ is $0$.

The other implication is known \cite{SS,Ohsugi}. We include a
short proof. Suppose that $G$ has a $K_5$ minor. There are five
pairwise disjoint connected subgraphs such that any two are
joined by an edge. We give all vertices of each subgraph the
same label, using a different label for each of the five subgraphs.
Each remaining vertex receives any one of the five labels.

Let $z_e=0$ if the ends of $e$ have the same label and $z_e=2$
otherwise. Then \eqref{cutparity} holds. Moreover,
$z/4\in\operatorname{Cut}(G)$. Indeed, among the $2^5$ subsets
of the five labels, exactly half separate any given two distinct
labels. The corresponding cuts of $G$ therefore have average
incidence vector $z/4$.

If $z$ were a sum of four incidence vectors of cuts, the
corresponding words would be constant on each of the five
connected subgraphs. The five words would have pairwise
distance $2$. As in the proof of Proposition~\ref{two-three},
they would have to belong to five different complementary
pairs of the same parity, whereas there are only four.
\end{proof}

\subsection{The extension to signed graphs}

We first note a consequence of Theorem~\ref{normal}. Let $G$
be a simple graph with no $K_5$ minor, let $q$ be a positive
integer and, for each edge $e$, let $z_e$ be an integer between
$0$ and $q$. We wish to assign words of length $q$ to the
vertices so that the words at the ends of $e$ have distance
$z_e$. \emph{It suffices to be able to do this on each cycle
separately.}

Indeed, on each cycle $C$ the restriction of $z$ to $E(C)$
is then a sum of $q$ incidence vectors of cuts of $C$.
Thus \eqref{cutparity} holds and $z/q$ satisfies every cycle
inequality of $G$. Since $0\leq z_e\leq q$ for every edge $e$,
the characterization of Barahona and Mahjoub \cite{BaM} gives
$z/q\in\operatorname{Cut}(G)$. By Theorem~\ref{normal}, $z$
is a sum of the incidence vectors of $q$ cuts of $G$. Their
shores give the required words.

\begin{theorem}\label{minor}
Let $k\geq2$ be an integer and let $(G,\sigma)$ be a signed
graph whose underlying graph has no $K_5$ minor. Then
$(G,\sigma)$ maps to $\SPC(k)$ if and only if each of its
cycles maps to $\SPC(k)$.
\end{theorem}

\begin{proof}
Necessity follows by restriction. Suppose that each cycle maps
to $\SPC(k)$. By Lemma~\ref{cycles} there are no loops and
parallel edges have the same sign, so we may assume $G$ is
simple. By Lemma~\ref{unit}, a map to $\SPC(k)$ is equivalent
to an assignment of words of length $k+1$ with distance $1$
on positive edges and $k$ on negative edges. Such words exist
on each cycle and hence, by the preceding observation, on $G$.
\end{proof}

In particular, for every integer $t\geq1$, every graph with no
$K_5$ minor and of odd girth at least $2t+1$ maps to $\PC(2t)$.
The weighted assertion of Theorem~\ref{words} holds as well.
Indeed, the contractions and subdivisions of
Lemma~\ref{subdivide} preserve the exclusion of $K_5$ as a minor.
The extension on a tight cycle follows by the same permutation
and translation of words. The assertion of
\hyperlink{extensionC}{Theorem C} for a set of at most three
vertices also holds, since in this case its proof uses planarity
only to obtain a solution.

\Needspace{9\baselineskip}
\medskip
\noindent\textbf{Further work.}
We continue to study two proposed extensions of the results of
this paper. In Theorem~\ref{minor} the exclusion of a $K_5$ minor
concerns the underlying graph. Guenin's conjecture \cite{GueCover}
asks for the same conclusion for signed graphs with no
$(K_5,-)$-minor, where $(K_5,-)$ is the all-negative $K_5$.
For edge-colorings, a conjecture attributed to Seymour
\cite{KSY} asserts that for every positive integer $q$, every
$q$-graph with no Petersen minor admits a proper $q$-edge-coloring.

\FloatBarrier

\medskip
\noindent\textbf{Acknowledgment.}
While preparing this paper, I learned of the independent proof
of Seymour's conjecture for planar $q$-graphs by Jiang, Ma and
Shi \cite{JMS}. Their argument uses the known cases $q\leq7$
\cite[Lemma~3.1]{JMS} and gives, in particular, another proof
for $q=8$.

The assertion about two edges in Corollary~4.1 of \cite{JMS}
also follows from Corollary~\ref{line} with $|E_0|=1$.
In both papers the normality assertion of Theorem~\ref{normal}
follows from Lee's theorem, and the same edge weights are used
for the converse (see \cite[Section~5.1]{JMS}).

In light of these developments, I am posting this paper earlier
than I had intended. I have left for a later version several
results whose proofs I have not yet prepared for publication.
One of these, mentioned in Section~\ref{sec:seymour-intro}, is
the reduction of Seymour's fractional edge-coloring conjecture
to the case $\Delta=3$. The proof will be given in \cite{Nfold}.

\medskip
\noindent\textbf{Declaration on the use of artificial intelligence.}
The ideas in this paper have developed over many years of work
on these questions. The recent progress, however, would not have
been possible without extensive use of artificial intelligence
(AI). One of my aims was to limit the number of functions to be
considered in a proof. To this end, I worked with AI to formulate
and test stronger statements. In many cases AI immediately
produced a counterexample. Pursuing some of the remaining
statements led to \theoremA{}, which is the key to both proofs.
I expect this theorem to have further applications.

An earlier example of this approach is the proof of the
equivalence in Proposition~\ref{two-three}. To deduce the
statement for $\SPC(3)$ from the one for $\SPC(2)$, we
strengthen both statements by allowing nonnegative integral
edge lengths.

I also used AI in writing and revising this paper.

\Needspace{10\baselineskip}

\end{document}